\documentclass[a4paper,11pt]{article}

\usepackage[english]{babel}
\usepackage[T1]{fontenc}
\usepackage[utf8]{inputenc}

\usepackage{amsmath,amssymb,amsthm,amsfonts,mathtools}
\usepackage{bbm}
\usepackage{stackrel}
\usepackage[makeroom]{cancel}

\usepackage{graphicx}
\usepackage{float}
\usepackage{adjustbox}

\usepackage[dvipsnames]{xcolor}

\usepackage{array}
\usepackage{enumerate}
\usepackage{enumitem}
\usepackage{tabularray}

\usepackage[
left=2.5cm,
right=2.5cm,
top=3cm,
bottom=3cm
]{geometry}

\usepackage{hyperref}

\usepackage{tikz}
\usepackage{pgfplots}
\usetikzlibrary{calc}
\usepgfplotslibrary{fillbetween}
\pgfplotsset{compat=1.18}

\numberwithin{equation}{section}

\newtheorem{theorem}{Theorem}[section]
\newtheorem{lemma}[theorem]{Lemma}
\newtheorem{corollary}[theorem]{Corollary}
\newtheorem{prop}[theorem]{Proposition}
\newtheorem{definition}[theorem]{Definition}

\newcommand{\R}{\mathbb{R}}
\newcommand{\C}{\mathbb{C}}

\newcommand{\Ld}{\mathcal{L}^2}
\newcommand{\D}{\mathcal{D}}

\newcommand{\lr}{\left\langle}
\newcommand{\rr}{\right\rangle}

\newcommand{\supp}{\text{supp}}
\newcommand{\ob}{\overline{\partial}}

\DeclareSymbolFont{bbold}{U}{bbold}{m}{n}
\DeclareSymbolFontAlphabet{\mathbbold}{bbold}

\DeclareFontFamily{U}{mathx}{}
\DeclareFontShape{U}{mathx}{m}{n}{<-> mathx10}{}

\DeclareSymbolFont{mathx}{U}{mathx}{m}{n}

\DeclareMathAccent{\wdh}{0}{mathx}{"70}
\DeclareMathAccent{\wdc}{0}{mathx}{"71}

\title{Analytic and Signed Riesz Capacities in $\mathrm{BMO}$,
	$\mathrm{Lip}(s)$ and $L^\infty$ Spaces}
\author{\`Alex Mart\'in-Ag\"uera\thanks{Departament de Matem\`atiques, Universitat Aut\`onoma de Barcelona, 08193 Bellaterra (Barcelona), Catalonia, Spain.
		This manuscript is based on the author's Master's thesis (Master's degree in Advanced Mathematics, Universitat Aut\`onoma de Barcelona and Universitat de Barcelona, 2026), supervised by Laura Prat Baiget.}}
\date{}

\pgfplotsset{
	every axis/.append style={
		axis x line=middle,
		axis y line=middle,
		axis line style={<->,color=BlueViolet},
		xlabel={$x$},
		ylabel={$y$},
	}
}

\begin{document}
	
	\maketitle
	
	\begin{abstract}
		
		This work develops a unified distributional framework for the study of analytic capacity
		and its generalisation to higher dimensions via the $\alpha$-Riesz transform. The work is
		organised around four main themes.
		
		\medskip
		
		In the first part, the Cauchy transform is extended to compactly supported distributions,
		yielding a flexible reformulation of analytic capacity. Within this framework, the classical
		$L^\infty$ Hausdorff content estimate for analytic capacity, due to Painlev\'e, the BMO
		and $\mathrm{Lip}(s)$ variants due to Verdera \cite{Verdera1986BMORA} and Melnikov
		\cite{Melnikov1969}, are presented with unified proofs written in distributional language. These arguments serve as an explicit template for the subsequent sections.
		
		\medskip
		
		In the second part, we introduce the $\alpha$-Riesz transform and study criteria for its
		$L^2(\mu)$-boundedness with respect to non-doubling Radon measures. For $0 < \alpha \leq
		1$, we present a proof of a $T1$ theorem by combining the Good Lambda method \cite{Tolsa2014} with a
		Menger-type curvature $c_\alpha$ arising from symmetrisation of the kernel. A $Tb$
		theorem, which relaxes the testing condition to a suitable function $b \in L^\infty(\mu)$,
		is also stated and will play a key role in the final section.
		
		\medskip
		
		The third part introduces the $\alpha$-Riesz capacity $\gamma_\alpha$ and presents,
		following Prat \cite{Prat_2004_imrn}, its Hausdorff content characterisation in the $L^\infty$
		setting. We then construct a family of self-similar Cantor sets with $0 <
		\mathcal{H}^\alpha(E) < \infty$ but $\gamma_\alpha(E) = 0$, providing a negative answer
		to the question of whether positive $\mathcal{H}^\alpha$ measure implies positive
		capacity. Building on this distributional framework, we prove complete characterisations
		of the $\mathrm{BMO}$ and $\mathrm{Lip}(s)$ variants, $\gamma_{\alpha,\mathrm{BMO}}$ and
		$\gamma_{\alpha,\mathrm{Lip}(s)}$, in terms of Hausdorff content via purely real-variable
		methods.
		
		\medskip
		Finally, following Prat \cite{Prat_2004_imrn}, the case $0 < \alpha < 1$ is studied in depth.
		Using the $Tb$ theorem together with curvature divergence and kernel regularisation
		arguments, it is shown that every compact set $E \subset \mathbb{R}^d$ with
		$\mathcal{H}^\alpha(E) < \infty$ satisfies $\gamma_\alpha(E) = 0$.
		
	\end{abstract}
	
	\medskip
	\noindent\textbf{Keywords:} analytic capacity, Riesz transforms, Riesz capacities, Hausdorff content, $\mathrm{BMO}$, Lipschitz spaces, Cantor sets, non-homogeneous Calder\'on--Zygmund theory.
	
	\noindent\textbf{2020 Mathematics Subject Classification:} 31C15, 42B20, 28A78, 30C85.
	
	{\small\tableofcontents}
	
	\section{Introduction}

	The theory of analytic capacity originates in a classical problem posed by Painlev\'e in
	1888: to characterise geometrically those compact sets $E \subset \mathbb{C}$ for which every
	bounded holomorphic function on $\mathbb{C} \setminus E$ extends holomorphically across $E$.
	Such sets are called removable for bounded analytic functions, and the central tool
	for their study is the analytic capacity, introduced by Ahlfors in 1947:
	\[
	\gamma(E) := \sup\bigl\{|f'(\infty)| \bigm| f \in H(\mathbb{C} \setminus E),\, |f| \leq 1\bigr\}.
	\]
	A compact set is removable if and only if $\gamma(E) = 0$. The deep connection between
	analytic capacity and the Cauchy transform~---~whose kernel $1/z$ is the fundamental
	solution of the $\bar{\partial}$ operator up to a constant~---~has driven the development
	of this theory for over a century, culminating in the resolution of Painlev\'e's problem
	by Tolsa in 2003 \cite{Tolsa_2003}.
	
	The present work pursues two intertwined goals. The first is to present the theory of
	analytic capacity and its variants~---~in $L^\infty$, $\mathrm{BMO}$, and $\mathrm{Lip}(s)$
	settings~---~within a unified distributional framework, which both clarifies the classical
	arguments and furnishes a natural template for the generalisations that follow. The second
	is to develop the analogous theory for the $\alpha$-Riesz transform, a higher--dimensional
	analogue of the Cauchy transform with homogeneity $\alpha$, and to study the associated
	capacity $\gamma_\alpha$: its characterisations in terms of Hausdorff content, Cantor-type
	examples with vanishing capacity, and removability theorems. The main contributions of
	this work are a self-contained proof of a $T1$ theorem for the $\alpha$-Riesz transform
	via the Good Lambda method and a Menger-type curvature, a Cantor set construction
	yielding examples with positive and finite $\mathcal{H}^\alpha$-measure but vanishing
	$\gamma_\alpha$ capacity, and the complete characterisations of $\gamma_{\alpha,\mathrm{BMO}}$
	and $\gamma_{\alpha,\mathrm{Lip}(s)}$ in terms of Hausdorff content.
	
	\medskip
	\noindent\textbf{Section 2.}
	We begin by introducing the Cauchy transform of a measure and extending it to the setting
	of compactly supported distributions. This distributional formulation allows one to rewrite
	analytic capacity as
	\[
	\gamma(E)
	= \sup\bigl\{|\langle T, 1\rangle| \bigm|
	\operatorname{supp}(T) \subset E,\;
	\|T \ast z^{-1}\|_{L^\infty} \leq 1\bigr\},
	\]
	that is, the supremum is taken over all complex distributions $T$ supported on $E$ such that
	the Cauchy transform of $T$, namely $T\ast z^{-1}$, is a bounded function. Within this
	framework we prove the classical Painlev\'e-type estimate
	\[
	\mathcal{H}^s_\infty(E)^{1/s} \lesssim_s \gamma(E) \lesssim \mathcal{H}^1_\infty(E),
	\]
	valid for $s > 1$, where $\mathcal{H}^s_\infty$ denotes the $s$-dimensional Hausdorff
	content, defined as the Hausdorff measure with no constraint on the diameter of the
	covering sets. We also present, with proofs rewritten in distributional language,
	the BMO characterisation due to Verdera~\cite{Verdera1986BMORA}:
	\[
	\gamma_{\mathrm{BMO}}(E) \approx\mathcal{H}^1_\infty(E),
	\]
	where $ \gamma_{\mathrm{BMO}}$ denotes the BMO variant of analytic capacity;
	and the $\mathrm{Lip}(s)$ characterisation due to Melnikov~\cite{Melnikov1969}:
	\[
	\mathcal{H}^{1+s}_\infty(E) \lesssim_s \gamma_{\mathrm{Lip}(s)}(E) \lesssim_s \mathcal{H}^{1+s}_\infty(E),
	\]
	valid for $0<s<1$, where $\gamma_{\mathrm{Lip}(s)}$ denotes the corresponding $\mathrm{Lip}(s)$ variant.
	
	The proofs follow classical strategies but are presented uniformly in distributional
	language; their structure will serve as an explicit template for Section~4.
	
	\medskip
	\noindent\textbf{Section 3.}
	We introduce the $\alpha$-Riesz transform, defined by the vector-valued kernel
	$x/|x|^{1+\alpha}$ for $0 < \alpha < d$, and study criteria for its $L^2(\mu)$-boundedness
	with respect to possibly non-doubling Radon measures $\mu$. The principal tool is the 
	Good Lambda method \cite{Tolsa2014}, which reduces $L^p$-boundedness to checking a uniform
	weak-type $(1,\infty)$ estimate over doubling cubes for the maximal operator. For
	$0 < \alpha \leq 1$, we present a proof of the key relationship between the $\alpha$-Riesz
	transform and a Menger-type curvature $c_\alpha$, defined via symmetrisation of the
	kernel \cite{Prat_2004_imrn}; crucially, the non-negativity of $c_\alpha$ in this range~---~which fails for
	$\alpha > 1$~---~plays a central role. After developing the necessary technical lemmas
	relating curvature to the $L^2$-norm of the truncated operator, we combine these tools
	with the Good Lambda method, following the proof from Tolsa \cite{Tolsa2014} for the Cauchy transform, to prove a $T1$ theorem for the $\alpha$-Riesz transform:
	the operator $\mathcal{R}^\alpha_\mu$ is bounded in $L^2(\mu)$ if and only if
	\[
	\|\mathcal{R}^\alpha_{\mu,\varepsilon}\chi_Q\|_{L^2(\mu\lfloor Q)}
	\leq c\,\mu(2Q)^{1/2}
	\]
	uniformly in $\varepsilon > 0$ and all cubes $Q \subset \mathbb{R}^d$. The section closes
	with the statement of a $Tb$ theorem for $\mathcal{R}^\alpha_\mu$
	\cite{Prat_2004_imrn}, which replaces the testing condition against the constant function $1$ by a
	function $b \in L^\infty(\mu)$ with non-vanishing integral, and which will be the
	essential instrument in Section~5.
	
	\medskip
	\noindent\textbf{Section 4.}
	Having introduced the $\alpha$-Riesz transform in the previous section, we now turn to a higher-dimensional analogue of analytic capacity. By replacing the Cauchy kernel with the $\alpha$-Riesz kernel in the definition of $\gamma$, one obtains the $\alpha$-Riesz capacity $\gamma_\alpha$. We then establish, following Prat
	\cite{Prat_2004_imrn}, its characterisation in terms of Hausdorff content:
	for every compact $E \subset \mathbb{R}^d$,
	\[
	\mathcal{H}^{\alpha+\varepsilon}_\infty(E)^{\frac{\alpha}{\alpha+\varepsilon}}
	\lesssim_{\varepsilon,d,\alpha} \gamma_\alpha(E)
	\lesssim_{d,\alpha} \mathcal{H}^\alpha_\infty(E).
	\]
	In particular, the critical Hausdorff dimension for $\gamma_\alpha$ is $\alpha$. Motivated
	by the question of whether $\mathcal{H}^\alpha(E) > 0$ implies $\gamma_\alpha(E) > 0$, we
	construct a family of self-similar Cantor sets with $0 < \mathcal{H}^\alpha(E) < \infty$
	but $\gamma_\alpha(E) = 0$, providing a negative answer. The construction is inspired by
	an argument of Mateu and Prat~\cite{MateuPrat2024} in the context of the fractional heat
	equation, and proceeds by exploiting the hierarchical geometry of the Cantor set to derive
	a contradiction with the boundedness of an associated maximal operator.
	
	We then introduce the $\mathrm{BMO}$ and $\mathrm{Lip}(s)$ variants of $\gamma_\alpha$
	and prove their complete characterisation in terms of Hausdorff content:
	\[
	\mathcal{H}^\alpha_\infty(E)
	\lesssim_{d,\alpha} \gamma_{\alpha,\mathrm{BMO}}(E)
	\lesssim_{d,\alpha} \mathcal{H}^\alpha_\infty(E),
	\]
	\[
	\mathcal{H}^{\alpha+s}_\infty(E)
	\lesssim_{\alpha,s} \gamma_{\alpha,\mathrm{Lip}(s)}(E)
	\lesssim_{d,\alpha,s} \mathcal{H}^{\alpha+s}_\infty(E),
	\]
	valid for $0 < \alpha < d$ and $0 < s < 1$ with $\alpha + s < d$. The proofs are purely
	real-variable in nature and follow the distributional template of Section~2, combining
	$\mathrm{BMO}$ and $\mathrm{Lip}(s)$ boundedness lemmas for the $\alpha$-Riesz transform
	of measures with suitable growth, the John--Nirenberg inequality, and the reproducing
	formula for the $\alpha$-Riesz transform.
	
	\medskip
	\noindent\textbf{Section 5.}
	We focus on the range $0 < \alpha < 1$ and prove, following Prat \cite{Prat_2004_imrn}, the
	following removability theorem: if $E \subset \mathbb{R}^d$ is compact with
	$\mathcal{H}^\alpha(E) < \infty$, then $\gamma_\alpha(E) = 0$. The proof rests on three
	technical ingredients. The first is a separation lemma for measures with $\alpha$-growth,
	which guarantees the existence of well-separated configurations of balls with comparable
	mass. The second is a divergence result for the Menger-type curvature associated to the $\alpha$-Riesz transform: if $\mu$ is a
	non-trivial Radon measure with positive and finite upper $\alpha$-density $\mu$-almost everywhere, that is, $0 < \Theta^{*,\alpha}(\mu, x) < \infty$ for $\mu$-a.e.\
	$x\in \R^n$, then
	\[
	\iiint_{(\mathbb{R}^{d})^3}
	p_\alpha(x_1, x_2, x_3)\,
	d\mu(x_1)\, d\mu(x_2)\, d\mu(x_3) = +\infty,
	\]
	where $p_\alpha = c_\alpha/2$. The third is a kernel regularisation lemma that controls the maximal
	$\alpha$-Riesz operator. Assuming $\gamma_\alpha(E) > 0$, the $Tb$ theorem of Section~3
	yields $L^2(\mu\lfloor F)$-boundedness of $\mathcal{R}^\alpha$ on a subset $F$ of
	positive measure; combined with the curvature divergence result and Proposition \ref{prop_curvatura_riesz} which relates the curvature with the $L^2$-norm of $\mathcal{R}^\alpha$, this
	produces the desired contradiction.
	
	The section concludes with a discussion of the state of the art for the range $1 < \alpha
	< d$. The case $d-1 < \alpha < d$ was recently settled by Jaye, Nazarov, Reguera, and
	Tolsa \cite{Jaye_Nazarov_Reguera_Tolsa_2020}, while the Ahlfors--David regular case was treated in full generality
	by Prat \cite{Prat_2004_imrn}, \cite{Prat_2004}. The case $\alpha \in (1, d-1) \setminus \mathbb{Z}$ remains open.
	
	\section*{Notation}
	\addcontentsline{toc}{section}{Notation}
	
	Throughout this work, all measures are assumed to be Borel unless otherwise
	stated.
	
	\smallskip
	\small
	\renewcommand{\arraystretch}{1.3}
	
	\noindent
	\begin{tabular}{@{}p{3.8cm} p{4.2cm} @{\hskip 1.5cm} p{2.8cm} p{4.2cm}@{}}
		
		\multicolumn{2}{@{}l}{\textit{Sets and general notation}} &
		\multicolumn{2}{l}{\textit{Measures}} \\
		\hline
		$B(x,r)$ & Open ball centred at $x$ with radius $r$
		& $\mathcal{L}^d$ & Lebesgue measure on $\mathbb{R}^d$ \\
		$D(z_0,r)$ & Open disc, centre $z_0\in\mathbb{C}$, radius $r$
		& $\mu\lfloor A$ & Restriction of $\mu$ to a set $A$ \\
		$\operatorname{diam}(A)$ & Diameter of $A\subset\mathbb{R}^d$
		& $|\mu|$ & Total variation of a signed measure $\mu$ \\
		$d(A,B)$ & Distance between sets $A,B$
		& & \\
		$\operatorname{supp}(\mu)$ & Support of a measure or distribution $\mu$
		& & \\
		$\alpha Q$,\ $\alpha B$ & Dilation by $\alpha>0$, with the same centre
		& & \\[6pt]
		
		\multicolumn{2}{@{}l}{\textit{Inequalities}} &
		\multicolumn{2}{l}{\textit{Function spaces}} \\
		\hline
		$A\lesssim B$ & $A\leq CB$, $C>0$ absolute constant
		& $L^p(\mu)$ & Lebesgue space, exponent $p$, measure $\mu$ \\
		$A\lesssim_{a,b,\ldots} B$ & $C$ depends only on $a,b,\ldots$
		& $L^{1,\infty}(\mu)$ & Weak $L^1$ space with measure $\mu$ \\
		$A\approx B$ & $A\lesssim B$ and $B\lesssim A$
		& $L^1_{\mathrm{loc}}(\mathbb{R}^d)$ & Locally integrable functions \\
		& & $H(\Omega)$ & Holomorphic functions on $\Omega\subset\mathbb{C}$ 
		\\[6pt]
		
		\multicolumn{2}{@{}l}{\textit{Distributions}} &
		\multicolumn{2}{l}{} \\
		\hline
		$\mathcal{D}(\mathbb{R}^d)=C^\infty_c(\mathbb{R}^d)$ & Test functions on $\mathbb{R}^d$
		& $\bar{\partial}$ & Cauchy--Riemann operator $\tfrac{1}{2}(\partial_x+i\partial_y)$ \\
		$\mathcal{D}'(\mathbb{R}^d)$ & Distributions on $\mathbb{R}^d$
		& $\delta_0$ & Dirac delta distribution at the origin \\
		$\langle T,\varphi\rangle$ & Duality pairing of a distribution $T$ and $\varphi$
		& $S_3$ & Group of permutations of three elements \\
	\end{tabular}
	
	\normalsize
	\renewcommand{\arraystretch}{1}
	
	\section[Cauchy Transform,
	Analytic capacity and
	Hausdorff content estimates]{Cauchy Transform,
		Analytic capacity and
		Hausdorff content estimates}
	
	Our main goal in this section is to present the Cauchy transform of a measure, extend it to the setting of distributions, and explain its connection with analytic capacity. These tools will be crucial in order to reinterpret analytic capacity in a more abstract framework.
	
	Moreover, we will present some well-known Hausdorff content estimates for analytic capacity that will lead us to new results in the subsequent sections.
	
	\subsection{Cauchy transform of measures}
	
	\begin{definition}[\textbf{Cauchy transform of a measure}]
		Let $\nu$ be a finite complex measure. We define its Cauchy transform as
		\begin{equation*}
			\mathcal{C}\nu(z) := \int_{\C}\frac{1}{\xi-z}\ d\nu(\xi).
		\end{equation*}
	\end{definition}
	
	Without loss of generality, we may assume that $\nu$ is positive. Otherwise the same arguments apply after decomposing $\nu$ into its real and imaginary parts and considering their respective Jordan decompositions.
	
	In the following proposition we show that the Cauchy transform is well defined almost everywhere.
	
	\begin{prop}\label{Cv_L2}
		Let $\nu$ be a finite complex measure. Then $\mathcal{C}\nu$ is defined for $\mathcal{L}^2$-a.e $z \in \C$. That is,
		\begin{equation*}
			\int_{\C}\frac{1}{|\xi-z|}\ d\nu(\xi) <\infty,\ \mathcal{L}^2\text{-}a.e,\ z\in \C.
		\end{equation*}
	\end{prop}
	\begin{proof}
		Let $K\subset \C$ be compact. Then there exists $R>0$ such that $K\subset D(0,R)$. Applying Tonelli's theorem,
		\begin{align*}
			\int_{K}\left(\int_{\C}\frac{1}{|\xi-z|}\ d\nu(\xi)\right)\ d\Ld(z)&= \int_{\C}\left(\int_{K}\frac{1}{|\xi-z|}\ d\Ld(z)\right)\ d\nu(\xi)\\
			&\leq \int_{\C}\left(\int_{B(0,R)}\frac{1}{|\xi-z|}\ d\Ld(z)\right)\ d\nu(\xi)\\
			&=\int_{\C}\left(\int_{B(\xi,R)}\frac{1}{|u|}\ d\Ld(u)\right)\ d\nu(\xi).\\
		\end{align*}
		Now, note that for each $\xi \in \C$,
		\begin{align*}
			\int_{B(\xi,R)} \frac{1}{|u|} \,d\Ld(u)
			&= \int_{0}^{\infty} 
			\bigl|\{ u \in B(\xi,R) : \lambda^{-1}>|u| \} \bigr| \,d\lambda= \int_{0}^{\infty} 
			\bigl| B(\xi,R) \cap B\!\left(0,\tfrac{1}{\lambda}\right) \bigr| \,d\lambda \\[0.4em]
			&\leq \int_{0}^{\infty} 
			\bigl| B(0,R) \cap B\!\left(0,\tfrac{1}{\lambda}\right) \bigr| \,d\lambda = \int_{B(0,R)} \frac{1}{|u|} \,\mathrm{d}u .
		\end{align*}

		Thus, 
		\begin{align*}
			\int_{K}\left(\int_{\C}\frac{1}{|\xi-z|}\ d\nu(\xi)\right)\ d\Ld(z) &\leq \int_{\C}\left(\int_{B(0,R)}\frac{1}{|u|}\Ld(u)\right)\ d\nu(\xi)\\
			&=\int_{\C}\int_{0}^{R}\int_{\mathbb{S}^1}\frac{1}{r}\cdot r \ dr\ d\theta \ d\nu(\xi) = 2\pi R\nu(\mathbb{C})<\infty
		\end{align*}
		since $K$ was arbitrary, the proof is complete.
	\end{proof}
	
	Indeed, since $\nu$ is finite, $\mathcal{C}\nu(z)$ is absolutely convergent for every $z \in \mathbb{C} \setminus \mathrm{supp}(\nu)$.
	
	The Cauchy integral formula provides a fundamental example of the Cauchy transform. Let $\Omega \subset \C$ be a domain, $f\in H(\Omega)$ be a holomorphic function, and $\Gamma \subset \Omega$ be a simple closed $C^1$ curve. Define the measure $d \nu(\xi) = \frac{1}{2\pi i}f(\xi)\ d\mathcal{H}^1_{\Gamma}(\xi)$, where $\mathcal{H}^1_{\Gamma}$ is the one-dimensional Hausdorff measure restricted to the curve $\Gamma$. Clearly, $\nu$ is finite, and for each $z \in \C\setminus\Gamma$ in the bounded component, 
	\begin{equation*}
		\mathcal{C}\nu(z) = \int_{\C}\frac{1}{\xi-z}\ d\nu(\xi) = \int_{\Gamma}\frac{f(\xi)}{\xi-z }\ d\mathcal{H}^1_{\Gamma}(\xi) = f(z).
	\end{equation*}
	
	At first glance, $\mathcal{C}\nu$ may seem to have little regularity. However, outside of the support of $\nu$, the Cauchy transform turns out to be holomorphic, and we can also compute its derivative at $\infty$.
	
	\begin{theorem}\label{cauchy_mesures}
		Let $\nu$ be a finite complex measure. Then:
		\begin{enumerate}
			\item $\mathcal{C}\nu \in L^1_{\mathrm{loc}}(\mathbb{C})$.
			\item $\mathcal{C}\nu \in H(\mathbb{C} \setminus \mathrm{supp}(\nu))$.
			\item If $\mathrm{supp}(\nu)$ is compact, then $\mathcal{C}\nu(\infty) = 0$ and $\mathcal{C}\nu'(\infty) = -\nu(\mathbb{C})$.
		\end{enumerate}
	\end{theorem}
	Recall that for a compact set $E\subset \C$ and a  holomorphic function $f\colon \C \setminus E\to \C$, we define
	\begin{equation*}
		f(\infty) = \lim_{z\to 0} f\left(\frac{1}{z}\right)\quad \text{and}\quad f'(\infty) = \lim_{z\to \infty} z(f(z)-f(\infty)),
	\end{equation*}
	whenever these limits exist.
	
	If $f$ is bounded, then we may consider its Laurent expansion near $\infty$,
	\begin{equation*}
		f(z) = a_0 + \frac{a_1}{z}+\frac{a_2}{z^2}+\cdots,
	\end{equation*}
	so that $f'(\infty) = a_1$, and also
	\begin{equation*}
		f'(\infty) = \frac{1}{2\pi i}\int_{\Gamma}f(z)\ dz,
	\end{equation*}
	where $\Gamma$ is any simple closed $C^1$ curve surrounding $E$.

	\begin{proof}\phantom{a}
		\begin{enumerate}
			\item This follows directly from Proposition \ref{Cv_L2}.
			\item We first prove that $\mathcal{C}\nu$ is continuous on the open set $\C \setminus \mathrm{supp}(\nu)$. Let $z_0 \in \C \setminus \mathrm{supp}(\nu)$ and $\varepsilon>0$ be such that $D(z_0,\frac{\varepsilon}{2})\cap \text{supp}(\nu) = \emptyset$. Let $(z_n)_{n\geq 1}\subset D(z_0,\frac{\varepsilon}{2})$ be such that $z_n\to z_0$. Then, for each $\xi \in \supp(\nu)$,
			\begin{equation*}
				\begin{aligned}
					\frac{1}{\xi - z_n} &\longrightarrow \frac{1}{\xi - z_0},\ n\to +\infty,
					\qquad  \\[0.3em]
					\frac{1}{|\xi - z_n|}  &\leq \frac{2}{\varepsilon},\
					\forall\, n \geq 1.
				\end{aligned}
			\end{equation*}
			Since $\nu$ is finite, the dominated convergence theorem yields
			
			\begin{equation*}
				\lim_{n \to +\infty} \int_{\mathbb{C}} \frac{1}{\xi - z_n} \,\mathrm{d}\nu(\xi)
				= \int_{\supp(\nu)} \frac{1}{\xi - z_0} \,\mathrm{d}\nu(\xi) 
				= \int_{\mathbb{C}} \frac{1}{\xi - z_0} \,\mathrm{d}\nu(\xi),
			\end{equation*}

			so $\mathcal{C}\nu $ is continuous in $D(z_0,\frac{\varepsilon}{2})$. We wish to apply Morera's theorem. To this end, let $\triangle \subset D(z_0,\frac{\varepsilon}{2})$ be a triangular path, then
			\begin{equation*}
				\int_{\triangle}\mathcal{C}\nu(z)\ dz = \int_{\triangle}\left(\int_{\C}\frac{1}{\xi-z}\ d\nu(\xi)\right)\ dz  = \int_{\text{supp}(\nu)}\left(\int_{\triangle}\frac{1}{\xi-z}\ dz\right)\ d\nu(\xi) = 0
			\end{equation*}
			since for each $\xi \in \supp(\nu)$,
			\begin{equation*}
				\frac{1}{\xi-z}\in H\left(D\left(z_0,\frac{\varepsilon}{2}\right)\right),
			\end{equation*}
			and by Cauchy's theorem,
			\begin{equation*}
				\int_{\triangle} \frac{1}{\xi-z}\ dz  = 0.
			\end{equation*}
			
			By Morera's theorem, $\mathcal{C}\nu$ is holomorphic in $D\left(z_0,\frac{\varepsilon}{2}\right)$, and since $z_0$ was arbitrary in $\C\setminus \supp(\nu)$, we can conclude that $\mathcal{C}\nu \in H(\C \setminus \text{supp}(\nu))$.
			
			\item Suppose $\text{supp}(\nu)$ is compact and choose $R>0$ such that $\text{supp}(\nu) \subset D(0,R)$. We first compute
			\begin{equation*}
				\mathcal{C}\nu(\infty) = \lim_{w\to 0}\mathcal{C}\nu\left(\frac{1}{w}\right) = \lim_{w \to 0}\int_{\text{supp}(\nu)}\frac{1}{\xi-\frac{1}{w}}\ d\nu(\xi) = \lim_{w \to 0}\int_{\text{supp}(\nu)}\frac{w}{w\xi-1}\ d\nu(\xi).
			\end{equation*}
			For $|w| <\frac{1}{2R}$ and each $\xi \in \text{supp}(\nu)$, one has $|w\xi|<\frac{1}{2}$, so
			\begin{equation*}
				\int_{\text{supp}(\nu)}\frac{|w|}{|w\xi-1|}\ d\nu(\xi) \leq \int_{\text{supp}(\nu)}\frac{|w|}{1-|w\xi|}\ d\nu(\xi)\leq  2|w|\nu(\C) \longrightarrow 0,\quad \text{as}\  w\to 0
			\end{equation*}
			and dominated convergence gives $ \mathcal{C}\nu(\infty) = 0$.
			
			Moreover,
			\begin{equation*}
				\left(\mathcal{C}\nu\right)'(\infty) = \lim_{w\to 0}\frac{1}{w}\mathcal{C}\nu\left(\frac{1}{w}\right) = \lim_{w \to 0}\int_{\text{supp}(\nu)}\frac{1}{w\xi -1}\ d\nu(\xi).
			\end{equation*}
			
			For $|w|<\frac{1}{2R}$ and each $\xi \in \text{supp}(\nu)$,
			\begin{equation*}
				\frac{1}{w\xi -1}\longrightarrow -1,\quad \text{as}\  w\to 0,\ \quad \text{and}\quad \frac{1}{|w\xi -1|}\leq 2,
			\end{equation*}
			hence, by dominated convergence 
			\begin{equation*}
				\left(\mathcal{C}\nu\right)'(\infty) = -\nu(\text{supp}(\nu)) = -\nu(\C).
			\end{equation*}

		\end{enumerate}

	\end{proof}
	
	\subsection{Cauchy transform of distributions}
	
	We now extend the definition of the Cauchy transform to distributions. We first fix some notation. If $x\in \R^d$ and $\varphi$ is a function on $\R^d$, we define
	\begin{equation*}
		(\tau_x\ \varphi)(y) = \varphi(y-x), \quad \wdc{\varphi}(y) = \varphi(-y).
	\end{equation*}
	
	If $T\in \D'(\R^d)$ and $\varphi \in \mathcal{D}(\R^d)$ we define
	\begin{equation*}
		(T*\varphi)(x) = \lr T,\tau_x\ \wdc{\varphi}\rr.
	\end{equation*}
	
	If $T,S \in \mathcal{D}'(\R^d)$ and one of them has compact support, we define the following distribution
	\begin{equation*}
		\langle T\ast S,\varphi\rangle=\langle T,\check{S}\ast\varphi\rangle,
		\qquad\text{where}\quad\langle\check{S},\varphi\rangle=\langle S,\check{\varphi}\rangle.
	\end{equation*}
	As distributions, $T*S=S*T$.
	
	For further details and properties, we refer to Chapter 6 of Rudin \cite{rudin}.
	
	We present the following definition,
	
	\begin{definition}[\textbf{Cauchy transform of a distribution}] Let $\nu$ be a complex distribution with compact support. We define its Cauchy transform as
		\begin{equation*}
			\mathcal{C}\nu := -\frac{1}{z}*\nu,
		\end{equation*}
		where the convolution is understood in the sense of distributions, since $\frac{1}{z}\in L^1_{\mathrm{loc}}(\C)$.
	\end{definition}
	
	This definition extends the previous one for compactly supported finite complex measures. Indeed, let $\nu$ be as above. Since $\nu$ is finite, it defines a distribution of order zero. Moreover, since $\nu$ has compact support as measure, it also has compact support as a distribution.
	
	Let $\varphi \in \D(\C)$. We first compute
	\begin{align*}
		\left(\wdc{-\frac{1}{z}}*\varphi\right)(\xi) &= \lr \wdc{-\frac{1}{z}},\tau_\xi \wdc{\varphi}\rr= \lr -\frac{1}{z},\wdc{\tau_\xi \wdc{\varphi}}\rr\\
		&=\lr -\frac{1}{z},\tau_{-\xi} \varphi\rr= \int_\C \frac{\varphi(z+\xi)}{-z}\ d\Ld(z)= \int_\C \frac{\varphi(z)}{\xi-z}\ d\Ld(z).
	\end{align*}
	
	Hence,
	\begin{equation*}
		\lr -\frac{1}{z}*\nu,\varphi \rr = \int_\C \left(\int_\C \frac{\varphi(z)}{\xi-z}\ d\Ld(z)\right)\ d\nu(\xi) = \int_\C \varphi(z)\left(\int_\C \frac{1}{\xi-z}\ d\nu(\xi)\right)\ d\Ld(z), 
	\end{equation*}
	where we used Fubini's theorem since both $\nu$ and $\varphi$ have compact support.
	
	Therefore,
	\begin{equation*}
		\mathcal{C}\nu(z) = \int_\C \frac{1}{\xi-z}\ d\nu(\xi) \in L^1_{\mathrm{loc}}(\C),
	\end{equation*}
	as a distribution. This shows that the definition of the Cauchy transform of a measure and a distribution coincide.

	An important property of the Cauchy transform of a distribution is that the operator $\overline{\partial}$ acts on it almost as an inverse; more precisely, the following holds.
	
	\begin{lemma}\label{delta_barra_cauchy}
		Let $\nu$ be a compactly supported complex distribution. Then
		\begin{equation*}
			\overline{\partial}(\mathcal{C}\nu) = -\pi \nu.
		\end{equation*}
	\end{lemma}
	\begin{proof}
		Recall that the kernel $\frac{1}{\pi z}$ is the fundamental solution of the $\overline{\partial}$ operator, that is,
		\begin{equation*}
			\overline{\partial}\left(\frac{1}{\pi z}\right) = \delta_0,
		\end{equation*}
		where $\delta_0$ defines the Dirac delta at the origin. 
		
		We compute directly 
		\begin{equation*}
			\overline{\partial}(\mathcal{C}\nu) =\overline{\partial}\left(-\frac{1}{z}*\nu\right) = \overline{\partial}\left(-\frac{1}{z}\right)*\nu = -\pi \overline{\partial}\left(\frac{1}{\pi z}\right)*\nu = -\pi(\delta_0*\nu)= -\pi\nu.
		\end{equation*}
		
	\end{proof}   
	
	In fact the following reproducing formula will be very useful, 
	
	\begin{equation}\label{repr_form_1}
		\varphi = \overline{\partial}(\varphi)*\frac{1}{\pi z},\quad \forall \varphi \in \D(\C).
	\end{equation}

	\begin{theorem}\label{cauchy_distrb}
		Let $\nu$ be a compactly supported complex distribution. Then $\mathcal{C}\nu \in H(\C \setminus \mathrm{supp}(\nu))$ and, moreover,
		\begin{equation*}
			\mathcal{C}\nu(\infty) = 0\quad \text{and}\quad (\mathcal{C}\nu)'(\infty) = -\lr \nu,1\rr=-\nu(\C).
		\end{equation*}
	\end{theorem}
	
	\begin{proof}
		By Lemma \ref{delta_barra_cauchy}, $\overline{\partial}\left(\mathcal{C}\nu \right) = -\pi \nu = 0$ in $\D'(\C\setminus \supp(\nu))$. Applying Weyl's lemma for $\overline{\partial}$, we conclude that $\mathcal{C}\nu \in H(\C \setminus \text{supp}(\nu))$: more precisely, there exists a unique $f  \in H(\C \setminus \text{supp}(\nu))$ such that $\mathcal{C}\nu = f$ distributionally in $\D'(\C\setminus \text{supp}(\nu))$. By slight abuse of notation, we again denote this function by $\mathcal{C}\nu$.
		
		We now prove that $\mathcal{C}\nu(\infty) = 0$. The idea is to approximate the kernel $\frac{1}{z}$ by a global smooth function. To this end, let $r>0$ such that $\text{supp}(\nu) \subset B(0,r)$, and let $\varphi \colon \C \to \R$ such that $\varphi\in C_c^\infty(\C)$, is radial, $0\leq \varphi \leq 1$, $\varphi \equiv 0$ in $B(0,\frac{r}{2})$, and $\varphi \equiv 1$ in $\C \setminus B(0,r)$. Set $k_r(z) = \varphi(z)\frac{1}{z}\in C^\infty(\C)$.
		
		Note that as distributions in $\D'(\C \setminus \overline{B(0,2r)})$, we have
		\begin{equation*}
			\frac{1}{z}*\nu = k_r * \nu.
		\end{equation*}
		
		Indeed, for fixed $\psi \in C^\infty_c(\C \setminus \overline{B(0,2r)})$,
		\begin{align*}
			\lr \frac{1}{z}*\nu,\psi \rr &= \lr \nu, \int_{\C}\psi(u)\frac{1}{u-w}\ d\Ld(u)\rr \quad \text{and}\\
			\lr k_r*\nu,\psi \rr &= \lr \nu, \int_{\C}\psi(u)\frac{\varphi(u-w)}{u-w}\ d\Ld(u)\rr.
		\end{align*}
		
		Since $\text{supp}(\nu) \subset B(0,r)$, it suffices to show that for every $|w|\leq r$,
		\begin{equation*}
			\int_{\C}\psi(u)\frac{1}{u-w}\ d\Ld(u) = \int_{\C}\psi(u)\frac{\varphi(u-w)}{u-w}\ d\Ld(u).
		\end{equation*}

		Note that $\psi(u) = 0$ whenever $|u|\leq 2r$. Hence, if $|u|> 2r$ and $|w|\leq r$, then $|u-w|\geq r$. Since $\varphi(u-w) = 1$ when $|u-w|\geq r$, the equality holds.
		
		
		Since $k_r \in C^\infty(\C)$, the distribution $k_r*\nu$ coincides with the function $k_r*\nu$ obtained by convolving $\nu$ with the smooth function $k_r$.

		
		This holds whenever a compactly supported distribution is convolved with a smooth function; we reproduce the argument for convenience. Fix $\psi \in C^\infty_c(\C)$,
		\begin{align*}
			\lr k_r * \nu,\psi \rr &= \int_\C (k_r*\nu)(u)\psi(u)\ d\Ld(u) = \int_\C \lr \nu, (\tau_u \wdc{k_r})(w)\rr \psi(u)\  d\Ld(u)\\
			&= \int_\C \lr \nu, (\tau_u \wdc{k_r})(w)\psi(u)\rr\ d\Ld(u)= \int_\C \lr \nu, k_r(u-w)\psi(u)\rr\ d\Ld(u)\\
			&= \lr \nu,\int_\C  k_r(u-w)\psi(u)\ d\Ld(u)\rr=\lr \nu,\int_\C  \psi(u)\frac{\varphi(u-w)}{u-w}\ d\Ld(u)\rr,
		\end{align*}
		where we used the fact that $\nu$ and $\psi$ have compact support and that the corresponding Riemann sums converge in $C^\infty(\C)$.
		
		Finally, notice that for each $z \in \C$,
		\begin{equation*}
			(k_r*\nu)(z) = \lr \nu, \tau_z \wdc{k_r}(w)\rr = \lr \nu, k_r(z-w)\rr,
		\end{equation*}
		moreover, $ k_r(z-\cdot ) \to 0$ in $C^\infty(\C)$ as $z \to \infty$. Hence 
		\begin{equation*}
			\mathcal{C}\nu(\infty) = -\left(\frac{1}{z}*\nu\right)(\infty) = -(k_r*\nu)(\infty)=0.
		\end{equation*}

		We now prove that $(\mathcal{C}\nu)'(\infty) = -\lr \nu,1\rr$. Let $\psi \in C^\infty_c(\C)$ be radial, with $\text{supp}(\psi) \subset B(0,1)$ and $\int_{\C}\psi\ d\Ld(z) = 1$. Let $(\psi_\varepsilon)_{1>\varepsilon>0}$ be the associated approximation of the identity.
		
		Note that $\nu *\psi_\varepsilon \in C^\infty(\C)$, and let $R>1$ such that $\text{supp}(\nu) \subset B(0,R)$. If $|w|>R+\varepsilon$, then $(\nu * \psi_\varepsilon)(w) = \lr \nu,\psi_\varepsilon(z-w)\rr$. Since $z\in \supp(\nu)$ implies $|z|\leq R$, then $|z-w|\geq |w|-|z|>R+\varepsilon-R= \varepsilon$. Thus $(\nu * \psi_\varepsilon)(w) =0$. Therefore $\nu *\psi_\varepsilon \in C_c^\infty(\C)$ with $\supp(\nu *\psi_\varepsilon)\subset B(0,R+\varepsilon)$; that is, in particular, it is a compactly supported distribution. Hence, by the previous part of the proof, $\mathcal{C}(\nu *\psi_\varepsilon)\in H(\C \setminus B(0,R+\varepsilon))$.
		
		We claim that $\mathcal{C}(\nu *\psi_\varepsilon)\to \mathcal{C}\nu$ uniformly on compact sets of $\C \setminus B(0,2R)$ as $\varepsilon \to 0$. Note that as distributions,
		\begin{equation*}
			\mathcal{C}(\nu * \psi_\varepsilon) = -\frac{1}{z}*(\nu*\psi_\varepsilon) = \left(-\frac{1}{z}*\nu\right)*\psi_\varepsilon = \mathcal{C}\nu * \psi_\varepsilon.
		\end{equation*}
		
		The argument will follow precisely because, in particular, $\mathcal{C}\nu \in C^\infty(\C \setminus B(0,R))$, and if $z \in K \subset \C\setminus B(0,2R)$, for each $0<\varepsilon<1$, $\supp (\psi_\varepsilon(z-\cdot)) \subset B(z,\varepsilon) \subset \C\setminus B(0,2R-\varepsilon)$.

		

		Taking $\Gamma = \partial B(0,3R)$ and using, from the previous part, that $\mathcal{C}(\nu *\psi_\varepsilon)(\infty) = 0$, we deduce 
		\begin{equation*}
			\mathcal{C}(\nu *\psi_\varepsilon)'(\infty) =\frac{1}{2\pi i} \int_{\Gamma}\mathcal{C}(\nu*\psi_\varepsilon)(w)\ dw \xrightarrow{\phantom{aa}\varepsilon \to 0\phantom{aa}} \frac{1}{2\pi i}\int_{\Gamma}\mathcal{C}\nu(w)\ dw = (\mathcal{C}\nu)'(\infty).
		\end{equation*}
		
		However, since $\nu*\psi_\varepsilon$ is a smooth compactly supported function, it defines a finite complex measure with compact support. That is, we consider the measure $d\mu = (\nu*\psi_\varepsilon)\ d\Ld$. 
		
		Note that both definitions agree in $L^1_{\mathrm{loc}}(\C)$,
		\begin{equation*}
			\mathcal{C}\underbrace{(\nu * \psi_\varepsilon)}_{\text{as a measure}}(z) = \int_{\C}\frac{1}{z-w}\ d(\nu*\psi_\varepsilon)(w) = \int_{\C}\frac{(\nu*\psi_\varepsilon)(w)}{z-w}\ d\Ld(w) = \mathcal{C}\underbrace{(\nu*\psi_\varepsilon)}_{\text{as a $L^1_{\mathrm{loc}}(\C)$}}(z).
		\end{equation*}
		
		Hence, we can apply Theorem \ref{cauchy_mesures} for measures,
		\begin{equation*}
			\mathcal{C}(\nu*\psi_\varepsilon)'(\infty) = -\int_{\C}(\nu * \psi_\varepsilon)(w)\ d\Ld(w) =-\lr \nu*\psi_\varepsilon,1 \rr =-\lr \nu,\psi_\varepsilon*1 \rr
			=-\lr \nu,1\rr,
		\end{equation*}
		which completes the proof.
	\end{proof}
	
	\begin{lemma}\label{cauchy_deltabarra}
		Let $\nu$ be a compactly supported complex distribution that is analytic in a neighbourhood of $\infty$ and satisfies $\nu(\infty) = 0$. Then
		\begin{equation*}
			\mathcal{C}(\overline{\partial}\nu) = -\pi \nu
		\end{equation*}
		in the sense of distributions.
	\end{lemma}
	
	\begin{proof}
		Clearly, $\overline{\partial}\nu$ is a compactly supported complex distribution. Note that
		\begin{equation*}
			\overline{\partial}(\mathcal{C}(\overline{\partial}\nu))=-\pi  \overline{\partial}\nu \Leftrightarrow \overline{\partial}\left[\mathcal{C}(\overline{\partial}\nu)+\pi \nu\right] = 0.
		\end{equation*}
		By Weyl's lemma, $\mathcal{C}(\overline{\partial}\nu)+\pi \nu \in H(\C)$. Moreover, by Theorem \ref{cauchy_distrb} and the hypothesis, $\left(\mathcal{C}(\overline{\partial}\nu)+\pi \nu\right)(\infty) = \mathcal{C}(\overline{\partial}\nu)(\infty)+\pi \nu(\infty) = 0$. Hence this function is bounded. Applying Liouville's theorem, it must be identically zero, which proves the result.
	\end{proof}

	With these results we may rewrite the definition of the analytic capacity in terms of distributions. We first recall the classical definition
	
	\begin{definition}[\textbf{Analytic Capacity}]
		Let $E\subset \C$ be a compact set. We define its analytic capacity as
		\begin{equation*}
			\gamma(E) := \sup\{|f'(\infty)|\ |\ f\in H(\C \setminus E),\ |f|\leq 1\}.
		\end{equation*}
	\end{definition}

	\begin{prop}\label{redef_capacitat}
		Let $E\subset \C$ be a compact set. Then
		\begin{equation*}
			\gamma(E) = \sup \left|\lr T,1\rr \right|,
		\end{equation*}
		where the supremum is taken over all complex distributions supported on $E$ and such that $T*\frac{1}{z}$ defines a function in $L^\infty(\C)$ with $||T*\frac{1}{z}||_{L^\infty(\C)}\leq 1$ (equivalently, $||\mathcal{C} T||_{L^\infty(\C)}\leq 1$). Such distributions are called admissible for $\gamma(E)$.
	\end{prop}
	
	\begin{proof}
		We first prove that $\gamma(E)\leq \sup |\lr T,1\rr|$ for $T$ admissible. Let $f\in H(\C\setminus E)$ with $|f|\leq 1$. Extend $f$ by be zero on $E$ and define the distribution $T = \ob f/\pi$. Then $\supp(T)\subset E$ and
		\begin{equation*}
			T*\frac{1}{z}  = \frac{\ob f}{\pi}*\frac{1}{z} = f*\ob\left(\frac{1}{\pi z}\right) = f*\delta_0 = f.
		\end{equation*}
		Thus $T*\frac{1}{z}\in L^\infty(\C)$ and $ \bigl\| T * \tfrac{1}{z} \bigr\|_{L^\infty(\mathbb{C})} \le 1$. Using Theorem  \ref{cauchy_distrb}, we deduce that $|f'(\infty)|=|(T*\frac{1}{z})'(\infty)| = |\lr T,1\rr|$.
		
		Conversely, let $T\in \D'(\C)$ admissible for $\gamma(E)$. Consider the function $f = T*\frac{1}{z}$. By construction, $|f|\leq 1$, and using Theorem  \ref{cauchy_distrb}, we obtain $f \in H(\C \setminus E)$ and $|f'(\infty)| = |\lr T,1\rr|$. 
		
	\end{proof}
	
	This distributional formulation will be the guiding principle for all capacities throughout this work.
	
	\subsection{Hausdorff Measures and Preliminaries}
	We begin by recalling the definition of Hausdorff measure in $\R^d$.
	
	Let $0\leq s<\infty$ and $0<\delta\leq \infty$. For $A \subset \R^d$, define
	\begin{equation*}
		\mathcal{H}_\delta^s(A) = \inf\bigg\{\sum_{i=1}^{\infty}\text{diam}(A_i)^s\ \bigg|\ A \subset \bigcup_{i=1}^{\infty}A_i,\ \text{diam}(A_i) \leq \delta \bigg\},
	\end{equation*}
	with the convention $0^0 = 1$ and $\text{diam}(\emptyset)=0$.
	
	Since 
	\begin{equation*}
		\mathcal{H}_\delta^s(A) \leq \mathcal{H}_\varepsilon^s(A),\ 0<\varepsilon\leq \delta<\infty,
	\end{equation*}
	we can define the $s$-dimensional Hausdorff measure of $A$ as
	\begin{equation*}
		\mathcal{H}^s(A)= \sup_{\delta>0}\mathcal{H}_\delta^s(A) = \lim_{\delta \to 0}\mathcal{H}_\delta^s(A).
	\end{equation*}
	
	It is well known that $\mathcal{H}^s$ is a Borel regular measure (\cite{Mattila1995}, p.57). Moreover, when $s=d$,
	\begin{equation*}
		\mathcal{H}^d = 2^d \mathcal{L}^d(B(0,1))^{-1}\mathcal{L}^d,
	\end{equation*}
	where $ \mathcal{L}^d(B(0,1))$ stands for the Lebesgue measure of the $d$-dimensional unit ball. 
	
	If one assumes no restriction on the diameter of the sets in the covering, that is, $\delta=\infty$, then $\mathcal{H}^s_\infty$ is called the $s$-dimensional Hausdorff content, and it will be precisely used to relate analytic capacity to Hausdorff measures. 
	
	Moreover we have that for each $0<\delta\leq \infty$,
	\begin{equation*}
		\mathcal{H}^s(A) = 0 \Leftrightarrow \mathcal{H}_\delta^s(A) = 0.
	\end{equation*}
	
	Finally, we introduce the notion of Hausdorff dimension. To this end we state the following well--known lemma
	\begin{lemma}(\cite{Mattila1995}, p.58) For $0\leq s<t$ and $A\subset \R^d$,
		\begin{itemize}
			\item [1.] $\mathcal{H}^s(A)<\infty$, then $\mathcal{H}^t(A)=0$.
			\item [2.] $\mathcal{H}^t(A)>0$, then $\mathcal{H}^s(A)=\infty$.
		\end{itemize}
	\end{lemma}
	
	From this lemma, it is clear that for $0\leq s<d$, $\mathcal{H}^s$ is not a Radon measure, since it is not locally finite. The lemma also shows that there exists a critical exponent separating the values of $s$ for which $\mathcal{H}^s(E)=\infty$ from those for which $\mathcal{H}^s(E) = 0$; this exponent is precisely the Hausdorff dimension. 
	
	We define the Hausdorff dimension of a set $A\subset \R^d$ as
	\begin{align*}
		\dim (A) &= \sup\{s\geq 0\ |\ \mathcal{H}^s(A)>0\} = \sup\{s\geq 0\ |\ \mathcal{H}^s(A)=\infty\}\\
		& = \inf\{t\geq 0\ |\ \mathcal{H}^t(A)<\infty\}= \inf\{t\geq 0\ |\ \mathcal{H}^t(A)=0\}.
	\end{align*}
	
	We set $\dim \emptyset = 0$ to avoid problems whenever any of these sets is empty. It is clear that the dimension is a monotonic increasing function. 
	
	
	With respect to the Hausdorff content one has the following crucial result
	\begin{theorem}[\textbf{Frostman's Lemma}](\cite{Mattila1995}, p.112)\label{frostman}
		Let $0<s\leq d$ and $E\subset \R^d$ be a compact set. Then $\mathcal{H}_\infty^s(E)>0$ if and only if there exists a non-trivial Radon measure $\mu$ supported on $E$ such that $\mu(B(x,r))\leq r^s$ for any ball $B(x,r)\subset \R^d$. Moreover, $\mu$ can be chosen such that $\mu(E)\geq c\mathcal{H}_\infty^s(E)$ where $c>0$ is a constant depending only on $d$. 
	\end{theorem}

	We may introduce an equivalent formulation of Hausdorff measure in terms of dyadic coverings. To this end, we recall the definition of dyadic cubes in $\R^d$.
	
	For each $m\in \mathbb{Z}$, we define $\D_m$ to be the collection of cubes of the form
	\begin{equation*}
		\{x \in \R^d\ |\ k_i2^{-m}\leq x_i <(k_i+1)2^{-m}\ \text{for}\ 1\leq i\leq d\},
	\end{equation*}
	where $k_i \in \mathbb{Z}$ and $x=(x_1,\dots,x_d)$.
	
	For each $m\in \mathbb{Z}$, $\D_m$ forms a partition of $\R^d$. We denote $\D = \bigcup_{m\in \mathbb{Z}}\D_m$ the family of all dyadic cubes. Note that any two dyadic cubes are either disjoint or one is contained in the other.
	
	Let $0\leq s<\infty$ and $0<\delta\leq \infty$. For $A \subset \R^d$, define
	
	\begin{equation*}
		\mathcal{H}_\delta^{s,dy}(A) = \inf\bigg\{\sum_{i=1}^{\infty}\ell(Q_i)^s\ \bigg|\ A \subset \bigcup_{i=1}^{\infty}Q_i,\ (Q_i)_{i\geq 1}\subset \D ,\ \ell(Q_i) \leq \delta \bigg\}.
	\end{equation*}
	
	Note that the cubes $(Q_i)_{i\geq 1}$ may be taken pairwise disjoint.
	
	As before, we define 
	\begin{equation*}
		\mathcal{H}^{s,dy}(A)= \sup_{\delta>0}\mathcal{H}_\delta^{s,dy}(A) = \lim_{\delta \to 0}\mathcal{H}_\delta^{s,dy}(A).
	\end{equation*}
	
	In particular we are interested in proving the following result
	\begin{lemma}
		There exists $C_1,C_2>0$, depending only on $s$ and $d$, such that
		\begin{equation*}
			C_1 \mathcal{H}^{s,dy}_\infty(A) \leq \mathcal{H}^{s}_\infty(A) \leq C_2 \mathcal{H}^{s,dy}_\infty(A),
		\end{equation*}
		for any $A \subset \R^d$. 
	\end{lemma}
	
	\begin{proof}
		Let $\varepsilon>0$ and let $(A_i)_{i\geq 1}$ be an admissible covering for $\mathcal{H}_\infty^s(A)$ with
		\begin{equation*}
			\sum_{i=1}^{\infty}\text{diam}(A_i)^s \leq \varepsilon+ \mathcal{H}_\delta^s(A).
		\end{equation*}
		For each $i\geq 1$, let $A_i \subset B_i$ be an open ball such that
		\begin{equation*}
			r(B_i) = \text{diam}(A_i) + \left(\frac{\varepsilon}{2^i}\right)^{\frac{1}{s}}.
		\end{equation*}
		
		Hence,
		\begin{equation*}
			\sum_{i=1}^{\infty} \text{diam}(B_i)^s  \leq M_s \left(\sum_{i=1}^{\infty} \text{diam}(A_i)^s + \varepsilon\right) \leq M_s\mathcal{H}_\infty^s(A) + 2M_s \varepsilon,
		\end{equation*}
		where $M_s>0$ depends only on $s$.
		
		On the other hand, for each $i\geq 1$, any ball $B_i$ can be covered by $2^d$ dyadic cubes with $\ell(Q)=2^{-k}$, where $2^{-k-1}<r(B_i)\leq 2^{-k}$.
		
		Thus, 
		\begin{equation*}
			\sum_{i=1}^{\infty}\sum_{j=1}^{2^d}\ell(Q_{i,j})^s \leq \sum_{i=1}^{\infty}2^d \text{diam}(B_i)^s \leq 2^dM_s\mathcal{H}_\delta^s(A) + 2M_\delta\varepsilon.
		\end{equation*}
		This shows that $\mathcal{H}_\infty^{s,dy}(A)\leq 2^dM_s\mathcal{H}_\infty^s(A)$.
		
		Conversely, let $\varepsilon>0$ and let $(Q_i)_{i\geq 1}$ be an admissible covering for $\mathcal{H}_\infty^{s,dy}(A)$. For each $i\geq 1$, any dyadic cube $Q_i$ is contained in a ball $B_i$ of radius $r(B_i) = (\sqrt{d}/2)\ell(Q)$. Therefore,
		\begin{equation*}
			\mathcal{H}_\infty^s(A) \leq \sum_{i=1}^\infty\text{diam}(B_i)^s = \sum_{i=1}^{\infty}(2r(B_i))^s = d^{s/2} \sum_{i=1}^{\infty}\ell(Q_i)^s = d^{s/2}(\mathcal{H}_\infty^{s,dy}(A)+\varepsilon),
		\end{equation*}
		which proves that $\mathcal{H}_\infty^s(A) \leq d^{s/2}\ \mathcal{H}_\infty^{s,dy}(A)$ as we wanted.
	\end{proof}
	
	It is immediate to show that $\mathcal{H}_\infty^{s,dy}$ is comparable to 
	\begin{equation*}
		\inf\bigg\{\sum_{i=1}^{\infty}\ell(Q_i)^s\ \bigg|\ A \subset \bigcup_{i=1}^{\infty}\mathring{Q_i},\ (Q_i)_{i\geq 1}\subset \D \bigg\},
	\end{equation*}
	which means that when working with compact sets we may assume that the coverings are finite.
	
	The following lemma provides a smooth partition of unity adapted to a finite family of dyadic cubes, which will be useful in proofs below.
	
	\begin{lemma}(\cite{HarveyPolking1970}, p.43)\label{harvey_polk_func}
		Let $(Q_i)_{i=1}^{N}$ be a finite collection of disjoint dyadic cubes in $\R^d$. Then there exist functions $\varphi_i \in \mathcal{C}_c^\infty(\R^d)$, $1\leq i\leq N$, with $\mathrm{supp}(\varphi_i)\subset \frac{3}{2}Q_i$ and 
		\begin{equation*}
			\sum_{i=1}^{N}\varphi_i(x) = 1,\quad \forall x \in \bigcup_{i=1}^{N}Q_i.
		\end{equation*}
		Moreover, for every multi-index $\alpha \in \mathbb{N}^d$, there exists a constant $C_\alpha>0$, depending only on $\alpha$, such that 
		\begin{equation*}
			\left|\partial^\alpha \varphi_i(x)\right|\leq C_\alpha \ell(Q_i)^{-|\alpha|},\quad \forall x \in \R^d\ \text{and}\ 1\leq i \leq N.
		\end{equation*}
	\end{lemma}

	\subsection{Hausdorff content estimates for the analytic capacity}
	
	Using the tools developed in previous sections, we may now state the first result that connects analytic capacity with Hausdorff measures. The original argument goes back to Painlevé, nevertheless, the proof we present uses the distribution formulation of analytic capacity. In a sense, this procedure will serve as a template for the forthcoming sections.  
	
	\begin{theorem}\label{estimacio_hausdorf_analitica}
		Let $E\subset \C$ be a compact set and let $s>1$. There exists $C>0$ and $C(s)>0$, depending only on $s$, such that
		\begin{equation*}
			C(s)\mathcal{H}_\infty^s(E)^{\frac{1}{s}}\leq\gamma(E) \leq C\mathcal{H}_\infty^1(E).
		\end{equation*}
	\end{theorem}

	\begin{proof}
		We first prove the right-hand inequality. Fix $\varepsilon>0$. Since $E$ is compact, let $(Q_i)_{i=1}^{N}$ be a finite admissible covering for $\mathcal{H}_\infty^{1,dy}(E)$ such that $\sum_{i=1}^N\ell(Q_i)\leq \mathcal{H}_\infty^{1,dy}(E)+\varepsilon$.
		
		Let $(\varphi_i)_{i=1}^N$ be the functions given by Lemma \ref{harvey_polk_func} associated with the dyadic family $(Q_i)_{i=1}^{N}$.  Note that, by construction, $\sum_{n=1}^{N}\varphi_i \equiv 1$ on $\bigcup_{i=1}^{N}\frac{3}{2}Q_i$, that is, this sum is constant one in an open neighbourhood of $E$.
		
		Let $T$ be admissible for $\gamma(E)$. Using the reproducing formula \ref{repr_form_1}, we obtain
		\begin{align*}
			|\lr T,1 \rr| &= \left|\lr T, \sum_{i=1}^{N}\varphi_i \rr \right|  \leq \sum_{i=1}^{N} |\lr T,\varphi_i\rr|= \sum_{i=1}^{N}\left|\lr T, \overline{\partial}\left(\frac{1}{\pi z}*\varphi_i\right)\rr\right| =\sum_{i=1}^{N}\left|\lr T, \frac{1}{\pi z}*\overline{\partial}(\varphi_i)\rr\right|\\
			&=\sum_{i=1}^N\left|\lr T*\wdc{\left(\frac{1}{\pi z}\right)},\overline{\partial}(\varphi_i)\rr\right| = \frac{1}{\pi}\sum_{i=1}^N\left|\lr T*\frac{1}{z},\overline{\partial}
			(\varphi_i)\rr\right|\leq \frac{1}{\pi}\sum_{i=1}^N\int_{\C}\left|T*\frac{1}{z}\right||\overline{\partial}\varphi_i|\ d\Ld\\
			&\leq \frac{1}{\pi}\left|\left|T*\frac{1}{z}\right|\right|_{L^\infty(\C)}\sum_{i=1}^N\int_{\frac{3}{2}Q_i}||\overline{\partial}\varphi_i||_{L^\infty(\C)}\ d\Ld \lesssim \sum_{i=1}^N\int_{\frac{3}{2}Q_i}\ell(Q_i)^{-1}\ d\Ld(w) \lesssim \sum_{i=1}^N\ell(Q_i)\\
			&\leq \mathcal{H}_\infty^{1,dy}(E)+\varepsilon.
		\end{align*}
		Since $\varepsilon>0$ is arbitrary and $\mathcal{H}_\infty^{1,dy}\approx \mathcal{H}_\infty^{1}$, the right-hand inequality is proved.
		
		For the other inequality, suppose $\mathcal{H}_\infty^s(E)>0$, otherwise, there is nothing to prove. By Frostman's lemma \ref{frostman}, there exists a measure $\mu$ supported on $E$ such that $\mu(B(x,r))\leq r^s$ for any ball $B(x,r)\subset \C$, and $\mu(E)\geq c\mathcal{H}_\infty^s(E)$ for some absolute constant $c>0$. Consider the distribution given by $\mu$. 
		
		
		
		We know that $\mu*\frac{1}{z}$ defines a function in $L^1_{\mathrm{loc}}(\C)$. We need to estimate $\left|\left|\mu*\frac{1}{z}\right|\right|_{L^\infty(\C)}$, for any $z \in \C$,
		\begin{align*}
			|\mathcal{C}\mu(z)| &\leq \int_\C \frac{1}{|w-z|}\ d\mu(w) = \int_0^\infty \mu(\{w\in C\ |\ |w-z|^{-1}>t\})\ dt\\
			&= \int_0^\infty \mu(B(z,t^{-1}))\ dt \leq \int_0^\infty \min(\mu(E),t^{-s})\ dt\\
			&= \int_0^{\mu(E)^{-\frac{1}{s}}} \mu(E)\ dt + \int_{\mu(E)^{-\frac{1}{s}}}^{\infty} \frac{1}{t^s}\ dt = \frac{s}{s-1}\mu(E)^{1-\frac{1}{s}}.
		\end{align*}
		
		Define,
		\begin{equation*}
			T = \frac{\mu}{\frac{s}{s-1}\mu(E)^{1-\frac{1}{s}}}.
		\end{equation*}
		Then $T$ is admissible for $\gamma(E)$ and,
		
		\begin{equation*}
			\gamma(E) \geq |\lr T,1\rr|= \frac{\mu(E)}{ \frac{s}{s-1}\mu(E)^{1-\frac{1}{s}}} = \frac{s-1}{s}\mu(E)^{\frac{1}{s}}\geq c\frac{s-1}{s}\mathcal{H}_\infty^s(E)^{\frac{1}{s}}.
		\end{equation*}
		
	\end{proof}
	
	From this theorem we can deduce the following for any compact set $E\subset \C$:
	\begin{itemize}
		\item If $\text{dim}(E)>1$, choose $1<s<\text{dim}(E)$. Then $\gamma(E)\geq C(s) \mathcal{H}_\infty^s(E)^{\frac{1}{s}}>0$.

		\item If $\text{dim}(E)<1$, then $\mathcal{H}^1(E)=0$ and therefore $\mathcal{H}^1_\infty(E)=0$, which implies $\gamma(E)=0$.
	\end{itemize}
	
	The above characterization shows that the critical dimension for analytic capacity is one. On the other hand, if $\gamma(E)>0$ we can conclude that
	\begin{equation*}
		0<\gamma(E)\leq C\mathcal{H}^1_\infty(E)\leq C\mathcal{H}^1(E).
	\end{equation*}
	
	Therefore, the remaining question is whether $\mathcal{H}^1(E)>0$ implies $\gamma(E)>0$. The answer is negative, as shown Vitushkin in the 1960s.

	\subsection{The BMO variant of analytic capacity}
	
	As mentioned above, it is also of independent interest to consider variants of analytic capacity involving different norms. To this end, we briefly introduce the space $\mathrm{BMO}(\R^d)$ and some of its basic properties.
	
	\begin{definition} Let $f \in L^1_{\mathrm{loc}}(\R^d)$. We define the sharp maximal function of $f$ by
		\begin{equation*}
			M^\#f (x) = \sup_{x \in Q}\frac{1}{|Q|}\int_Q|f-f_Q|\ dy
		\end{equation*}
		where the supremum is taken over all cubes $Q$ containing $x$ and where
		\begin{equation*}
			f_Q = \frac{1}{|Q|}\int_Q f\ dy.
		\end{equation*}
		We then define
		\begin{equation*}
			\mathrm{BMO}(\R^d) = \{f \in L^1_{\mathrm{loc}}\ |\ M^\#f \in L^\infty(\R^d)\},
		\end{equation*}
		and set $||f||_{\mathrm{BMO}(\R^d)} = ||M^\#f||_{L^\infty(\R^d)}$.
	\end{definition}

	If $f \in \mathrm{BMO}(\R^d)$ and $||f||_{\mathrm{BMO}(\R^d)} = 0$, then for every $x \in \R^d$,
	\begin{equation*}
		M^\#f (x) = \sup_{x \in Q}\frac{1}{|Q|}\int_Q|f-f_Q|\ dy  = 0.
	\end{equation*}
	
	This implies that for every cube $Q\subset \R^d$,
	\begin{equation*}
		\frac{1}{|Q|}\int_{Q}|f-f_Q|\ dy = 0
	\end{equation*}
	and therefore $f=f_Q$ almost everywhere in $Q$. In particular, if we take the cubes $Q_N=[-N,N]^d$, for $N\geq 1$, we obtain $f(x)= f_{Q_N}$ for almost every $x\in Q_N$. Since $N$ is arbitrary, it follows that $f$ is constant almost everywhere in $\R^d$.
	
	For this reason, it is customary to consider the space $\mathrm{BMO}(\R^d)$ modulo constant functions. In this case, $||\cdot||_{\mathrm{BMO}(\R^d)}$ defines a norm on $\mathrm{BMO}(\R^d)$ and the resulting space is Banach (\cite{Duoandikoetxea2001}, p. 117).


	\begin{lemma}\label{lemma_1_bmo}
		Let $f \in L^1_{\mathrm{loc}}(\R^d)$. Then
		\begin{equation*}
			\frac{1}{2}||f||_{\mathrm{BMO}(\R^d)} \leq \sup_{Q}\inf_{a \in \C}\frac{1}{|Q|}\int_Q|f(x)-a|\ dx \leq ||f||_{\mathrm{BMO}(\R^d)}.
		\end{equation*}
	\end{lemma}
	\begin{proof}
		Note that for each cube $Q\subset \R^d$ we have
		\begin{equation*}
			\frac{1}{|Q|}\int_Q|f-f_Q| \geq \inf_{a\in \C}\frac{1}{|Q|}\int_Q|f-a|.
		\end{equation*}
		Thus
		\begin{equation*}
			||f||_{\mathrm{BMO}(\R^d)} = \sup_Q \frac{1}{|Q|}\int_Q|f-f_Q| \geq \sup_Q \inf_{a\in \C}\frac{1}{|Q|}\int_Q|f-a|.
		\end{equation*}
		
		On the other hand, for every cube $Q\subset \R^d$ and every $a \in \C$,
		\begin{align*}
			\int_Q|f(x)-f_Q|\ dx &\leq  \int_Q|f(x)-a|\ dx +  \int_Q|a-f_Q|\ dx= \int_Q |f(x)-a|\ dx +\int_Q\left|a-\frac{1}{|Q|}\int_Q f\ dx \right|\ dx\\
			& \leq \int_Q|f(x)-a|\ dx + \int_Q\left(\frac{1}{|Q|}\int_Q|a-f(x)|\ dx\right)\ dx = 2\int_Q|f(x)-a|\ dx.
		\end{align*}
		Thus
		\begin{equation*}
			\frac{1}{2} \frac{1}{|Q|}\int_Q|f(x)-f_Q|\ dx \leq  \inf_{a \in \C}\frac{1}{|Q|}\int_Q|f(x)-a|\ dx.
		\end{equation*}
		Taking the supremum over all cubes $Q\subset \R^d$ yields
		\begin{equation*}
			\frac{1}{2}||f||_{\mathrm{BMO}(\R^d)}  \leq \sup_Q \inf_{a \in \C}\frac{1}{|Q|}\int_Q|f-a|,
		\end{equation*}
		which prove the left-hand inequality.
	\end{proof}
	
	\begin{corollary}\label{ajuda_bmo}
		Let $f \in L^1_{\mathrm{loc}}(\R^d)$. Suppose that there exists a constant $C>0$ such that for every ball $B(y,r)\subset \R^d$ there exists $a\in \C$ satisfying 
		\begin{equation*}
			\frac{1}{|B(y,r)|}\int_{B(y,r)}|f(x)-a|\ dx \leq C.
		\end{equation*}
		Then $f \in \mathrm{BMO}(\R^d)$, and $||f||_{\mathrm{BMO}(\R^d)}\leq c_dC$, where $c_d>0$ is a constant depending only on the dimension $d$.
	\end{corollary} 
	
	\begin{proof}
		Let $Q\subset \R^d$ be any cube and denote by $x_Q$ its center. Choose $y\in \R^d$ and $r>0$ so that the hypothesis holds and $Q \subset B(y,r)\subset B(x_Q,\text{diam}(Q))$. Then,
		\begin{equation*}
			\frac{1}{|Q|}\int_{Q}|f(x)-a|\ dx \leq \frac{|B(y,r)|}{|Q|}\frac{1}{|B(y,r)|}\int_{B(y,r)}|f(x)-a|\ dx \leq \frac{|B(x_Q,\text{diam}(Q))|}{|Q|}C \leq c_d C, 
		\end{equation*}
		and the conclusion follows using the previous Lemma  \ref{lemma_1_bmo}.
	\end{proof}

	
	
	Motivated by the work of Verdera \cite{Verdera1986BMORA}, we introduce a $\mathrm{BMO}$ variant of analytic capacity.
	
	\begin{definition}[\textbf{The $\mathrm{BMO}$ variant of the analytic capacity}]
		Let $E\subset \C$ be a compact set. We define
		\begin{equation*}
			\gamma_{\mathrm{BMO}}(E) 
			:= \sup  
			\bigl| \langle T, 1 \rangle \bigr|,
		\end{equation*}
		where the supremum is taken over all complex distributions $T$ supported on $E$ and such that $T*\frac{1}{z}$ defines a function in $\mathrm{BMO}(\C)$ with $||T*\frac{1}{z}||_{\mathrm{BMO}(\C)}\leq 1$. Such distributions are called admissible for $\gamma_{\mathrm{BMO}}(E)$.
	\end{definition}
	
	Our goal in this subsection is to prove an estimate involving the one dimensional Hausdorff content in the same spirit as in theorem  \ref{estimacio_hausdorf_analitica}. The result read as follows
	
	\begin{theorem}\label{estimacio_cap_analitica_bmo}(\cite{Verdera1986BMORA}, p.288)
		Let $E \subset \C$ be a compact subset. Then 
		\begin{equation*}
			\frac{1}{C}\mathcal{H}^1_\infty(E)\leq \gamma_{\mathrm{BMO}}(E) \leq C \mathcal{H}^1_\infty(E),
		\end{equation*}
		for some absolute constant $C>0$.
	\end{theorem}
	
	We first need the following key lemma
	
	\begin{lemma}(\cite{Kaufman_1982})\label{mesura_bmo}
		Let $\mu$ be a finite measure such that $\mu(B(w,r))\leq r$ for every ball $B(w,r)\subset \C$. Then
		\begin{equation*}
			||\mathcal{C}\mu||_{\mathrm{BMO}(\C)}\leq C 
		\end{equation*}
		for some absolute constant $C>0$.
	\end{lemma}
	\begin{proof}
		Fix $\mu$ as in the hypothesis and recall that
		\begin{equation*}
			\mathcal{C}\mu(z) = \int_{\C}\frac{1}{\xi-z}\ d\mu(\xi).
		\end{equation*}
		We prove that there exists a constant $C>0$ such that for every ball $B(w,r)\subset \C$ there exists $a \in \C$ satisfying
		\begin{equation*}
			\frac{1}{|B(w,r)|}\int_{B(w,r)}|\mathcal{C}\mu(z)-a|\ d\Ld(z) \leq C.
		\end{equation*}
		
		Fix a ball $B=B(w,r)$ and denote $B^*=B(w,2r)$. Consider the decomposition $\mathcal{C}\mu (z) = g_1(z)+g_2(z)$, where
		\begin{align*}
			g_1(z) &= \int_{B^*}\frac{1}{\xi-z}\ d\mu(\xi),\\
			g_2(z) &= \int_{\C\setminus B^*}\frac{1}{\xi-z}\ d\mu(\xi).
		\end{align*}
		
		Using Tonelli's theorem and the growth of $\mu$, we obtain
		\begin{align*}
			\frac{1}{|B|}\int_B |g_1(z)|\ d\Ld(z) &\leq \frac{1}{|B|}\int_B \int_{B^*}\frac{1}{|z-\xi|}\ d\mu(\xi)d\Ld(z) = \frac{1}{|B|}\int_{B^*}\int_{B} \frac{1}{|z-\xi|}\ d\Ld(z)d\mu(\xi)\\
			&\leq C\ \frac{r}{|B|}\mu(B^*)\leq C.
		\end{align*}
		
		On the other hand, let $a = g_2(w)$. Then
		\begin{equation*}
			g_2(z)-a = \int_{\C\setminus B^*} \left(\frac{1}{z-\xi}-\frac{1}{w-\xi}\right)\ d\mu(\xi).
		\end{equation*}
		
		For $z\in B$ and $\xi \notin B^*$, $|z-\xi| \geq \frac{|w-\xi|}{2}$, thus
		\begin{equation*}
			\left|\frac{1}{z-\xi}-\frac{1}{w-\xi}\right|\leq C\ \frac{|z-w|}{|\xi-w|^2}\leq C\ \frac{r}{|\xi-w|^2}.
		\end{equation*}
		
		Therefore
		\begin{equation*}
			|g_2(z)-a|\leq C\ r \int_{\C \setminus B^*} \frac{1}{|\xi-w|^2}\ d\mu(\xi).
		\end{equation*}
		
		We split the domain of integration into dyadic annuli $A_k =\{\xi \in \C\ |\ 2^kr\leq |\xi-w|<2^{k+1}r \}$ for $k\geq 1$. Then
		\begin{equation*}
			\int_{A_k}\frac{1}{|\xi-w|^2}\ d\mu(\xi) \leq \frac{\mu\left(B(w,2^{k+1}r)\right)}{(2^kr)^2}\leq \frac{2^{k+1}r}{(2^k r)^2}\leq  \frac{C\ 2^{-k}}{r}. 
		\end{equation*}
		Summing over $k$, $|g_2(z)-a|\leq C$. Thus
		\begin{equation*}
			\frac{1}{|B|}\int_B |g_2(z)-a|\ d\Ld(z)\leq C.
		\end{equation*}
		
		Combining the estimates for $g_1$ and $g_2$ we obtain 
		\begin{equation*}
			\frac{1}{|B|}\int_B |\mathcal{C}\mu(z)-a|\ d\Ld(z)\leq C.
		\end{equation*}
		By Corollary \ref{ajuda_bmo}, $||\mathcal{C}\mu||_{\mathrm{BMO}(\C)}\leq C$.
		
	\end{proof}
	We now use Lemma \ref{mesura_bmo} to prove Theorem \ref{estimacio_cap_analitica_bmo}
	\begin{proof}[Proof of Theorem \ref{estimacio_cap_analitica_bmo}]
		Suppose $\mathcal{H}^1_\infty(E)>0$, otherwise there is nothing to prove. Using Frostman's lemma there exists a finite measure $\mu$ supported on $E$ such that $\mu(E) \geq c\mathcal{H}^1_\infty(E)$, for some absolute constant $c>0$, and $\mu(B(z,r))\leq r$ for any ball $B(z,r)\subset \C$.
		
		Now we consider the distribution given by $\mu$. Using Lemma \ref{mesura_bmo}, there exists some absolute constant $C>0$ such that $||\mathcal{C}\mu||_{\mathrm{BMO}(\C)}\leq C$.
		
		
		Hence, considering $T=\frac{\mu}{C}$, $T$ is admissible for $\gamma_{\mathrm{BMO}(\C)}(E)$. Therefore,
		
		\begin{equation*}
			\gamma_{\mathrm{BMO}(\C)}(E)\geq |\lr T,1\rr| = \frac{\mu(E)}{C}\geq \frac{c}{C}\mathcal{H}_\infty^1(E).
		\end{equation*}
		
		For the upper bound, we proceed very similar as in theorem \ref{estimacio_hausdorf_analitica}. Fix $\varepsilon>0$ and let $(Q_i)_{i=1}^{N}$ be a finite admissible covering for $\mathcal{H}_\infty^{1,dy}(E)$ such that $\sum_{i=1}^N\ell(Q_i)\leq \mathcal{H}_\infty^{1,dy}(E)+\varepsilon$.

		Consider the partition of unity $(\varphi_i)_{i=1}^N$ from Lemma \ref{harvey_polk_func}, associated with the dyadic family $(Q_i)_{i=1}^{N}$, and let $(\mathcal{C}T)_Q$ denote the average of $\mathcal{C}T$ over $Q$.
		
		Then, using the reproducing formula \ref{repr_form_1}, integrating by parts and using the fact that $\int_{\C}|\overline{\partial}\varphi_i(z)|\ d\Ld(z)=0$ allows us to subtract a constant, we have
		\begin{align*}
			\left|\lr T, 1\rr\right|&\leq \sum_{i=1}^{N}\left|\lr T*\frac{1}{z}, \ob\left(\varphi_{i}\right)\rr \right|=\sum_{i=1}^{N}\left|\int_{\C}\left(T*\frac{1}{z}\right)(w)\ob\left(\varphi_{i}\right)(w)\ d\Ld(w)\right|\\
			&=\sum_{i=1}^{N}\left|\int_{Q_i}(\mathcal{C}T(w)-(\mathcal{C}T_{Q_i})(w))\ob\left(\varphi_{Q_i}\right)(w)\ d\Ld(w)\right|\\
			&\leq \sum_{n=1}^{N}||\overline{\partial}( \varphi_{Q_i})||_{L^\infty(\C)}\frac{|Q_i|}{|Q_i|}\int_{Q_i}|\mathcal{C}T(w)-(\mathcal{C}T_{Q_i})(w)|\ d\Ld(w)\\
			&\lesssim \sum_{i=1}^{N}\frac{1}{\ell(Q_i)}\ell(Q_i)^2||\mathcal{C}T||_{\mathrm{BMO}(\R^d)}=\sum_{i=1}^{N}\ell(Q_i)\lesssim_d \mathcal{H}^1_\infty(E)+\varepsilon.
		\end{align*}
		Since $\varepsilon>0$ is arbitrary we conclude that $\gamma_{\mathrm{BMO}(\C)}(E)\lesssim \mathcal{H}^1_\infty(E)$.
		
	\end{proof}
	
	\subsection{The $\mathrm{Lip}(s)$ variant of analytic capacity}
	
	Capacities associated to Lipschitz norms appeared naturally in problems of rational approximations (see Melnikov \cite{Melnikov1969}). In this section we introduce the capacity associated to $\text{Lip}(s)$.
	
	We begin by recalling the definition of the space of Lipschitz functions of order $s$, $\text{Lip}(s)$.
	
	\begin{definition}
		Let $0<s<1$. A function $f\colon \R^d\to \C$ belongs to $\mathrm{Lip}(s)$ if 
		\begin{equation*}
			||f||_{\text{Lip}(s)}:=\sup_{\substack{x,y\in\mathbb{R}^d\\ x\neq y}}
			\frac{|f(x)-f(y)|}{|x-y|^{s}}<\infty.
		\end{equation*}
	\end{definition}

	We may define
	
	\begin{definition}[\textbf{$\text{Lip}(s)$ variant of the analytic capacity}]
		Let $E\subset \C$ be a compact set. We define
		\begin{equation*}
			\gamma_{\mathrm{Lip}(s)}(E) 
			:= \sup  
			\bigl| \langle T, 1 \rangle \bigr|,
		\end{equation*}
		where the supremum is taken over all complex distributions supported on $E$ and such that $T*\frac{1}{z}$ defines a function in $L^1_{\mathrm{loc}}(\C)$ with $||T*\frac{1}{z}||_{\mathrm{Lip}(s)}\leq 1$. Such distributions are called admissible for $\gamma_{\mathrm{Lip}(s)}(E)$.
	\end{definition}
	
	The main goal of this section is to characterize the $\text{Lip}(s)$ variant of analytic capacity in terms of Hausdorff content. More precisely, we have the following result.
	
	\begin{theorem}(\cite{Melnikov1969}, p.117)\label{haus_analy_lip}
		Let $E\subset \C$ be a compact set and let $0<s<1$. Then there exists a constant $C(s)>0$, depending only on $s$, such that
		\begin{equation*}
			\frac{1}{C(s)}\mathcal{H}_{\infty}^{1+s}(E) \leq \gamma_{\text{Lip}(s)}(E) \leq C(s) \mathcal{H}_{\infty}^{1+s}(E).
		\end{equation*}
	\end{theorem}
	The proof presented here differs from the original one in the sense that our approach is purely real-variable. This will allow us to extend the result later to Riesz kernels of homogeneity $0<\alpha< d$ in $\R^d$. For the proof of Theorem \ref{haus_analy_lip} we need the following lemma.
	
	\begin{lemma}\label{lip_s_analytic_lemma}
		Let $0<s<1$ and let $\mu$ be a finite measure on $\C$ such that $\mu(B(w,r))\leq r^{1+s}$ for every ball $B(w,r)\subset \C$. Then $\mathcal{C}\mu$ admits a representative in $\mathrm{Lip}(s)$ and there exists a constant $C(s)>0$, depending only on $s$, such that
		\begin{equation*}
			||\mathcal{C}\mu||_{\mathrm{Lip}(s)}\leq C(s).
		\end{equation*}
	\end{lemma}
	
	\begin{proof}
		Recall that
		\begin{equation*}
			\mathcal{C}\mu(z) = \int_{\C}\frac{1}{\xi-z}\ d\mu(\xi) \in L^1_{\text{loc}}(\C).
		\end{equation*}
		
		We define $\mathcal{C}\mu$ by the above integral  whenever it converges absolutely, which happens almost everywhere, and set it equal to zero otherwise. We will prove the Lipschitz estimate for almost every pair of points $z,z'\in \C$; this will show that $\mathcal{C}\mu$ admits a representative in $\text{Lip}(s)$.
		
		Let $z\neq z' \in \C$ for which the above integral converges absolutely. Set $\rho = |z-z'|$. Define
		\begin{align*}
			A_0 &= \{\xi \in \C\ |\ |\xi -z|< 3\rho\}=B(z,3\rho),\\
			A_k &= \{\xi \in \C\ |\ 2^k\rho \leq |\xi -z|< 2^{k+1}\rho\},\ k\geq 1.
		\end{align*}
		
		Then $\C = \bigcup_{k=0}^{\infty}A_k$. Therefore,
		\begin{equation*}
			|\mathcal{C}\mu(z)-\mathcal{C}\mu(z')| = \int_{\C}\left|\frac{1}{\xi-z}-\frac{1}{\xi-z'}\right|\ d\mu(\xi) \leq \sum_{k=0}^{\infty}\int_{A_k}\left|\frac{1}{\xi-z}-\frac{1}{\xi-z'}\right|\ d\mu(\xi).
		\end{equation*}
		For $k=0$,
		\begin{equation*}
			\int_{A_0}\left|\frac{1}{\xi-z}-\frac{1}{\xi-z'}\right|\ d\mu (\xi) \leq \int_{A_0} \left|\frac{1}{\xi-z}\right|\ d\mu (\xi)+\int_{A_0} \left|\frac{1}{\xi-z'}\right|\ d\mu (\xi).
		\end{equation*}
		For the first integral,
		\begin{align*}
			\int_{A_0} \left|\frac{1}{\xi-z}\right|\ d\mu (\xi) &= \int_{0}^{\infty}\mu\left(B(z,3\rho)\cap B\left(z,\frac{1}{t}\right)\right)\ dt\\
			&= \int_{0}^{\frac{1}{3\rho}}\mu\left(B(z,3\rho)\right)\ dt +\int_{\frac{1}{3\rho}}^{\infty}\mu\left(B\left(z,\frac{1}{t}\right)\right)\ dt\\
			&\leq \frac{(3\rho)^{1+s}}{3\rho} + \int_{\frac{1}{3\rho}}^{\infty}t^{-(1+s)}\ dt\\
			&\lesssim_s  \rho^{s},
		\end{align*}
		by using the growth condition of $\mu$.
		
		For the second integral, note that if $\xi \in B(z,3\rho)$, $|\xi-z'|\leq |\xi-z|+|z-z'|\leq 4\rho$ and therefore,
		

		\begin{equation*}
			\int_{A_0} \left|\frac{1}{\xi-z'}\right|\ d\mu (\xi) \leq \int_{B(z',4\rho)} \left|\frac{1}{\xi-z'}\right|\ d\mu (\xi)\lesssim_s \rho^s,
		\end{equation*}
		arguing as in the previous inequality.

		Now for each $k\geq 1$,
		\begin{equation*}
			|\xi-z'|\geq |\xi-z|-|z-z'|\geq 2^k\rho-\rho = (2^k-1)\rho,
		\end{equation*}
		and therefore,
		\begin{equation*}
			\left|\frac{1}{\xi-z}-\frac{1}{\xi-z'}\right| \leq \frac{\rho}{|\xi-z||\xi-z'|}\leq \frac{1}{2^k}\frac{1}{|\xi-z|}.
		\end{equation*}
		Hence,
		\begin{align*}
			\int_{A_k}\left|\frac{1}{\xi-z}-\frac{1}{\xi-z'}\right|\ d\mu (\xi) &\leq \frac{1}{2^k}\int_{A_k}\left|\frac{1}{\xi-z}\right|\ d\mu (\xi)\\
			&=\frac{1}{2^k}\int_{0}^{\infty}\mu\left(\{2^k\rho\leq|\xi-z|< 2^{k+1}\rho\}\cap B\left(z,\frac{1}{t}\right)\right)\ dt\\
			&\leq \frac{1}{2^k}\int_{0}^{\infty}\mu\left(B(z,2^{k+1}\rho)\cap B\left(z,\frac{1}{t}\right)\right)\ dt\\
			&\leq \frac{1}{2^k}\left(\int_{0}^{\frac{1}{2^{k+1}\rho}}\mu\left( B\left(z,\frac{1}{t}\right)\right)\ dt\ +\  \int_{\frac{1}{2^{k+1}\rho}}^{\infty}\mu\left(B(z,2^{k+1}\rho)\right)\ dt\ \right)\\
			&\leq \frac{1}{2^k}\left(\int_{0}^{\frac{1}{2^{k+1}\rho}}t^{-(1+s)}\ dt\ +\  \frac{(2^{k+1}\rho)^{1+s}}{2^{k+1}\rho} \right)\\ 
			&\lesssim_s \rho^s2^{k(s-1)}.
		\end{align*}
		
		Since $0<s<1$, $\sum_{k\geq1} 2^{k(s-1)}$ converges, and hence
		\begin{equation*}
			|\mathcal{C}\mu(z)-\mathcal{C}\mu(z')|\leq \sum_{k=0}^{\infty} \int_{A_k}\left|\frac{1}{\xi-z}-\frac{1}{\xi-z'}\right|\ d\mu (\xi) \lesssim_s |z-z'|^s,
		\end{equation*}
		for $a.e.$ pair $z,z'\in \C$.
		It follows that $\mathcal{C}\mu$ admits a representative in $\text{Lip}(s)$ and
		\begin{equation*}
			\frac{|\mathcal{C}\mu(z)-\mathcal{C}\mu(z')|}{|z-z'|^s} \leq C(s).
		\end{equation*}
		This completes the proof.
		
	\end{proof}

	\begin{proof}[Proof of Theorem \ref{haus_analy_lip}]
		For the lower bound, assume that $\mathcal{H}_\infty^{1+s}(E)>0$. By Frostman's lemma \ref{frostman} there exists a finite measure $\mu$ with compact support in $E$ such that $\mu(E)\geq c\mathcal{H}_\infty^{1+s}(E)$, for some absolute constant $c>0$, and $\mu(B(w,r))\leq r^{1+s}$ for every ball $B(w,r) \subset \C$. By Lemma \ref{lip_s_analytic_lemma} the Cauchy transform $\mathcal{C}\mu$ admits a representative in $\text{Lip}(s)$ and satisfies $||\mathcal{C}\mu||_{\text{Lip}(s)}\leq C(s)$. Then the distribution $T = \frac{\mu}{C(s)}$ is admissible for $\gamma_{\text{Lip}(s)}(E)$. Therefore
		\begin{equation*}
			\gamma_{\text{Lip}(s)}(E) \geq |\lr T,1\rr| \geq \frac{\mu(E)}{C(s)} \geq \frac{c}{C(s)}\ \mathcal{H}^{1+s}_\infty(E).
		\end{equation*}

		For the upper bound, let $\varepsilon>0$ and $(Q_i)_{i=1}^{N}$ a finite admissible covering for $\mathcal{H}_\infty^{1+s,dy}(E)$ such that $\sum_{i=1}^N\ell(Q_i)^{1+s}\leq \mathcal{H}_\infty^{1+s,dy}(E)+\varepsilon$. Let $(\varphi_i)_{i=1}^N$ be the smooth partition of unity subordinate to the covering $(Q_i)_{i=1}^N$ described in Lemma \ref{harvey_polk_func}. For each $1\leq n\leq N$, let $z_n \in Q_n$.
		
		Let $T$ be a distribution admissible for $\gamma_{\mathrm{Lip}(s)}(E)$. Then using the reproducing formula \ref{repr_form_1} together with the fact that $\int_{\C} \overline{\partial}\varphi_i(z)\ d\Ld(z) = 0$ allows us to subtract a constant $(\mathcal{C}T)_{Q_i}$, we have
		\begin{align*}
			\left|\langle T,1\rangle \right| &\leq  \sum_{n=1}^{N}\left|\lr T*\frac{1}{z},\overline{\partial}\varphi_n\rr \right|=\sum_{n=1}^{N}\left|\int_{\C}\mathcal{C}T(z)\overline{\partial}\varphi_n\ d\mathcal{L}^2(z)\right|\\
			&\leq \sum_{n=1}^{N}\int_{\C}|\mathcal{C}T(z)-\mathcal{C}T(z_n)||\overline{\partial}\varphi_n|\ d\mathcal{L}^2(z) \lesssim \sum_{n=1}^{N}\frac{1}{l(Q_n)}\int_{Q_n}|\mathcal{C}T(z)-\mathcal{C}T(z_n)|\ d\mathcal{L}^2(z)\\
			& \leq \sum_{n=1}^{N}\frac{1}{l(Q_n)}\int_{Q_n}|z-z_n|^s\ d\mathcal{L}^2(z).
		\end{align*}
		Note that if $z\in Q_n$, then $|z-z_n|\leq \text{diam}(Q_n)\leq \sqrt{2}\ell(Q_n)$. Thus,
		\begin{align*}
			\left|\langle T,1\rangle \right| & \lesssim \sum_{n=1}^{N}\frac{\ell(Q_n)^s}{\ell(Q_n)}\ell(Q_n)^2 \leq \sum_{n=1}^{N}\ell(Q_n)^{1+s}\lesssim_s \mathcal{H}_{\infty}^{1+s}(E) + \varepsilon,
		\end{align*}
		and since $\varepsilon>0$ is arbitrary we are done.

	\end{proof}
	
	\section[On the $L^2$-boundedness of the $\alpha$-Riesz Transform]{On the $L^2$-boundedness of the $\alpha$-Riesz Transform}
	
	The main goal of this section is to introduce the $\alpha$-Riesz transform and study criteria for its $L^2(\mu)$-boundedness with respect to non-doubling measures $\mu$. In particular, we will establish, for $0<\alpha\leq 1$, a $T1$ theorem for the $\alpha$-Riesz transform using the so-called symmetrization of its kernel and techniques of non-homogeneous Calderón-Zygmund theory. Moreover, we state a $Tb$ theorem that will be essential in Section~5.
	

	\subsection{ The $\alpha$-Riesz Transform, Non-Homogeneous Calderón-Zygmund Theory and the Good Lambda Method}
	
	Before developing the general theory, we introduce the central object of study. We define a family of operators that generalise the Cauchy transform to higher dimensions and non-integer homogeneities. 
	
	\begin{definition}(\textbf{$\alpha$-Riesz transform of a measure}) Let $\mu$ be a finite measure on $\R^d$ and $0<\alpha<d$. For $1\leq i\leq d$, we define the $i$-th $\alpha$-Riesz transform as
		\begin{equation*}
			\mathcal{R}^\alpha_{i} \mu(x) := \int_{\R^d}\frac{x_i-y_i}{|x-y|^{1+\alpha}}\ d\mu(y).
		\end{equation*}
		The $\alpha$-Riesz transform of $\mu$ is the vector-valued operator $\mathcal{R}^\alpha \mu :=\left(\mathcal{R}^\alpha_1 \mu,\dots, \mathcal{R}^\alpha_d \mu\right)$.
	\end{definition}

	As in the case of the Cauchy transform, using that $0<\alpha<d$, it can be shown that $\mathcal{R}^\alpha_{i}\mu$ is defined $\mathcal{L}^d$-a.e. In particular, in the case $d=2$ and $\alpha=1$,
	\begin{equation*}
		\frac{1}{z} = \frac{x}{|z|^2}-i \frac{y}{|z|^2},
	\end{equation*}
	where $z=x+iy$. Hence, we can understand the $\alpha$-Riesz transform as a real variable extension of the Cauchy transform associated with the kernel $x/|x|^{1+\alpha}$.
	
	Having introduced the central object of interest, and with the goal 
	of studying the $L^2(\mu)$-boundedness of these operators, we begin 
	by recalling the basic definitions of a Calder\'on--Zygmund kernel 
	and a singular integral operator (SIO).
	
	\begin{definition} Let $0<n\leq d$. We say that
		\[
		K \colon \R^{d}\times\R^{d}\setminus\{(x,y)\in\R^{d}\times\R^{d}\mid x=y\}
		\longrightarrow\C
		\]
		is an $n$-dimensional Calder\'on--Zygmund kernel if there exist constants
		$c>0$ and $0<\eta\le 1$ such that the following hold:
		\begin{align*}
			|K(x,y)| &\le \frac{c}{|x-y|^{n}},
			&&\forall\, x,y\in\R^{d},\; x\neq y,\\
			|K(x,y)-K(x',y)|+|K(y,x)-K(y,x')|
			&\le c\frac{|x-x'|^{\eta}}{|x-y|^{n+\eta}},
			&&|x-x'|\le\tfrac{|x-y|}{2}.
		\end{align*}
	\end{definition}
	
	For a Radon measure $\mu$ in $\R^d$, we formally define
	\begin{equation*}
		T\mu(x):= \int_{\R^d} K(x,y)\ d\mu(y),\quad \text{for}\ x\in \R^d\setminus \supp(\mu),
	\end{equation*}
	and, if $f\in L^1_{\text{loc}}(\R^d)$,
	\begin{equation*}
		T_\mu f(x):= T(f\mu)(x),\quad \text{for}\ x\in \R^d\setminus \supp(f\mu).
	\end{equation*}
	
	We say that $T$ is an $n$-dimensional SIO with kernel $K$. Since these integrals may not be absolutely convergent due to the singularity of $K$, we introduce the truncated operator $T_\varepsilon$, for $\varepsilon>0$,
	\begin{equation*}
		T_\varepsilon \mu(x) := \int_{|x-y|>\varepsilon} K(x,y)\ d\mu(y),\quad
		T_{\mu,\varepsilon} f(x) := T_\varepsilon(f\mu)(x).
	\end{equation*}
	
	It is important to note that if $\mu$ is of degree $n$, that is, $\mu(B(x,r))\leq cr^n$ for any ball $B(x,r)\subset \R^d$, and $f\in L^p(\mu)$ for $1\leq p<\infty$, the truncated operator is well-defined.

	We say that $T_\mu$ is bounded in $L^p(\mu)$ if the operators $T_{\mu,\varepsilon}$ are bounded in $L^p(\mu)$ uniform in $\varepsilon$, and analogously for $L^{1,\infty}(\mu)$.
	If $T$ is an SIO, the maximal operator $T_*$ is defined as 
	\begin{equation*}
		T_* \mu(x) := \sup_{\varepsilon>0}|T_\varepsilon \mu(x)|,\ 
	\end{equation*}
	and we set for $f\in L^1_{\text{loc}}(\R^n)$, $T_{\mu,*}(f) = T_{*}(f\mu)$.
	
	Finally, since the measures we deal with are not necessarily doubling, it is convenient to introduce the notion of an $(\alpha,\beta)$-doubling cube. For $\alpha,\beta>1$, we say that a cube $Q$ is $(\alpha,\beta)$-doubling if $\mu(\alpha Q)\leq \beta \mu(Q)$.

	We now turn our attention to the Good Lambda method. Roughly speaking, this result states that if, for each $(2,\beta)$-doubling cube, with $\beta>1$ fixed, one can find a uniformly large piece $G_Q$ of that cube such that the maximal operator $T_{*}$ is bounded from $M(\R^d)$ (the set of Borel real finite measures) to $L^{1,\infty}(\mu \lfloor G_Q)$, then the SIO $T_\mu$ is bounded in $L^p(\mu)$ for $1<p<\infty$.
	
	\begin{theorem}(\textbf{Good Lambda Method})(Tolsa \cite{Tolsa2014}, p.68)\label{good_lambda_theorem}
		Let $\mu$ be a Radon measure on $\R^d$ of degree $n$ and let $T_\mu$ be an $n$-dimensional SIO. Fix $\beta>0$ large enough, depending only on $d$, and let $\theta>0$. Suppose that for every $(2,\beta)$-doubling cube $Q$ there exists $G_Q \subset Q$, with $\mu(G_Q)\geq \theta \mu(Q)$, such that $T_*$ is bounded from $M(\R^d)$ to $L^{1,\infty}(\mu \lfloor G_Q)$, with norm bounded uniformly in $Q$. Then $T_\mu$ is bounded in $L^p(\mu)$, for $1<p<\infty$, with its norm depending only on $p$ and the above constants.
	\end{theorem}
	
	This theorem will be used later to prove a geometric version of the $T1$ theorem for the $\alpha$-Riesz transform. Before proceeding, we state a version of the Whitney decomposition theorem that will be used in the proof of the Good Lambda method.
	
	\begin{theorem}(\textbf{Whitney Decomposition Theorem})(Tolsa \cite{Tolsa2014}, p.69)\label{whitney_thm} If $\Omega \subset \R^d$ is open and $\Omega \neq \R^d$, then $\Omega$ can be decomposed as 
		
		\begin{equation*}
			\Omega = \bigcup_{i\in I} Q_i,
		\end{equation*}
		where $Q_i$, $i\in I$, are closed dyadic cubes with pairwise disjoint interiors such that, for some constants $R>20$ and $D_0\geq 1$, the following holds:
		
		\begin{enumerate}
			\item [(i)] $10Q_i\subset \Omega$, $i\in I$.
			\item [(ii)] $RQ_i \cap \Omega^c\neq \emptyset $, $i\in I$.
			\item [(iii)] For each cube $Q_i$, there are at most $D_0$ cubes $Q_j$ such that $10Q_i \cap 10Q_j \neq \emptyset$. Moreover, for such cubes $Q_i$,$Q_j$, we have $\ell(Q_i)\approx \ell(Q_j)$.
		\end{enumerate}
		Moreover, if $\mu$ is a positive Radon measure on $\R^d$ and $\mu(\Omega)<\infty$, the subfamily of $(10,2D_0)$-doubling cubes $\{Q_j\}_{j\in S}$ of $\{Q_i\}_{i\in I}$, satisfies
		
		\begin{equation}\label{eq_whitney_cubes}
			\mu\left(\bigcup_{j\in S}Q_j\right)\geq \frac{1}{2}\mu(\Omega).
		\end{equation}
		It is important to remark that the constants $R,D_0$, and the comparability of side lengths of intersecting cubes are absolute, depending only on the dimension $d$.
	\end{theorem}
	This theorem states that the decomposition of $\Omega$ into dyadic cubes can be carried out in such a way that the cubes are neither too large nor too small, that the number of overlapping cubes is controlled, and that intersecting cubes have comparable side lengths. 
	
	For the proof of this theorem, it is necessary to introduce two versions of the maximal Hardy--Littlewood operator. For $\nu \in M(\R^d)$, we define
	\begin{equation*}
		M^\mathcal{Q}_\mu \nu(x) = \sup_{r>0} \frac{|\nu|(Q(x,r)}{\mu(Q(x,r))},\quad M_\mu^\mathcal{Q}(f)\equiv M_\mu^\mathcal{Q}(f \mu).
	\end{equation*}
	Using the Besicovitch covering lemma, it is standard to show that $ M^\mathcal{Q}_\mu$ is bounded in $L^p(\mu)$ for $1<p\leq \infty$, and from $M(\R^d)$ to $L^{1,\infty}(\R^d)$.
	
	We also define for $\nu \in M(\R^d)$,
	\begin{equation*}
		M_{R,n}\nu(x) = \sup_{r>0}\frac{|\nu|(B(x,r))}{r^n},
	\end{equation*}
	which enjoys the same boundedness properties as $M_\mu^\mathcal{Q}$.

	\begin{proof}[Proof of Theorem \ref{good_lambda_theorem}]
		We take $\beta\geq 2D_0$ precisely so that we may apply condition  \ref{eq_whitney_cubes} at a later stage. Our goal is to prove that for every $\varepsilon>0$ there exists $\delta=\delta(\varepsilon)>0$ such that 
		\begin{equation}\label{eq_good_lambda}
			\mu\left(\{x\in \R^d\ |\ T_{\mu,*}f(x)>(1+\varepsilon)\lambda,\ M_\mu^{\mathcal{Q}}f(x)\leq \delta \lambda\}\right)\leq \left(1-\frac{\theta}{4}\right)\mu\left(\{x\in \R^d\ |\ T_{\mu,*}f(x)>\lambda\}\right),
		\end{equation}
		for every compactly supported $f \in L^1(\mu)$. Let us show how this inequality allows us to complete the proof. Take $f\in L^p(\mu)$ with compact support; in particular, $f\in L^1(\mu)$ with compact support as well. Then
		\begin{align*}
			\mu\big(\{x\in \R^d \mid T_{\mu,*}f(x)>(1+\varepsilon)\lambda\}\big)
			&\le 
			\mu\big(\{x\in \R^d \mid T_{\mu,*}f(x)>(1+\varepsilon)\lambda, \\
			&\qquad\qquad M_\mu^{\mathcal{Q}}f(x)\le \delta \lambda\}\big) \nonumber \\
			&\quad + 
			\mu\big(\{x\in \R^d \mid M_\mu^{\mathcal{Q}}f(x)>\delta \lambda\}\big) \\
			&\le 
			\left(1-\frac{\theta}{4}\right)
			\mu\big(\{x\in \R^d \mid T_{\mu,*}f(x)>\lambda\}\big) \nonumber \\
			&\quad + 
			\mu\big(\{x\in \R^d \mid M_\mu^{\mathcal{Q}}f(x)>\delta \lambda\}\big).
		\end{align*}
		Multiplying both sides of this inequality by $p\lambda^{p-1}$ and integrating with respect to $\lambda \in (0,\infty)$, one obtains
		
		\begin{equation*}
			\frac{1}{(1+\varepsilon)^p}||T_{\mu,*}f||_{L^p(\mu)}^p \leq \left(1-\frac{\theta}{4}\right)||T_{\mu,*}f||_{L^p(\mu)}^p+\frac{1}{\delta^p}||M_\mu^{\mathcal{Q}}f||^p_{L^p(\mu)}.
		\end{equation*}
		First assume that $||T_{\mu,*}f||_{L^p(\mu)}^p<\infty$. Taking $\varepsilon>0$ such that
		\begin{equation*}
			(1+\varepsilon)^p \left(1-\frac{\theta}{4}\right) = \left(1-\frac{\theta}{8}\right),
		\end{equation*}
		and using the boundedness of $M_\mu^{\mathcal{Q}}$ in $L^p(\mu)$, we deduce that
		\begin{equation*}
			||T_{\mu,*}f||_{L^p(\mu)} \leq c(\theta,\delta) ||M_\mu^{\mathcal{Q}}f||_{L^p(\mu)}\leq c(\theta,\delta) ||f||_{L^p(\mu)}.
		\end{equation*}
		To complete the proof, we need to verify that the hypothesis $||T_{\mu,*}f||_{L^p(\mu)}^p<\infty$ and the compact support condition on $f$ can be removed. We first address the hypothesis $||T_{\mu,*}f||_{L^p(\mu)}^p<\infty$. To this end, for each $m\geq 1$, consider $g_m=\inf(m,T_{\mu,*}f)$. Note that $g_m$ satisfies the inequality
		\begin{equation}\label{eq_2_good_lambda_g}
			\mu\left(\{x\in \R^d\ |\ g_m(x)>(1+\varepsilon)\lambda,\ M_\mu^{\mathcal{Q}}f(x)\leq \delta \lambda\}\right)\leq \left(1-\frac{\theta}{4}\right)\mu\left(\{x\in \R^d\ |\ g_m(x)>\lambda\}\right).
		\end{equation}    
		Indeed,
		\begin{itemize}
			\item If $\lambda \geq m$, then
			$\{g_m>(1+\varepsilon)\lambda \} = \{g_m>\lambda \}=\emptyset$.
			\item If $m>(1+\varepsilon)\lambda$, in particular $m>\lambda$, and we have$\{T_{\mu,*}f > \lambda \} = \{g_m >\lambda\}$ and $\{T_{\mu,*}f > (1+\varepsilon)\lambda \} = \{g_m >(1+\varepsilon)\lambda\}$.
			
			\item If $\lambda <m\leq \lambda(1+\varepsilon)$, then $\{g_m>(1+\varepsilon)\lambda\}=\emptyset$.
			
		\end{itemize}
		
		Moreover, if $f\in L^p(\mu)$ with compact support, then $g_m \in L^p(\mu)$. To see this, note first that $g_m$ is bounded and, moreover, $|g_m(x)|\leq c(f)/|x|^n$ for $|x|$ sufficiently large. Indeed, let $|x|>2R$, where $\supp(f)\subset B(0,R)$. Then, for each $\varepsilon>0$,
		\begin{align*}
			|T_\varepsilon(f\mu)(x)|
			&\leq C \int_{|x-y|>\varepsilon} \frac{|f(y)|}{|x-y|^n}\, d\mu(y) \\
			&\le C
			\left(
			\int_{\{|x-y|>\varepsilon\}\cap \supp(f)}
			\frac{1}{|x-y|^{n p'}}\, d\mu(y)
			\right)^{1/p'}
			\|f\|_{L^p(\mu)} \\
			&\le C
			\mu\big(B(0,R)\big)^{1/p'}
			\frac{1}{(|x|-R)^n}
			\|f\|_{L^p(\mu)} \le 
			\,\frac{c(f)}{|x|^n}.
		\end{align*}
		Since $\varepsilon>0$ is arbitrary, the claim is established. Finally, using the fact that $\mu$ has degree $n$, we conclude that $g_m \in L^p(\mu)$.
		
		Now, using this and inequality  \ref{eq_2_good_lambda_g}, we deduce, by the same procedure as before, that $||g_m||_{L^p(\mu)}\leq c(\theta,\delta)||f||_{L^p(\mu)}$.
		
		Applying the monotone convergence theorem and the definition of $g_m$, it follows immediately that
		\begin{equation*}
			||T_{\mu,*}f||_{L^p(\mu)}\leq c(\theta,\delta)||f||_{L^p(\mu)}.
		\end{equation*}
		
		Suppose now that $f\in L^p(\mu)$ does not necessarily have compact support, and let $(f_n)_{n\geq 1}\subset L^p(\mu)$ be a sequence of compactly supported functions given by $f_n = \chi_{B(0,n)}f$, so that $f_n \to f$ in $L^p(\mu)$. Then, for each $\varepsilon>0$, it is clear that
		\begin{equation*}
			T_{\mu,\varepsilon}f_n(x) \longrightarrow T_{\mu,\varepsilon}f(x),\ \forall x \in \R^d,
		\end{equation*}
		by the dominated convergence theorem.
		
		Hence,
		\begin{equation*}
			T_{\mu,*}f(x) = \sup_{\varepsilon>0}|T_{\mu,\varepsilon}f(x)| \leq \liminf_{n\to +\infty} \sup_{\varepsilon>0}|T_{\mu,\varepsilon} f_n(x)| = \liminf_{n\to +\infty}|T_{\mu,*}f_n(x)|.
		\end{equation*}
		By Fatou's lemma and the previous case,
		\begin{equation*}
			||T_{\mu,*}f||_{L^p(\mu)}\leq \liminf_{n\to +\infty} ||T_{\mu,*}f_n||_{L^p(\mu)} \leq c(\theta,\delta)\liminf_{n\to +\infty} ||f_n||_{L^p(\mu)} = c(\theta,\delta)||f||_{L^p(\mu)}.
		\end{equation*}
		
		We now prove the main inequality  \ref{eq_good_lambda}. To this end, fix $\lambda>0$ and consider the Whitney decomposition of the open set $\Omega_\lambda = \{x\in \R^d\ |\ T_{\mu,*}f(x)>\lambda\}$.
		
		Note that if $f \in L^1(\mu)$ is compactly supported, then, arguing as before, $\Omega_\lambda$ is bounded, and since $\mu$ has degree $n$, it follows that $\mu(\Omega_\lambda)<\infty$. Consider a cube $Q_i$ from the partition. We claim that if $x\in Q_i$ satisfies $T_{\mu,*}f(x)>(1+\varepsilon)\lambda$ and $M_\mu^{\mathcal{Q}}f(x)\leq \delta \lambda$, then
		\begin{equation}\label{eq_2_good_lambda}
			T_{\mu,*}\left(\chi_{2Q_i}f\right)(x)>\frac{\varepsilon \lambda}{2},
		\end{equation}
		provided $\delta>0$ is small enough, depending only on $\varepsilon$.
		
		Assuming this claim for the moment, let us show how inequality \ref{eq_good_lambda} follows. Let $\{Q_i\}_{i\in S}$ be the subfamily of $(10,2D_0)$-doubling cubes, that is, those satisfying $\mu(10Q_i)\leq 2D_0\mu(Q_i)$.

		By Theorem \ref{whitney_thm}, 
		\begin{equation}\label{good_lambda_whitney_cubes}
			\mu\left(\bigcup_{i\in S} Q_i\right)\geq \frac{1}{2}\mu(\Omega_\lambda).
		\end{equation}
		We now invoke the main hypothesis: for each $i\in S$, there exists a subset $G_i \subset Q_i$, with $\mu(G_i)\geq \theta \mu(Q_i)$, such that $T_*$ is bounded from $M(\R^d)$ to $L^{1,\infty}(\mu \lfloor G_i)$. This gives
		\begin{align*}
			\mu\left(\{x\in G_i\ |\ T_{\mu,*}f(x)> (1+\varepsilon)\lambda,\ M_{\mu}^{\mathcal{Q}}f(x)\leq \delta \lambda\}\right) &\leq \mu\left(\{x\in G_i\ |\ T_{\mu,*}\left(\chi_{2Q_i}f\right)(x)>\varepsilon \lambda/2\}\right)\\
			&\leq \frac{c}{\varepsilon \lambda}||\chi_{2Q_i}f||_{L^1(\mu)},
		\end{align*}
		where in the first inequality we have used  \ref{eq_2_good_lambda}, and in the second the boundedness of $T_*$. Note that if $Q_i$ contains a point $x$ such that $M_\mu^{\mathcal{Q}}f(x)\leq \delta \lambda$, then
		\begin{equation*}
			||\chi_{2Q_i}f||_{L^1(\mu)} \leq \int_{Q(x,2\ell(Q_i))} |f|\ d\mu \leq \mu\left(Q(x,2\ell(Q_i))\right)M_\mu^{\mathcal{Q}}f(x) \leq \mu(5Q_i)M_\mu^{\mathcal{Q}}f(x)\leq 2D_0\delta \lambda \mu(Q_i).
		\end{equation*}
		
		Thus,
		\begin{equation}\label{eq_final_good_lambda}
			\mu\left(\{x\in G_i\ |\ T_{\mu,*}f(x)> (1+\varepsilon)\lambda,\ M_{\mu}^{\mathcal{Q}}f(x)\leq \delta \lambda\}\right) \leq \frac{c\delta }{\varepsilon}\mu(Q_i).
		\end{equation}
		
		Using  \ref{eq_final_good_lambda} and the fact that $\mu(G_i)\geq \theta \mu(Q_i)$,
		\begin{align*}
			&\mu\left(\{x\in \R^d \ |\ T_{\mu,*}f(x)> (1+\varepsilon)\lambda,\ M_{\mu}^{\mathcal{Q}}f(x)\leq \delta \lambda\}\right)\\
			&= \mu\left(\{x\in \Omega_\lambda\ |\ T_{\mu,*}f(x)> (1+\varepsilon)\lambda,\ M_{\mu}^{\mathcal{Q}}f(x)\leq \delta \lambda\}\right)\\
			& \leq \sum_{i\in I\setminus S} \mu(Q_i) + \sum_{i\in S}\mu(Q_i\setminus G_i)+\sum_{i\in S}\mu\left(\{x\in G_i\ |\ T_{\mu,*}f(x)> (1+\varepsilon)\lambda,\ M_{\mu}^{\mathcal{Q}}f(x)\leq \delta \lambda\}\right)\\
			&\leq \sum_{i \in I\setminus S}\mu(Q_i) + \sum_{i\in S} (1-\theta)\mu(Q_i)+\sum_{i\in S}\frac{c\delta}{\varepsilon}\mu(Q_i)\\
			&= \mu(\Omega_\lambda)-\theta \sum_{i\in S}\mu(Q_i)+\sum_{i\in S}\frac{c\delta}{\varepsilon}\mu(Q_i).
		\end{align*}
		By  \ref{good_lambda_whitney_cubes},
		\begin{equation*}
			\mu\left(\{x\in \R^d \ |\ T_{\mu,*}f(x)> (1+\varepsilon)\lambda,\ M_{\mu}^{\mathcal{Q}}f(x)\leq \delta \lambda\}\right) \leq \left(1-\frac{\theta}{2}\right)\mu(\Omega_\lambda)+\frac{c\delta}{\varepsilon}\mu(\Omega_\lambda).
		\end{equation*}
		Taking $\delta=\delta(\varepsilon)>0$ sufficiently small, we obtain \ref{eq_good_lambda}.
		
		It remains to verify \ref{eq_2_good_lambda}. To this end, take $z\in RQ_i \setminus \Omega_\lambda$, so that $T_{\mu,*}f(z)\leq \lambda$. Denote $B_i:=B(z,d^{1/2}R\ell(Q_i))\ni x,z $, and $r:=c\ell(Q_i)d^{1/2}R$.
		
		We claim that
		\begin{equation*}
			\left|T_{\mu,*}\left(\chi_{\R^d\setminus 2B_i}f\right)(x)-T_{\mu,*}\left(\chi_{\R^d\setminus 2B_i}f\right)(z)\right|\leq CM_{\mu}^\mathcal{Q}f(x).
		\end{equation*}
		
		Fix $\varepsilon>0$. We may then write
		\begin{align*}
			&\left|T_{\mu,\varepsilon}\left(\chi_{\R^d\setminus 2B_i}f\right)(x)-T_{\mu,\varepsilon}\left(\chi_{\R^d\setminus 2B_i}f\right)(z)\right|\\
			&\leq \int_{\R^d \setminus 2B_i} |K(z,y)|\left|\chi_{\{|x-y|>\varepsilon\}}(y)-\chi_{\{|z-y|>\varepsilon\}}(y)\right||f(y)|\ d\mu(y)\\
			&+ \int_{\R^d\setminus 2B_i}|K(x,y)-K(z,y)|\chi_{\{|x-y|>\varepsilon\}}(y)|f(y)|\ d\mu(y)\\
			&=:I_1+I_2.
		\end{align*}
		
		First suppose that $\varepsilon\leq r$; then $I_1 = 0$. Moreover, by the regularity of the kernel, 
		\begin{equation*}
			I_1 \leq C|x-z|^\eta \int_{|x-y|\geq r}\frac{|f(y)|}{|y-z|^{n+\eta}}\ d\mu(y)
			\leq C r^{\eta}\sum_{k\geq 1} \frac{1}{(2^kr)^{n+\eta}}\int_{B(x,2^{k+1}r)}|f(y)|\ d\mu(y).
		\end{equation*}
		Setting $d\nu = fd \mu$,
		\begin{equation*}
			\int_{B(x,2^{k+1}r)}|f(y)|\ d\mu(y) \leq |\nu|\left(B(x,2^{k+1}r)\right)\\
			\lesssim_n M_{R,n}\nu(x)\cdot (2^{k}r)^n\lesssim_{d,n} M_{\mu}^{\mathcal{Q}}f(x)(2^{k}r)^n.
		\end{equation*}
		Combining these two estimates,
		\begin{align*}
			\left|T_{\varepsilon}\left(f\chi_{\R^d\setminus 2B_i}\mu\right)(x)-T_{\varepsilon}\left(f\chi_{\R^d\setminus 2B_i}\mu\right)(z)\right| \lesssim_{d,n} C \sum_{k\geq 1}2^{-k\eta}\ M_\mu^{\mathcal{Q}}f(x) \leq CM_\mu^{\mathcal{Q}}f(x).
		\end{align*}
		
		Now suppose that $\varepsilon>r$. Then $I_2$ can be bounded in exactly the same way. For $I_1$, note that
		\begin{align*}
			I_1 \leq \int_{\R^d\setminus 2B_i}|K(y,z)|\left(\chi_{\{|x-y|>\varepsilon\}\setminus \{|z-y|>\varepsilon\}}(y)+\chi_{\{|z-y|>\varepsilon\}\setminus \{|x-y|>\varepsilon\}}(y)\right)|f(y)|\ d\mu(y).
		\end{align*}
		We estimate the term involving $\chi_{\{|x-y|>\varepsilon\}\setminus \{|z-y|>\varepsilon\}}$, the other being analogous.
		For $y\in \R^d\setminus 2B_i$, we have $|x-y|\leq 2|y-z|$, and thus
		$\chi_{\{|x-y|>\varepsilon\}\setminus \{|z-y|>\varepsilon\}}(y) \leq \chi_{\{|z-y|>\varepsilon/2\}\setminus \{|z-y|>\varepsilon\}}(y)$. Therefore, using the growth of the kernel,
		\begin{align*}
			\int_{\R^d\setminus 2B_i}|K(y,z)|\ \chi_{\{|z-y|>\varepsilon/2\}\setminus \{|z-y|>\varepsilon\}}(y)\ |f(y)|\ d\mu(y) \leq \frac{C}{\varepsilon^n}\int_{B(x,2\varepsilon)}|f(y)|\ d\mu(y)\lesssim_d M_\mu^{\mathcal{Q}}f(x),
		\end{align*}
		and the claim is established. Now, since $2B_i$ is centred at $z \notin \Omega_\lambda$,
		\begin{equation*}
			T_{\mu,*}\left(\chi_{\R^d\setminus 2B_i}f\right)(z)\leq T_{\mu,*}f(z)\leq \lambda.
		\end{equation*}
		Also, since $x\in Q_i$, one can verify as before that 
		\begin{equation*}
			T_{\mu,*}\left(\chi_{2B_i\setminus 2Q_i}f\right)(x)\leq CM_\mu^{\mathcal{Q}}f(x).
		\end{equation*}
		Therefore,
		\begin{align*}
			T_{\mu,*}\left(\chi_{\R^d\setminus 2Q_i}f\right)(x)&\leq T_{\mu,*}\left(\chi_{2B_i\setminus 2Q_i}f\right)(x)+T_{\mu,*}\left(\chi_{\R^d\setminus 2B_i}f\right)(x)\\
			&\leq T_{\mu,*}\left(\chi_{2B_i\setminus 2Q_i}f\right)(x)+T_{\mu,*}\left(\chi_{\R^d\setminus 2B_i}f\right)(x)\\
			&+\left|T_{\mu,*}\left(\chi_{\R^d\setminus 2B_i}f\right)(x)-T_{\mu,*}\left(\chi_{\R^d\setminus 2B_i}f\right)(z)\right|\\
			&\leq CM_\mu^\mathcal{Q}f(x)+\lambda + CM_\mu^\mathcal{Q}f(x)\\
			&\leq \lambda(1+2C\delta).
		\end{align*}
		Thus, 
		\begin{align*}
			T_{\mu,*}\left(\chi_{2Q_i}f\right)(x)\geq T_{\mu,*}f(x)-T_{\mu,*}\left(\chi_{\R^d\setminus 2Q_i}f\right)(x)>(1+\varepsilon)\lambda-(1+2C\delta)\lambda,
		\end{align*}
		and it is clear that, taking $\delta=\delta(\varepsilon)>0$ sufficiently small, \ref{eq_2_good_lambda} holds, and the proof is complete.

	\end{proof}

	\subsection{An analogue of Menger curvature and its relation to the $\alpha$-Riesz Transform}
	
	In the complex plane, given three distinct points $x,y,z\in \C$, the Menger curvature is defined as
	
	\begin{equation*}
		c(x,y,z) = \frac{1}{R(x,y,z)},
	\end{equation*}
	where $R(x,y,z)$ is the radius of the circle passing through $x,y,z$. If $x,y,z$ are collinear, or if two of the points coincide, we set $R(x,y,z)=\infty$ and thus $c(x,y,z) = 0$.
	
	The most important result connecting the Cauchy transform and Menger curvature was discovered by Melnikov. It states that, given three distinct points $z_1,z_2,z_3\in \C$,
	\begin{equation}\label{sym_cauchy}
		c(z_1,z_2,z_3)^2 = \sum_{s\in S_3}\frac{1}{\left(z_{s_2}-z_{s_1}\right)\overline{\left(z_{s_3}-z_{s_1}\right)}},
	\end{equation}
	where $S_3$ is the group of permutations of three elements. The key observation is that the right--hand side of \ref{sym_cauchy} is non-negative.
	
	This is called the symmetrization of the Cauchy kernel. Unfortunately, not
	all singular kernels have non-negative symmetrization: given a kernel $K$, the analogous
	symmetrized sum
	\[
	\sum_{s\in S_3}K(x_{s_2}-x_{s_1})\cdot\overline{K(x_{s_3}-x_{s_1})}
	\]
	need not be non-negative, which is precisely the property that makes the identity
	\eqref{sym_cauchy} useful. This is the case, for instance, of the $\alpha$-Riesz
	transform for $1<\alpha<d$ (see \cite{Farag1999}, p. 952). However, for
	$0<\alpha\leq 1$, the kernel does have non-negative symmetrization.
	
	Following Prat's notation \cite{Prat_2004_imrn}, we define
	\begin{equation*}
		c_\alpha(x_1,x_2,x_3) := 2p_\alpha(x_1,x_2,x_3)=\sum_{s\in S_3}\frac{x_{s_2}-x_{s_1}}{|x_{s_2}-x_{s_1}|^{1+\alpha}}\cdot \frac{x_{s_3}-x_{s_1}}{|x_{s_3}-x_{s_1}|^{1+\alpha}},
	\end{equation*}
	where $p_\alpha(x_1,x_2,x_3)$ is the same sum but restricted to the permutations $(1,2,3)$, $(2,3,1)$ and $(3,1,2)$, since for any transposition of $S_3$, the corresponding summand coincides with one of the summands associated with these permutations.
	
	The following result holds. 
	\begin{lemma}(\cite{Prat_2004_imrn}, p.952)\label{lema_triangle_curv_riesz}
		Let $0<\alpha\leq 1$, and let $x_1,x_2,x_3\in \R^d$ be three distinct points. Then
		\begin{equation*}
			\frac{2-2^\alpha}{L(x_1,x_2,x_3)^{2\alpha}}\leq p_\alpha(x_1,x_2,x_3)\leq  \frac{2^{1+\alpha}}{L(x_1,x_2,x_3)^{2\alpha}},
		\end{equation*}
		where $L(x_1,x_2,x_3)$ is the length of the longest side of the triangle determined by $x_1,x_2,x_3$. In particular, $p_\alpha(x_1,x_2,x_3)$ is non-negative.
	\end{lemma}
	
	With this in mind, our goal now is to extend the known estimates for the Menger curvature and the Cauchy transform to this new curvature $c_\alpha$ and the $\alpha$-Riesz transform.
	
	\begin{definition}
		Let $\mu$ be a positive Radon measure on $\R^d$. We formally define, for each $x \in \R^d$,
		\begin{equation*}
			c_{\alpha,\mu}(x) = \int_{\R^d}\int_{\R^d}c_{\alpha}(x,y,z)\ d\mu(y)d\mu(z),
		\end{equation*}
		and the curvature of $\mu$ as 
		\begin{equation*}
			c_\alpha\left(\mu\right) = \int_{\R^d}c_{\alpha,\mu}(x)\ d\mu(x) = \int_{\R^d}\int_{\R^d}\int_{\R^d}c_{\alpha}(x,y,z)\ d\mu(x)d\mu(y)d\mu(z).
		\end{equation*}
		We further define the $\varepsilon$-truncated curvature as
		\begin{equation*}
			c_{\alpha,\varepsilon}(\mu)
			=
			\iiint_{\substack{
					|x-y|>\varepsilon \\
					|y-z|>\varepsilon \\
					|x-z|>\varepsilon
			}}
			c_{\alpha}(x,y,z)\,
			d\mu(x)\,d\mu(y)\,d\mu(z).
		\end{equation*}
		
	\end{definition}
	
	\begin{prop}\label{prop_curvatura_riesz}(\cite{Prat_2004_imrn}, p.960) Let $0<\alpha\leq 1$.
		Let $\mu$ be a finite Radon measure on $\R^d$ such that $\mu(B(x,r))\leq c_0 r^\alpha$, for any ball $B(x,r)\subset \R^d$. Then for each $\varepsilon>0$,
		\begin{equation*}
			\left|\left| \mathcal{R}_\varepsilon^\alpha \mu\right|\right|^2_{L^2(\mu)} = \frac{1}{6}c_{\alpha,\varepsilon}+O\left(\mu(\R^d)\right),
		\end{equation*}
		with
		\begin{equation*}
			\left|O\left(\mu(\R^d)\right)\right|\leq c\ c_0 \mu(\R^d),
		\end{equation*}
		where $c$ is an absolute constant depending only on $\alpha$.
	\end{prop}
	
	\begin{proof}
		We compute,
		\begin{align*}
			\left|\left| \mathcal{R}_\varepsilon^\alpha \mu\right|\right|^2_{L^2(\mu)} &= \int_{\R^d}\left|\int_{|x-y|>\varepsilon}\frac{y-x}{|y-x|^{1+\alpha}}\ d\mu(y)\right|^2\ d\mu(x)\\
			&= \int_{\R^d} \left(\int_{|x-y|>\varepsilon}\frac{y-x}{|y-x|^{1+\alpha}}\ d\mu(y)\right)\cdot \left(\int_{|x-z|>\varepsilon}\frac{z-x}{|z-x|^{1+\alpha}}\ d\mu(z)\right)\ d\mu(x)\\
			&= \int_{\R^d}\left(\iint_{\substack{|x-y|>\varepsilon\\
					|x-z|>\varepsilon}} \frac{y-x}{|y-x|^{1+\alpha}} \cdot \frac{z-x}{|z-x|^{1+\alpha}}\ d\mu(y) d\mu(z)\right)\ d\mu(x)\\
			&= \iiint_{\substack{|x-y|>\varepsilon\\
					|x-z|>\varepsilon\\ |y-z|>\varepsilon}} \frac{y-x}{|y-x|^{1+\alpha}} \cdot \frac{z-x}{|z-x|^{1+\alpha}}\ d\mu(y) d\mu(z) d\mu(x) \\
			&+ \iiint_{\substack{|x-y|>\varepsilon\\
					|x-z|>\varepsilon\\ |y-z|\leq \varepsilon}} \frac{y-x}{|y-x|^{1+\alpha}} \cdot \frac{z-x}{|z-x|^{1+\alpha}}\ d\mu(y) d\mu(z) d\mu(x)\\
			&=:I_1+I_2.
		\end{align*}
		
		For $I_1$, note that, using the symmetry of the domain and Fubini, we have that
		\begin{align*}
			I_1 &= \frac{1}{6} \iiint_{\substack{|x_1-x_2|>\varepsilon\\
					|x_1-x_3|>\varepsilon\\ |x_2-x_3|>\varepsilon}} \sum_{s\in S_3}\frac{x_{s_2}-x_{s_1}}{|x_{s_2}-x_{s_1}|^{1+\alpha}}\cdot \frac{x_{s_3}-x_{s_1}}{|x_{s_3}-x_{s_1}|^{1+\alpha}}\ d\mu(x_1)d\mu(x_2)d\mu(x_3)\\
			& = \frac{1}{6} \iiint_{\substack{|x_1-x_2|>\varepsilon\\
					|x_1-x_3|>\varepsilon\\ |x_2-x_3|>\varepsilon}}c_\alpha(x_1,x_2,x_3)\ d\mu(x_1)d\mu(x_2)d\mu(x_3)\\
			&= \frac{1}{6}c_{\alpha,\varepsilon}\left(\mu\right).
		\end{align*}
		For $I_2$, note first that in the region of integration $|x-z|\geq |x-y|/2$, and hence
		\begin{align*}
			|I_2| &\leq 2 \iiint_{\substack{|x-y|>\varepsilon\\
					|x-z|>\varepsilon\\ |y-z|\leq \varepsilon}} \frac{1}{|y-x|^{2\alpha}}\ d\mu(y) d\mu(z) d\mu(x)\\
			&= 2\iint_{|x-y|>\varepsilon} \left(\int_{\substack{|x-z|>\varepsilon\\ |y-z|\leq \varepsilon}}d\mu(z)\right) \frac{1}{|y-x|^{2\alpha}}\ d\mu(y)\mu(x)\\
			&\leq c\ c_0\  \varepsilon^{\alpha} \iint_{|x-y|>\varepsilon} \frac{1}{|y-x|^{2\alpha}}\ d\mu(x)d\mu(y)
		\end{align*}
		Now, for fixed $y\in \R^d$,
		\begin{align*}
			\int_{|x-y|>\varepsilon}\frac{1}{|y-x|^{2\alpha}}\ d\mu(x) &= \sum_{k=0}^{\infty} \int_{\{\varepsilon 2^{k+1}\geq |x-y|>\varepsilon 2^k \}} \frac{1}{|y-x|^{2\alpha}}\ d\mu(x)\\
			&= \sum_{k=0}^\infty \frac{1}{(\varepsilon 2^k)^{2\alpha}}\mu(B(y,\varepsilon 2^{k+1}))\\
			&\lesssim \sum_{k=0}^{\infty} (2^{-\alpha})^k\varepsilon^{-\alpha},
		\end{align*}
		and the last sum converges since $\alpha>0$. Hence, $I_2 \leq c\ c_0\ \mu(\R^d)$.

	\end{proof}
	
	\begin{lemma}\label{lemma_2_curv_riesz}
		Let $\nu_j$, $j=1,2,3$, be finite signed Radon measures on $\R^d$. Then 
		\begin{equation*}
			\sum_{s\in S_3} \int_{\R^d} \mathcal{R}_\varepsilon^\alpha\left(\nu_{s_2}\right)\mathcal{R}_\varepsilon^\alpha\left(\nu_{s_3}\right)\ d\nu_{s_1} = 6 \iiint_{\substack{|x-y|>\varepsilon\\ |x-z|>\varepsilon\\ |y-z|>\varepsilon}} c_\alpha(x,y,z)\ d\nu_1(x) d\nu_2(y) d\nu_3(z) + R,
		\end{equation*}
		where 
		\begin{equation*}
			|R|\lesssim_\alpha \sum_{s\in S_3} \int_{\R^d}M_{R,\alpha}\nu_{s_2}\ M_{R,\alpha}\nu_{s_3}\ d|\nu_{s_1}|.
		\end{equation*}
	\end{lemma}
	
	\begin{proof}
		We fix the permutation $(1,2,3)$,
		\begin{align*}
			\int_{\R^d} \mathcal{R}_\varepsilon^{\alpha}\left(\nu_2\right)\mathcal{R}_\varepsilon^{\alpha}\left(\nu_3\right)\ d\nu_1  &= \int_{\R^d}\left(\iint_{\substack{|x-y|>\varepsilon\\ |x-z|>\varepsilon}}\frac{y-x}{|y-x|^{1+\alpha}}\cdot \frac{z-x}{|z-x|^{1+\alpha}}\ d\nu_2(y)d\nu_3(z)\right)\ d\nu_1(x)\\
			&= \iiint_{\substack{|x-y|>\varepsilon\\ |x-z|>\varepsilon\\ |y-z|> \varepsilon}} \cdots +  \iiint_{\substack{|x-y|>\varepsilon\\ |x-z|>\varepsilon\\ |y-z|\leq \varepsilon}} \cdots=:I_1+I_2.
		\end{align*}
		The first term on the right-hand side of the identity to be proved
		is obtained from $I_1$ by applying symmetry of the domain and Fubini's theorem.
		
		For $I_2$, as in the previous lemma, we have $|x-z|\geq |x-y|/2$, and hence
		\begin{equation*}
			I_2 \leq 2 \iiint_{\substack{|x-y|>\varepsilon\\ |x-z|>\varepsilon\\ |y-z|\leq \varepsilon}} \frac{d|\nu_1|(x) d|\nu_2|(y) d|\nu_3|(z)}{|y-x|^{2\alpha}} = 2\iint_{|x-y|>\varepsilon} \frac{|\nu_3|(B(y,\varepsilon))}{|y-x|^{2\alpha}}\ d|\nu_1|(x) d|\nu_2|(y).
		\end{equation*}
		For fixed $y\in \R^d$,
		\begin{align*}
			\int_{|x-y|>\varepsilon}\frac{1}{|y-x|^{2\alpha}}\ d|\nu_1|(x) &= \sum_{k=0}^\infty \int_{\{2^{k+1}\varepsilon \geq |x-y|>2^k\varepsilon\}} \frac{1}{|y-x|^{2\alpha}}\ d|\nu_1|(x)\\
			&\leq  \sum_{k=0}^{\infty} \left(2^k \varepsilon\right)^{-2\alpha} |\nu_1|\left(B(y,2^{k+1}\varepsilon)\right)\\
			&\lesssim_\alpha \frac{1}{\varepsilon^\alpha}\ M_{R,\alpha}\nu_1(y).
		\end{align*}
		Therefore,
		\begin{equation*}
			I_2 \lesssim_\alpha \int_{\R^d} \frac{|\nu_3|\left(B(y,\varepsilon)\right)}{\varepsilon^\alpha}\ M_{R,\alpha}\nu_1(y)\ d\nu_2(y) \lesssim_\alpha \int_{\R^d} M_{R,\alpha}\nu_3 (y)\ M_{R,\alpha}\nu_1(y)\ d|\nu_2|(y),
		\end{equation*}
		which accounts for the remainder term $R$.
	\end{proof}
	
	\subsection{A $T1$ theorem for the $\alpha$-Riesz transform}
	
	Our main goal in this subsection is to prove the following $T1$ theorem for the $\alpha$-Riesz transform, combining the Good Lambda method with the curvature $c_\alpha$. The result we present consists in adapting the $T1$ theorem for the Cauchy transform from Tolsa \cite{Tolsa2014} to this new kernel. More precisely, we prove the following

	\begin{theorem}(\textbf{$T1$ theorem for $\mathcal{R}_\mu^\alpha$})\label{T1_riesz} Let $0<\alpha\leq 1$. Let $\mu$ be a Radon measure on $\R^d$ such that $\mu(B(x,r))\leq c_0 r^\alpha$, for any ball $B(x,r)\subset \R^d$. Then the following are equivalent:
		
		\begin{enumerate}
			\item [(a)] $\mathcal{R}_\mu^\alpha$ is bounded in $L^2(\mu)$.
			\item [(b)] For all $\varepsilon>0$ and all cubes $Q\subset \R^d$,
			\begin{equation*}
				\left|\left|\mathcal{R}^\alpha_{\mu,\varepsilon}\chi_Q\right|\right|_{L^2(\mu \lfloor Q)} \leq c \mu\left(2Q\right)^{1/2},
			\end{equation*}
			where $c$ is independent of $\varepsilon$.
			\item [(c)]  For each cube $Q\subset \R^d$,
			\begin{equation*}
				c_\alpha\left(\mu\lfloor Q\right)\leq c\mu\left(2Q\right).
			\end{equation*}
		\end{enumerate}
		
	\end{theorem}
	
	Before proving this theorem, we will need the following key lemma
	
	\begin{lemma}\label{key_lemma_t1_riesz}
		Let $0<\alpha\leq 1$. Let $\mu$ be a finite Radon measure on $\R^d$ such that $\mu(B(x,r))\leq c_0r^{\alpha}$, for any ball $B(x,r)\subset \R^d$. Suppose that $\left|\left|\mathcal{R}^\alpha_{\varepsilon}\mu\right|\right|^2_{L^2(\mu)}\leq c_1 \mu\left(\R^d\right)$ for each $\varepsilon>0$. Then there exists a subset $G\subset \R^d$ with $\mu\left(G\right)\geq \mu\left(\R^d\right)/4$ such that $\mathcal{R}^\alpha_{\mu \lfloor G}$ is bounded in $L^2(\mu\lfloor G)$, with norm bounded above by a constant depending only on $c_0$, $c_1$, $d$ and $\alpha$.
	\end{lemma}
	
	\begin{proof}
		For each $\varepsilon>0$, using Proposition \ref{prop_curvatura_riesz} and the main assumption of the lemma, we have 
		\begin{equation*}
			c_\alpha\left(\mu\right) \leq 6\left|\left|\mathcal{R}^\alpha_{\varepsilon}\mu\right|\right|^2_{L^2(\mu)} +\left|O\left(\mu\left(\R^d\right)\right)\right| \leq c_2 \mu\left(\R^d\right).
		\end{equation*}
		For a given $\varepsilon>0$, define
		\begin{equation*}
			A_\varepsilon := \{x\in \R^d\ |\ \left|\mathcal{R}^\alpha_\varepsilon \mu(x)\right|\leq c_3,\ c_{\alpha,\mu}(x)\leq c_3\}.
		\end{equation*}
		Note first that
		\begin{equation*}
			\int_{\R^d}c_{\alpha,\mu}(x)\ d\mu(x) =c_\alpha(\mu)\leq c_2\mu(\R^d)<\infty,\quad
			\int_{\R^d}\left|\mathcal{R}^\alpha_\varepsilon \mu(x)\right|^2\ d\mu(x) \leq c_1\mu\left(\R^d\right)<\infty,
		\end{equation*}
		and thus $\mu\left(\{x\in \R^d\ |\ c_{\alpha,\mu}(x)<\infty,\ \left|\mathcal{R}_\varepsilon^\alpha \mu(x)\right|<\infty\}\right) = \mu\left(\R^d\right)$, so that
		\begin{equation*}
			\lim_{c_3 \to +\infty} \mu\left(\{x\in \R^d\ |\ c_{\alpha,\mu}(x)<c_3,\ \left|\mathcal{R}_\varepsilon^\alpha \mu(x)\right|<c_3^2\}\right) = \mu\left(\R^d\right).
		\end{equation*}
		From this, we deduce that if $c_3>0$ is sufficiently large, then $\mu(A_\varepsilon)\geq \mu(\R^d)/2$. We claim that $\mathcal{R}^\alpha_{\mu \lfloor A_\varepsilon,\varepsilon}$ is bounded in $L^2(\mu\lfloor A_\varepsilon)$, with norm independent of $\varepsilon$. 
		
		To this end, define formally
		\begin{equation*}
			K(x,y):= \int_{\R^d}c_\alpha(x,y,z)\ d\mu(z),\quad
			Tf(x) := \int_{\R^d} K(x,y)f(y)\ d\mu(y).
		\end{equation*}

		Notice that if $x \in A_\varepsilon$, then $c_{\alpha,\mu}(x)\leq c_3^2$, and so
		\begin{align*}
			\int_{A_\varepsilon} K(x,y)\ d\mu(y) &= \int_{A_\varepsilon}\left(\int_{\R^d}c_\alpha(x,y,z)\ d\mu(z)\right)\ d\mu(y)\\
			&\leq \int_{\R^d}\int_{\R^d} c_{\alpha}(x,y,z)\ d\mu(z)d\mu(y) \leq c_{\alpha,\mu}(x)\leq c_3.
		\end{align*}
		Analogously, since $c_\alpha(x,y,z) = c_\alpha(y,x,z)$, we have that $K(x,y) = K(y,x)$, and therefore, for $y\in A_\varepsilon$,
		\begin{equation*}
			\int_{A_\varepsilon}K(x,y)\ d\mu(x) \leq c_3.
		\end{equation*}
		
		Hence, by Schur's lemma (\cite{MooreHarmonicAnalysis}, p.54), $T$ is bounded in $L^p(\mu\lfloor A_\varepsilon)$ for all $p\in [1,\infty]$.
		
		Let $f\in L^2(\mu \lfloor A_\varepsilon)$. We may assume $f\geq 0$ and $\supp(f) \subset A_\varepsilon$. We now apply Lemma \ref{lemma_2_curv_riesz} with $d\nu_1 = fd\mu$, $d\nu_2 = fd\mu$ and $\nu_3 = \mu$, to obtain
		\begin{align*}
			2\int_{\R^d} |\mathcal{R}^\alpha_\varepsilon(f\mu)|^2\ d\mu &= \iiint_{\substack{|x-y|>\varepsilon\\ |x-z|>\varepsilon\\ |y-z|>\varepsilon}}c_\alpha(x,y,z)f(x)f(y)\ d\mu(x)d\mu(y)d\mu(z)\\
			&-4\int_{\R^d}\mathcal{R}^\alpha_\varepsilon(f\mu)\mathcal{R}^\alpha_\varepsilon(\mu) f\ d\mu + R,
		\end{align*}
		where 
		\begin{equation*}
			R\lesssim_\alpha \sum_{s\in S_3} \int_{\R^d} M_{R,\alpha}\nu_{s_2}M_{R,\alpha} \nu_{s_3}\ d|\nu_{s_1}|.
		\end{equation*}
		
		Since $\mu$ has growth of degree $\alpha$, $M_{R,\alpha}$ is bounded in $L^p(\mu)$ for $1<p\leq \infty$, and moreover $M_{R,\alpha}\mu (x)\leq c_0$. Together with the estimate
		\begin{equation*}
			\int_{\R^d}M_{R,\alpha}(f\mu)M_{R,\alpha}(\mu)  f\ d\mu \leq c_0\left(\int_{\R^d} |M_{R,\alpha}(f\mu)|^2\right)^{\frac{1}{2}}||f||_{L^2(\mu)}\leq c_0 ||f||_{L^2(\mu)}^2,
		\end{equation*}
		one deduces that $R\lesssim_{\alpha} ||f||_{L^2(\mu)}^2$.
		
		Therefore, by definition of $Tf$,
		\begin{equation*}
			\int_{\R^d}|\mathcal{R}^\alpha_\varepsilon(f\mu)|^2\ d\mu \leq \frac{1}{4}|\lr Tf,f\rr_{L^2(\mu\lfloor A_\varepsilon)}|+2\int_{\R^d}|\mathcal{R}^\alpha_\varepsilon (f\mu)\ \mathcal{R}^\alpha_\varepsilon(\mu)f|\ d\mu +c||f||_{L^2(\mu)}^2.
		\end{equation*}
		
		On the one hand, since $T$ is bounded in $L^2(\mu\lfloor A_\varepsilon)$ and $\supp(f) \subset A_\varepsilon$,
		\begin{equation*}
			|\lr Tf,f\rr_{L^2(\mu\lfloor A_\varepsilon)}| \leq ||Tf||_{L^2(\mu\lfloor A_\varepsilon)}||f||_{L^2(\mu\lfloor A_\varepsilon)}\leq c||f||_{L^2(\mu)}^2.
		\end{equation*}
		
		On the other hand, since $|\mathcal{R}^\alpha_\varepsilon \mu(x)|\leq c_3$ for each $x\in \supp(f)\subset A_\varepsilon$,
		\begin{equation*}
			\int_{\R^d}|\mathcal{R}^\alpha_\varepsilon (f\mu)\ \mathcal{R}^\alpha_\varepsilon(\mu)f|\ d\mu \leq c_3  \int_{\R^d}| \mathcal{R}^\alpha_\varepsilon(f\mu)f|\ d\mu \leq c_3 ||\mathcal{R}^\alpha_\varepsilon (f\mu)||_{L^2(\mu)}||f||_{L^2(\mu)}.
		\end{equation*}
		Combining these two estimates, we find that
		\begin{equation*}
			||\mathcal{R}^\alpha_\varepsilon(f\mu)||_{L^2(\mu)}^2 \leq c||f||_{L^2(\mu)}^2 +\frac{c_3}{2}||\mathcal{R}^\alpha_\varepsilon (f\mu)||_{L^2(\mu)}||f||_{L^2(\mu)},
		\end{equation*}
		which implies that $||\mathcal{R}^\alpha_\varepsilon(f\mu)||_{L^2(\mu)}\leq c||f||_{L^2(\mu)}$, where $c$ only depends on $c_0$, $d$ and $\alpha$, but not on $\varepsilon$.

		Having established the claim, we note that since $A_\varepsilon$ depends on $\varepsilon$, this is not yet sufficient to prove the result. To this end, define
		\begin{equation*}
			G_\varepsilon :=\{x\in \R^d\ |\ \mathcal{R}^{\alpha}_{*,\varepsilon}\mu(x)\leq c_4,\ c_{\alpha,\mu}(x)\leq c_4\},
		\end{equation*}
		where $c_4>c_3$ is to be chosen. We now wish to prove that $\mathcal{R}^\alpha_{*,\varepsilon}$ is bounded from $M(\R^d)$ to $L^{1,\infty}(\mu \lfloor A_\varepsilon)$ with constant independent of $\varepsilon$.
		
		Recall that that $\mathcal{R}^\alpha_{\mu\lfloor A_\varepsilon,\varepsilon}$ is bounded in $L^2(\mu\lfloor A_\varepsilon)$; it then follows from the proof of Theorem $2.16$ \cite{Tolsa2014} that $\mathcal{R}^\alpha_\varepsilon$ is bounded from $M(\R^d)$ to $L^{1,\infty}(\mu\lfloor A_\varepsilon)$, with norm depending only on $c_0$ and $||\mathcal{R}^\alpha_{\mu \lfloor A_\varepsilon,\varepsilon}||_{L^2(\mu\lfloor A_\varepsilon)\to L^2(\mu\lfloor A_\varepsilon)}$, which does not depend on $\varepsilon$. Using the same arguments as in the proof of Theorem $2.21$ \cite{Tolsa2014}, it follows that $\mathcal{R}^\alpha_{*,\varepsilon}$ is bounded from $M(\R^d)$ to $L^{1,\infty}(\mu\lfloor A_\varepsilon)$ with constant independent of $\varepsilon$, as desired. We remark that, keeping track of the constants, this norm bound depends only on $d$ and $\alpha$.  
		
		In other words,
		\begin{equation*}
			\mu\left(\{x\in A_\varepsilon\ |\ \mathcal{R}^\alpha_{*,\varepsilon}\mu(x)>c_4\}\right)\leq \frac{c||\mathcal{R}^\alpha_{*,\varepsilon}\mu||_{L^{1,\infty}(\mu\lfloor A_\varepsilon)}}{c_4}\leq \frac{c \mu(\R^d)}{c_4},
		\end{equation*}
		since $||\mathcal{R}^\alpha_{*,\varepsilon}\mu||_{L^{1,\infty}(\mu\lfloor A_\varepsilon)}$ is independent of $\varepsilon$. If $c_4>c_3$ is sufficiently large, then $c\mu(\R^d)/c_4 \leq \mu(\R^d)/2 \leq \mu(A_\varepsilon)/2$. Hence 
		\begin{equation*}
			\mu(G_\varepsilon) \geq \mu\left(\{x\in A_\varepsilon\ |\ \mathcal{R}^\alpha_{*,\varepsilon}\mu(x)\leq c_4\}\right)\geq \frac{\mu(A_\varepsilon)}{2}\geq \frac{\mu(\R^d)}{4},
		\end{equation*}
		where in the first inequality we used that $c_4>c_3$.
		
		We set $G = \bigcap_{n=1}^\infty G_{1/n}$ and note that, since $G_{1/n+1}\subset G_{1/n}$, one has that
		\begin{equation*}
			\mu(G) = \lim_{n\to +\infty} \mu(G_{1/n})\geq \frac{\mu(\R^d)}{4}.
		\end{equation*}
		Using the same arguments as for $A_\varepsilon$, we find that $\mathcal{R}^\alpha_{\mu \lfloor G_\varepsilon,\varepsilon}$ is bounded in $L^2(\mu \lfloor G_\varepsilon)$ with constant independent of $\varepsilon$. 
		
		Let $f \in L^2(\mu \lfloor G)$; we may assume that $\supp(f) \subset G$. Thus, for each $\varepsilon>0$,
		\begin{equation*}
			||\mathcal{R}^\alpha_{\mu\lfloor G,\varepsilon}(f)||_{L^2(\mu \lfloor G)} = ||\mathcal{R}^\alpha_{\mu\lfloor G_\varepsilon,\varepsilon}(f)||_{L^2(\mu \lfloor G_\varepsilon)}\leq c||f||_{L^2(\mu \lfloor G_\varepsilon)}=c||f||_{L^2(\mu \lfloor G)},
		\end{equation*}
		and the proof is complete.
	\end{proof}
	
	\begin{proof}[Proof of Theorem  \ref{T1_riesz}]
		First note that $(b)$ and $(c)$ are equivalent by Proposition \ref{prop_curvatura_riesz} and the dominated convergence theorem. Moreover, $(a)\implies(b)$ is clear, so it suffices to verify $(b)\implies (a)$. 
		
		Let $\beta>1$ and let $Q\subset \R^d$ be a $(2,\beta)$-doubling cube. Using assumption $(b)$, for each $\varepsilon>0$ we have
		\begin{equation*}
			||\mathcal{R}^\alpha_\varepsilon (\mu \lfloor Q)||_{L^2(\mu \lfloor Q)}=||\mathcal{R}^\alpha_{\mu,\varepsilon}
			(\chi_Q )||_{L^2(\mu \lfloor Q)}\leq c\mu(2Q)^{1/2}\leq c \beta^{1/2}\mu(Q)^{1/2}.
		\end{equation*}
		Hence, applying Lemma \ref{key_lemma_t1_riesz} to $\mu \lfloor Q$, we obtain a subset $G_Q := G\cap Q\subset Q$, where $G$ is the subset provided by Lemma \ref{key_lemma_t1_riesz}, such that $\mu(G_Q)\geq \mu(Q)/4$ and $\mathcal{R}^\alpha_{\mu \lfloor G_Q}$ is bounded in $L^2(\mu\lfloor G_Q)$. By Theorem 2.21 \cite{Tolsa2014}, $\mathcal{R}_*^\alpha$ is bounded from $M(\R^d)$ to $L^{1,\infty}(\mu\lfloor G_Q)$, with norm bound depending only on $c_0$, $c_1$, $d$ and $\alpha$ but not on $Q$. We are therefore in position to apply the Good Lambda method (Theorem \ref{good_lambda_theorem}) to conclude that $\mathcal{R}^\alpha_\mu$ is bounded in $L^2(\mu)$, as desired.
	\end{proof}
	We note that the proof of the $T1$ theorem above relies heavily on the non-negativity of
	the symmetrization of the $\alpha$-Riesz kernel for $0<\alpha\leq 1$, 
	which allows one to introduce the notion of curvature $c_\alpha$ in 
	this context. However, an analogous result holds for the full range 
	$0<\alpha<d$ and, more generally, for $n$-dimensional singular integral 
	operators with respect to possibly non-doubling measures. This is the 
	content of the following theorem due to Nazarov, Treil, and Volberg.
	
	\begin{theorem}[\textbf{$T1$ theorem}, \cite{NTV1997}]
		Let $\mu$ be a measure on $\R^d$ such that for $0<n\leq d$, $\mu(B(x,r))\leq c_0r^n$, for any ball $B(x,r)\subset \R^d$. Then $T_\mu$ is bounded in $L^2(\mu)$ if and only if
		\begin{equation*}
			||T_{\mu,\varepsilon}\chi_{Q}||_{L^2(\mu)}\leq c\mu(Q)^{1/2}\quad \text{and}\quad ||T_{\mu,\varepsilon}^*\chi_{Q}||_{L^2(\mu)}\leq c\mu(Q)^{1/2}
		\end{equation*}
		uniformly in $\varepsilon>0$, for any cube $Q\subset \R^d$.
	\end{theorem}
	
	The $T1$ theorem requires testing the operator against the constant 
	function $1$, which in general we will not be able to control directly, 
	as will become clear in Section~4. Instead, we need a more flexible 
	result that replaces this testing condition by a function 
	$b \in L^\infty(\mu)$ satisfying suitable additional hypotheses, 
	and that guarantees the $L^2(\mu)$-boundedness of $\mathcal{R}^\alpha$ 
	on a subset of positive measure.
	
	\begin{theorem}(\textbf{$Tb$-Theorem for $\mathcal{R}_\mu^\alpha$}, \cite{Prat_2004_imrn}, p.943)\label{tb_riesz} Let $\mu$ be a measure on $\R^d$ and $0<\alpha<d$. Suppose the following three conditions hold:
		\begin{enumerate}
			\item [(1)]
			$\limsup_{r\to 0} \frac{\mu(B(x,r))}{r^\alpha}<\infty,\quad  \mu\text{-a.e.}\ x\in \R^d$.
			
			\item [(2)] There exists $b\in L^\infty(\mu)$ with $\left|\int_{\R^d} b\ d\mu\right|=:\theta >0$.
			\item [(3)] $\mathcal{R}^\alpha_* (b\mu)<\infty,\quad \mu\text{-a.e.}\ x\in \R^d$.
			
		\end{enumerate}
		Then there exists $F\subset\R^d$ with $\mu(F)\geq \theta/4$ such that $\mathcal{R}_\alpha$ is bounded in $L^2(\mu\lfloor F)$.
		
	\end{theorem}

	\section[Capacities associated with the $\alpha$-Riesz transform in $L^\infty$, BMO and $\text{Lip}(s)$]{Capacities associated with the $\alpha$-Riesz transform in $L^\infty$, BMO and $\text{Lip}(s)$}
	
	Having introduced the $\alpha$-Riesz transform, we now turn to higher dimensional analogous of analytic capacity. Replacing the Cauchy kernel by the $\alpha$-Riesz kernel in the distributional framework of Section~2 leads naturally to the capacity $\gamma_\alpha$ introduced by Prat \cite{Prat_2004_imrn}.
	
	The main goal of this section is to provide a complete characterization of the $\mathrm{BMO}$ and $\text{Lip}(s)$ variants of $\gamma_\alpha$ in terms of Hausdorff content. Moreover, in the course of this section, we present a family of Cantor sets with null $\gamma_\alpha$ capacity.

	\subsection{Capacities associated with the $\alpha$-Riesz Transform}

	

	The definition of the $\alpha$-Riesz transform extends naturally 
	to compactly supported real distributions with real values.
	
	\begin{definition}(\textbf{$\alpha$-Riesz transform of a distribution}) Let $T$ be a compactly supported distribution and $0<\alpha<d$. For $1\leq i \leq d$, we define the $i$-th $\alpha$-Riesz transform as
		\begin{equation*}
			\mathcal{R}^\alpha_{i} T := T*\frac{x_i}{|x|^{1+\alpha}}.
		\end{equation*}
	\end{definition}
	
	The convolution is understood in the distributional sense, since $\frac{x_i}{|x|^{1+\alpha}} \in L^1_{\mathrm{loc}}(\R^d)$. Moreover, if $\mu$ is a finite measure on $\R^d$ with compact support, both definitions agree.  
	
	\begin{definition}[\textbf{$\alpha$-Riesz capacity}]
		Let $0<\alpha<d$ and $E\subset \R^d$ be a compact set. We define
		\begin{equation*}
			\gamma_\alpha(E) 
			:= \sup  
			\bigl| \langle T, 1 \rangle \bigr|,
		\end{equation*}
		where the supremum is taken over all real distributions $T$ supported on $E$ and such that
		
		\begin{equation*}
			\sup_{1\leq i\leq d}\left|\left| T*\frac{x_i}{|x|^{1+\alpha}}\right|\right|_{L^\infty(\R^d)} \leq 1.
		\end{equation*}
		Such distributions are called admissible for $\gamma_{\alpha}(E)$.
	\end{definition}

	For analytic capacity, we strongly used the fact that our kernel $\frac{1}{z}$ was the fundamental solution of the operator $\overline{\partial}$, which gave us the reproducing formula \ref{repr_form_1}.
	
	For the $\alpha$-Riesz transform we have the following reproducing formula.
	
	\begin{lemma}(\cite{Prat_2004_imrn}, p.945)\label{formula_reprod_riesz}
		Let $f \in C^\infty_c(\R^d)$, $0<\alpha <d$. Then
		\begin{equation*}
			f(x) = \sum_{i=1}^{d}\left(\varphi_i * \frac{x_i}{|x|^{1+\alpha}}\right)(x),\ \forall x \in \R^d
		\end{equation*}
		where for each $i=1,\dots,d$
		\begin{align*}
			\varphi_i &= c_{d,\alpha}\Delta^k\partial_i f\ *\ \frac{1}{|x|^{d-\alpha}},\ d = 2k+1,\\
			\varphi_i &= c_{d,\alpha}\Delta^k f\ *\ \frac{x_i}{|x|^{1+d-\alpha}},\ d = 2k
		\end{align*}
		for some suitable $c_{d,\alpha}$ constants depending only on $d$ and $\alpha$.
	\end{lemma}

	We may now present the first result that relates $\gamma_\alpha$ in terms of Hausdorff content.
	
	\begin{theorem}(\cite{Prat_2004_imrn}, p.946)\label{riesz_cap_hausdorff}
		Let $E\subset \R^d$ be a compact subset, $0<\alpha < d$ and $\varepsilon>0$. There exist constants $C_1>0$ depending only on $d$ and $\alpha$, and $C_2>0$ depending only on $\varepsilon,d$ and $\alpha$ such that
		\begin{equation*}
			C_2\mathcal{H}_\infty^{\alpha+\varepsilon}(E)^{\frac{\alpha}{\alpha+\varepsilon}} \leq \gamma_\alpha(E) \leq C_1 \mathcal{H}_\infty^\alpha(E).
		\end{equation*}
	\end{theorem}
	
	\begin{proof}
		
		We may assume that $d=2k+1$, since the even dimensional case is analogous. We start with the upper bound. Arguing as in the proof of theorem \ref{estimacio_hausdorf_analitica}, we just need to prove that for any distribution $T$ admissible for $\gamma_\alpha(E)$, any cube $Q\subset \R^d$, and any function $\varphi\in C_c^\infty(\R^d)$ supported in $\frac{3}{2}Q$ and satisfying $|\partial^\beta \varphi(x)|\leq C_\beta \ell(Q)^{-|\beta|}$ for any multi-index $\beta \in \mathbb{N}^d$ and $x \in \R^d$, one has
		\begin{equation}\label{eq4}
			|\lr T,\varphi\rr| \lesssim_{d,\alpha}\ell(Q)^\alpha.
		\end{equation}
		
		It is important that inequality \ref{eq4} does not depend either on $Q$ or $\varphi$.
		
		Let $(\varphi_i)_{i=1}^d$ be the functions defined in lemma \ref{formula_reprod_riesz}. For any $T$ admissible for $\gamma_\alpha(E)$,
		\begin{align*}
			|\lr T,\varphi \rr| \leq \sum_{i=1}^d\left|\lr T, \varphi_i * \frac{x_i}{|x|^{1+\alpha}}\rr\right|.
		\end{align*}
		
		We would like to justify that
		\begin{equation}\label{justificar_pasar_conv_riesz}
			\left|\lr T, \varphi_i * \frac{x_i}{|x|^{1+\alpha}}\rr\right| = \left|\int_{\R^d}\left(T*\frac{x_i}{|x|^{1+\alpha}}\right)(y)\varphi_i(y)\ dy\right|, 
		\end{equation}
		which a priori is not immediate since $\varphi_i$ has no compact support.
		
		Note that by definition $\varphi_i \in C^\infty(\R^d)$. Moreover, in the following computations, we will see that $\varphi_i \in L^1(\R^d)$. Therefore, taking this for granted, we deduce that for any multi-index $\beta\in \mathbb{N}^d$, $\partial^\beta \varphi_i \in C^\infty(\R^d)\cap L^1(\R^d)$.
		
		Let $\chi\in C^\infty(\R^d)$ such that $\chi \equiv 1$ on $B(0,1)$ and $\chi \equiv 0$ on $\R^d\setminus B(0,2)$. For $R\geq 1$, denote $\chi_R(x) = \chi\left(\frac{x}{R}\right)$ satisfying $\chi_R\in C^\infty(\R^d)$, $\chi_R \equiv 1$ on $B(0,R)$ and $\chi \equiv 0$ on $\R^d\setminus B(0,2R)$. Moreover for any multi-index $\beta\in \mathbb{N}^d$, $||\partial^\beta \chi_R||_{L^\infty(\R^d)}\leq ||\partial^\beta \chi||_{L^\infty(\R^d)}$.

		
		Define as well $\varphi_R^i = \chi_R\ \varphi_i$. Hence for each $R\geq 1$ one has
		\begin{equation*}
			\left|\lr T, \varphi_R^i * \frac{x_i}{|x|^{1+\alpha}}\rr\right| = \left|\int_{\R^d}\left(T*\frac{x_i}{|x|^{1+\alpha}}\right)(y)\varphi_R^i(y)\ dy\right|.
		\end{equation*}
		
		On the right hand side, we may apply dominated convergence, using that $\varphi_i \in L^1(\R^d)$ and $||\mathcal{R}_i^\alpha T||_{L^\infty(\R^d)}\leq 1$ by hypothesis. Thus,
		\begin{equation*}
			\left|\int_{\R^d}\left(T*\frac{x_i}{|x|^{1+\alpha}}\right)(y)\varphi_R^i(y)\ dy\right| \longrightarrow \left|\int_{\R^d}\left(T*\frac{x_i}{|x|^{1+\alpha}}\right)(y)\varphi^i(y)\ dy\right|,\ R\longrightarrow +\infty.
		\end{equation*}

		For the left hand side, one needs to check that
		\begin{equation*}
			\varphi_R^i* \frac{x_i}{|x|^{1+\alpha}}\longrightarrow \varphi_i* \frac{x_i}{|x|^{1+\alpha}}
		\end{equation*}
		in $C^\infty(\R^d)$. To this end, let $\beta \in \mathbb{N}^d$ be a multi-index, $K\subset \R^d$ a compact set and $M\geq 0$ such that $K \subset B(0,M)$.
		
		One has,
		\begin{equation*}
			\begin{aligned}
				&\sup_{x \in B(0,M)}
				\left|
				\int_{\mathbb{R}^d} \partial^\beta \varphi_i(y)\,
				\frac{x_i - y_i}{|x-y|^{1+\alpha}}\, dy
				-
				\int_{\mathbb{R}^d} \partial^\beta \varphi_R^i(y)\,
				\frac{x_i - y_i}{|x-y|^{1+\alpha}}\, dy
				\right| \\
				&\leq
				\sup_{x \in B(0,M)}
				\int_{B(x,1)}
				\left|\partial^\beta \varphi_i(y) - \partial^\beta \varphi_R^i(y)\right|
				\frac{1}{|x-y|^{\alpha}}\, dy \\
				&\quad +
				\sup_{x \in B(0,M)}
				\int_{\mathbb{R}^d \setminus B(x,1)}
				\left|\partial^\beta \varphi_i(y) - \partial^\beta \varphi_R^i(y)\right|
				\frac{1}{|x-y|^{\alpha}}\, dy \\
				&\leq
				\|\partial^\beta \varphi_i - \partial^\beta \varphi_R^i\|_{L^\infty(B(0,M+1))}
				\left(
				\int_{B(0,1)} \frac{1}{|y|^{\alpha}}\, dy
				\right)
				+
				\int_{\mathbb{R}^d}
				\left|\partial^\beta \varphi_i - \partial^\beta \varphi_R^i\right|\, dy \\
				&\longrightarrow 0,
				\ R \longrightarrow +\infty,
			\end{aligned}
		\end{equation*}
		where in the limit one uses Leibniz rule and dominated convergence. From this we conclude that
		\begin{equation*}
			\left|\lr T, \varphi^i_R * \frac{x_i}{|x|^{1+\alpha}}\rr\right| \longrightarrow  \left|\lr T, \varphi_i * \frac{x_i}{|x|^{1+\alpha}}\rr\right|,\ R\longrightarrow + \infty
		\end{equation*}
		and  \ref{justificar_pasar_conv_riesz}.
		
		We proceed to get estimate  \ref{eq4}. We denote $k_\alpha = |x|^{-d+\alpha}$,
		\begin{align*}
			|\lr T,\varphi\rr|&\leq \sum_{i=1}^{d} \int_{\R^d}||\mathcal{R}_i^\alpha T||_{L^\infty(\R^d)}|\varphi_i|\ dx \lesssim_{d,\alpha} \sum_{i=1}^{d} \int_{\R^d}\left|\int_{2Q}\Delta^k\partial_i  \varphi(y)k_\alpha(x-y)\ dy\right|\ dx\\
			&\leq \sum_{i=1}^{d}\left( \int_{3Q}\left|\int_{2Q}\Delta^k\partial_i  \varphi(y)k_\alpha(x-y)\ dy\right|\ dx +  \int_{\R^d\setminus 3Q}\left|\int_{2Q}\Delta^k\partial_i  \varphi(y)k_\alpha(x-y)\ dy\right|\ dx\right)\\
			&\leq \sum_{i=1}^{d}\left( \int_{3Q}\left|\int_{2Q}\Delta^k\partial_i  \varphi(y)k_\alpha(x-y)\ dy\right|\ dx +  \int_{\R^d\setminus 3Q}\left|\int_{2Q}  \varphi(y)\Delta^k\partial_ik_\alpha(x-y)\ dy\right|\ dx\right)\\
			&\leq  \sum_{i=1}^{d}\left[ \int_{3Q}\int_{2Q}|\Delta^k\partial_i  \varphi(y)||k_\alpha(x-y)|\ dy\ dx +  \int_{\R^d\setminus 3Q}\int_{2Q}  |\varphi(y)||\Delta^k\partial_ik_\alpha(x-y)|\ dy\ dx\right].
		\end{align*}
		
		where we applied integrations by parts since for each $x \in \R^d\setminus 3Q$, $k_\alpha(x-\cdot)\in C^\infty(2Q)$ and moreover, $\varphi$ has compact support in $\frac{3}{2}Q$.\\
		
		For the first integral in the previous formula, use that $d=2k+1$, then
		\begin{align}\label{eq2}
			\int_{3Q}\int_{2Q}|\Delta^k \partial_i \varphi(y)||k_\alpha(x-y)|\ dy\ dx \lesssim_{d}\ell(Q)^{-d} \int_{3Q}\int_{2Q}|k_\alpha(x-y)|\ dy\ dx.
		\end{align}
		
		Denote by $Q_0$ the cube centered at the origin with $l(Q_0)=1$ and $c_Q$ be the center of the cube $Q$. Changing variables as follows,
		\begin{align*}
			x' &= \frac{x-c_Q}{l(Q)}\to x = l(Q)x'+c_Q,\\
			\ y' &= \frac{y-c_Q}{l(Q)}\to y = l(Q)y'+c_Q,
		\end{align*}
		we have
		\begin{align}\label{eq3}
			\int_{3Q}\int_{2Q}|k_\alpha(x-y)|\ dy\ dx = \ell(Q)^{d+\alpha}\int_{3Q_0}\int_{2Q_0} \frac{1}{|x'-y'|^{d-\alpha}}\ dy'\ dx'.
		\end{align}
		
		Combining  \ref{eq2} and  \ref{eq3} we obtain 
		\begin{equation}\label{eq6}
			\int_{3Q}\int_{2Q}|\Delta^k\partial_i  \varphi(y)||k_\alpha(x-y)|\ dy\ dx \lesssim_d   \ell(Q)^{d}\int_{3Q_0}\int_{2Q_0} \frac{1}{|x'-y'|^{d-\alpha}}\ dy'\ dx'\lesssim_{d,\alpha}\ell(Q)^\alpha.
		\end{equation}

		On the other hand, if $x \in \R^d \setminus 3 Q$ and $y \in 2Q$, then $|\Delta^k \partial_i k_\alpha(x-y)|$ is well defined. Moreover it is not hard to check, using that $k_\alpha$ is radial, that $|\Delta^k \partial_i k_\alpha(x-y)|\lesssim_{d,\alpha} |x-y|^{\alpha-2d}$, where the implicit constant does not depend on $Q$.
		
		Thus, using the same change of variable as before,
		\begin{equation}\label{eq5}
			\begin{aligned}
				\int_{\R^d\setminus 3Q}\int_{2Q}  |\varphi(y)||\Delta^k\partial_ik_\alpha(x-y)|\ dy\ dx &\lesssim_{d,\alpha} \int_{\R^d \setminus 3Q}\int_{2Q}\frac{1}{|x-y|^{2d-\alpha}}\ dy\  dx\\
				&\leq l(Q)^{\alpha}\int_{\R^d \setminus 3Q_0}\int_{2Q_0}\frac{1}{|x'-y'|^{2d-\alpha}}\ dy'\  dx'\\
				&\lesssim_{d,\alpha}\ell(Q)^\alpha.
			\end{aligned}
		\end{equation}
		
		Hence  \ref{eq4} holds. Notice that, in particular, $\varphi_i\in L^1(\R^d)$ for each $i=1,\dots,d$.

		We now turn to the proof of the lower bound. Suppose that $\mathcal{H}_\infty^{\alpha+\varepsilon}(E)>0$; otherwise, there is nothing to prove. Using Frostman's lemma, there exists a measure $\mu$ supported on $E$ such that $\mu(B(x,r))\leq r^{\alpha+\varepsilon}$ for every ball $B(x,r)\subset \R^d$ and $\mu(E) \geq c\mathcal{H}_\infty^{\alpha+\varepsilon}(E)$, for some absolute constant $c>0$ depending only on $d,\alpha,\varepsilon$.

		For any $x \in \R^d$,
		\begin{align*}
			|\mathcal{R}_i^\alpha \mu(x)|\leq
			&\int_{\mathbb{R}^d} \frac{1}{|y - x|^{\alpha}} \, d\mu(y) = \int_{0}^{\infty} \mu\bigl(B(x, t^{-1/\alpha})\bigr) \, dt = \alpha \int_{0}^{\infty} \frac{\mu(B(x,r))}{r^{1+\alpha}} \, dr \\[6pt]
			&= \alpha \left(
			\int_{0}^{\mu(E)^{\frac{1}{\alpha+\varepsilon}}} 
			\frac{\mu(B(x,r))}{r^{1+\alpha}} \, dr
			+ 
			\int_{\mu(E)^{\frac{1}{\alpha+\varepsilon}}}^{\infty} 
			\frac{\mu(B(x,r))}{r^{1+\alpha}} \, dr
			\right) \\[6pt]
			&\le \alpha \left(
			\int_{0}^{\mu(E)^{\frac{1}{\alpha+\varepsilon}}} 
			\frac{r^{\alpha+\varepsilon}}{r^{1+\alpha}} \, dr
			+ 
			\int_{\mu(E)^{\frac{1}{\alpha+\varepsilon}}}^{\infty} 
			\frac{\mu(E)}{r^{1+\alpha}} \, dr
			\right) \\[6pt]
			&= \left( \frac{\alpha}{\varepsilon} + 1 \right)
			\mu(E)^{\frac{\varepsilon}{\alpha+\varepsilon}}.
		\end{align*}
		
		Hence, we may consider,
		\begin{equation*}
			T = \frac{\mu}{\left( \frac{\alpha}{\varepsilon} + 1 \right)
				\mu(E)^{\frac{\varepsilon}{\alpha+\varepsilon}}},
		\end{equation*}
		
		which is admissible for $\gamma_\alpha(E)$. Finally,
		\begin{align*}
			\gamma_\alpha(E) 
			&\ge \bigl|\langle T, 1 \rangle\bigr| = \frac{\mu(E)}{\left( \dfrac{\alpha}{\varepsilon} + 1 \right)
				\mu(E)^{\frac{\varepsilon}{\alpha+\varepsilon}}} \\[6pt]
			&= \frac{\varepsilon}{\alpha + \varepsilon} \,
			\mu(E)^{1 - \frac{\varepsilon}{\alpha+\varepsilon}} \gtrsim_{\varepsilon,\alpha}
			\mu(E)^{\frac{\alpha}{\alpha+\varepsilon}} \\[6pt]
			&\gtrsim_{\varepsilon,d,\alpha}
			\bigl(\mathcal{H}_\infty^{\alpha+\varepsilon}(E)\bigr)^{\frac{\alpha}{\alpha+\varepsilon}}.
		\end{align*}
		This completes the proof.
	\end{proof}
	
	\begin{corollary}
		For any compact set $E\subset \R^d$,
		\begin{itemize}
			\item If $\dim(E)>\alpha$, then $\gamma_\alpha(E)>0$.
			\item If $\dim(E)<\alpha$, then $\gamma_\alpha(E) = 0$.
		\end{itemize}
	\end{corollary}
	
	\subsection{Cantor sets with null $\gamma_\alpha$ capacity}
	
	The above characterization shows that the critical dimension for $\gamma_\alpha$ is $\alpha$. On the other hand, if $\gamma_\alpha(E)>0$ then $\mathcal{H}^\alpha_\infty(E)>0$ which means that $\mathcal{H}^\alpha(E)>0$.
	
	The natural question that arises is whether $\mathcal{H}^\alpha(E)>0$ implies $\gamma_\alpha(E)>0$. This turns out to be much more complicated that one could expect at first glance, and, surprisingly, the behaviour changes depending on whether $\alpha$ is an integer or not. This will be explored in detail in subsequent sections.
	
	Next we will construct a self similar Cantor set in $\R^d$ with positive and finite $\mathcal{H}^\alpha$ measure but null $\gamma_\alpha$ capacity. This will provide a negative answer to the previous question.
	
	Our example is inspired by the typical corner $1/4$ Cantor set in the setting of analytic capacity (see Garnett \cite{Garnett1970}). We construct the Cantor set as follows: we let $Q^0 = [0,1]^d$ and $s=2^{-\frac{d}{\alpha}}$. Now, consider $2^{d}$ cubes $Q_i^1$, $i=1,\dots,2^d$, each of side length $s$, contained in $Q^0$, and each of them containing exactly one vertex of $Q_0$. Inductively, each cube $Q_i^1$ is replaced by $2^d$ subcubes of side length $s^2$, placed as in the same step of the construction.
	
	In general, at the $k$-th generation, we have $N_k = 2^{dk}$ cubes, each of side length $\ell_k = \ell(Q_i^k) = 2^{-\frac{dk}{\alpha}}$. Let $E_k=\bigcup_{i=1}^{N_k}Q_i^k$. We define the Cantor set as $E = \bigcap_{k=1}^\infty E_k$, which is compact. 
	\begin{center}
		\begin{tikzpicture}[scale=5]
			
			\draw[thick] (0,0) rectangle (1,1);
			\node at (0.5,0.5) {$Q^0$};

			\foreach \x/\y in {0/0, 0/0.75, 0.75/0, 0.75/0.75} {
				\draw[thick] (\x,\y) rectangle ++(0.25,0.25);
			}

			\node at (0.875,0.875) {$Q_1^1$};
			\node at (0.125,0.875) {$Q_2^1$};
			\node at (0.125,0.125) {$Q_3^1$};
			\node at (0.875,0.125) {$Q_4^1$};
			
			\foreach \X/\Y in {0/0, 0/0.75, 0.75/0, 0.75/0.75} {
				\foreach \x/\y in {0/0, 0/0.1875, 0.1875/0, 0.1875/0.1875} {
					\draw[fill=black] (\X+\x,\Y+\y) rectangle ++(0.0625,0.0625);
				}
			}
			
			\node at (0.7,1.07) {$Q_2^2$};
			\node at (1.07,1.07) {$Q_1^2$};
			\node at (0.7,0.7) {$Q_3^2$};
			\node at (1.07,0.7) {$Q_4^2$};

		\end{tikzpicture}
	\end{center}

	For each $k\geq 1$, if $Q_i^k,Q_j^k$ are distinct cubes with the same parent, then
	\begin{equation}\label{distcubes}
		d(Q_i^k,Q_j^k) = \ell_{k-1}-2\ell_k = \frac{1}{s}\ell_{k}-2\ell_k = \ell_{k}\left(\frac{1}{s}-2\right) \gtrsim_{d,\alpha}  2^{-\frac{dk}{\alpha}}. 
	\end{equation}
	
	By construction, for each $k\geq 1$,
	\begin{equation*}
		\sum_{i=1}^{N_k} \ell(Q_i^k)^\alpha = 1.
	\end{equation*}
	
	This shows that $\mathcal{H}^\alpha(E)<\infty$. Indeed,
	\begin{equation*}
		\mathcal{H}^\alpha(E) \longleftarrow \mathcal{H}^\alpha_{2^{-\frac{dk}{\alpha}+\frac{1}{2}}}(E) \leq  \mathcal{H}^\alpha_{2^{-\frac{dk}{\alpha}+\frac{1}{2}}}(E_k)\leq \sum_{i=1}^{N_k}\text{diam}\left(Q_i^k\right)^\alpha \lesssim_{d,\alpha} 1,\ \text{as}\  k\longrightarrow \infty.
	\end{equation*}

	We want to show that $\mathcal{H}^\alpha(E)>0$. To this end, we are going to construct an $\alpha$-dimensional Ahlfors-David regular probability measure $\mu$. That is, 
	\begin{equation*}
		c^{-1}r^\alpha\leq\mu(B(x,r))\leq cr^\alpha,\quad \forall x \in \supp(\mu), \forall\  0\leq r\leq \text{diam}(\supp(\mu)),
	\end{equation*}
	for some absolute constant $c>0$.
	
	Using this measure and Frostman's lemma \ref{frostman}, we will conclude that $\mathcal{H}^\alpha(E)>0$.
	
	To this end, we define for each $k\geq 0$ a probability measure $\mu_k$ by
	\begin{equation*}
		\mu_k = \sum_{i=1}^{N_k}\frac{\ell(Q_i^k)^\alpha}{\mathcal{L}^d(Q_i^k)}\mathcal{L}^d \lfloor Q_i^k,
	\end{equation*}
	so that $\supp(\mu_k)\subset E_k$.
	
	For every compact set $K\subset \R^d$, the sequence of Radon measures $(\mu_k)_{k\geq 1}$ satisfies
	\begin{equation*}
		\sup_{k\geq 1}\mu_k(K)\leq 1.
	\end{equation*}
	Hence, by Mattila (\cite{Mattila1995}, p.18), there exists a Radon measure $\mu$ and a subsequence (that we still denote the same) such that
	\begin{equation*}
		\mu_k \xrightarrow{\phantom{aa} w\phantom{aa} } \mu,\ \text{as}\  k \longrightarrow \infty,
	\end{equation*}
	that is,
	\begin{equation*}
		\int_{\R^d}\varphi\ d\mu_k  \longrightarrow \int_{\R^d}\varphi\ d\mu,\ \text{as}\ k\longrightarrow \infty,\ \forall \varphi \in C_c(\R^d).
	\end{equation*}
	
	It is easy to check that $\supp(\mu)\subset E$ and that $\mu$ is a probability measure. Moreover, we have explicit control over the mass that $\mu$ assigns to each cube in every generation. Namely, for any $k\geq 1$ and $i=1,\dots,N_k$,
	\begin{equation*}
		\mu(Q_i^k) = \ell(Q_i^k)^\alpha.
	\end{equation*}
	
	It remains to show that $\mu$ is an $\alpha$-dimensional AD-regular measure. To this end, fix $x\in E$ and $0<r<\text{diam}(E)$. We may suppose that $r<1$ and let $k\geq 0$ such that $\ell_{k+1}\leq r<\ell_k$. By the previous bound, there exists a constant $C(d)>0$, depending only on $d$, such that the number of cubes of the $k$-th generation that intersect $B(x,r)$ is bounded above by $C(d)$.
	
	This means
	\begin{equation*}
		\mu(B(x,r))\leq C(d)\ell_k^\alpha \leq C(d)s^\alpha r^\alpha \lesssim_{d,\alpha}r^\alpha.
	\end{equation*}
	
	On the other hand, $B(x,r)$ contains a cube of a further generation. More precisely, let $m_0\geq 1$ be such that $s^{m_0}<\frac{1}{2\sqrt{d}}$. Then $\ell_{k+1+m_0}\leq \frac{r}{2\sqrt{d}}$, and therefore, since $x \in E$, there exists a cube of the $(k+1+m_0)$-th generation contained in $B(x,r)$. Denote such a cube by $Q_x^{k+1+m_0}$. Then
	\begin{equation*}
		\mu(B(x,r))\geq \mu(Q_x^{k+1+m_0}) = \ell_{k+1+m_0}^\alpha = s^{-\alpha(m_0+1)}\ell_{k}^\alpha \gtrsim_{d,\alpha} r^\alpha.
	\end{equation*}

	Since $\mu$ is an $\alpha$-dimensional AD-regular and supported on $E$, the $\alpha$-dimensional upper and lower densities of $\mu$ are bounded above and below. That is,
	\begin{align*}
		\Theta ^{* \alpha}(x,\mu)&:= \limsup_{r\to 0} \frac{\mu(B(x,r))}{(2r)^\alpha}\lesssim_{d,\alpha} 1,\\
		\Theta_*^{\alpha}(x,\mu)&:= \liminf_{r\to 0} \frac{\mu(B(x,r))}{(2r)^\alpha}\gtrsim_{d,\alpha} 1.
	\end{align*}
	
	By Mattila (\cite{Mattila1995}, p.95) we deduce that for any $A\subset \R^d$,
	\begin{align*}
		\mu(A) \lesssim_{d,\alpha}\mathcal{H}^\alpha\lfloor E(A),\\
		\mu(A) \gtrsim_{d,\alpha}\mathcal{H}^\alpha\lfloor E(A).
	\end{align*}
	In particular, $\mu$ and $\mathcal{H}^\alpha\lfloor E$ share the same null-sets, which means that $\mu << \mathcal{H}^\alpha\lfloor E$, $\mathcal{H}^\alpha\lfloor E << \mu$ and moreover, $\frac{d\mu}{d\mathcal{H}^\alpha\lfloor E},\frac{d\mathcal{H}^\alpha\lfloor E}{d\mu}$ are both in $L^\infty(\mathcal{H}^\alpha\lfloor E),L^\infty(\mu)$.

	We now prove two lemmas. The first shows that, if $\mathcal{H}^\alpha(E)<\infty$, every admissible distribution for $\gamma_\alpha(E)$ is in fact a finite signed Radon measure absolutely continuous with respect to $\mathcal{H}^\alpha\lfloor E$.
	
	\begin{lemma}(Prat \cite{Prat_2004_imrn}, p.948)\label{lemma_1_cantor}
		Let $0<\alpha<d$ and $E\subset \R^d$ be a compact set such that $\mathcal{H^\alpha}(E)<\infty$. If $T$ is an admissible distribution for $\gamma_\alpha(E)$, then $T$ is a finite signed Radon measure $\nu$, and moreover,
		\begin{equation}\label{lemma_1_abs_cont}
			d\nu  = h\  d\mathcal{H}^\alpha\lfloor E,\ \text{where}\ h\in L^\infty(\mathcal{H}^\alpha\lfloor E).
		\end{equation}
	\end{lemma}
	
	\begin{proof}
		Recall that 
		\begin{align*}
			T\colon C^\infty_c(\R^d) &\longrightarrow \R\\
			f &\longmapsto T(f):=\lr T,f\rr
		\end{align*}
		is linear. We show that there exists $C>0$, depending only on $d$ and $\alpha$, such that
		\begin{equation}\label{eq3_iesz_cantor}
			|T(f)|\leq C\mathcal{H}^\alpha(E)||f||_{L^\infty(\R^d)},\ \forall f \in C^\infty_c(\R^d).
		\end{equation}
		Assuming  \ref{eq3_iesz_cantor}, and since $\mathcal{H}^\alpha(E)<\infty$, we can extend $T$ by density to a bounded operator on $C_c(\R^d)$. Therefore, by the Riesz-Markov-Kakutani theorem, $T$ is a signed Radon measure.
		
		Given $\varepsilon>0$, we can cover the compact set $E$ by open balls $B_j$ of radius $r_j<\varepsilon$, $j=1,\dots,N$, such that
		\begin{equation}\label{lema_3.6_boles_inici}
			\sum_{j=1}^N 2^\alpha r_j^\alpha \leq \mathcal{H}^\alpha(E)+\varepsilon.
		\end{equation}
		Note that we may assume $\supp(f) \subset \bigcup_{j=1}^NB_j$ since $\supp(T)\subset E$. Let $\psi \in C^\infty_c(\R^d)$ satisfying $\supp(\psi)\subset B(0,1)$ and $\int_{\R^d}\psi(x)\ dx = 1$. Define
		\begin{equation*}
			\psi_\varepsilon(x) = \frac{1}{\varepsilon^d}\psi\left(\frac{x}{\varepsilon}\right).
		\end{equation*}
		
		Assume that $d=2k+1$, with even dimensions the argument is analogous. Using our reproducing formula   \ref{formula_reprod_riesz} and arguing as in theorem  \ref{riesz_cap_hausdorff}, we have
		\begin{equation}\label{eq_lemma_cantor_1}
			\begin{aligned}
				\left|\lr T, f*\psi_\varepsilon \rr\right| &\lesssim_{d,\alpha} \sum_{i=1}^d |f*\Delta^k\partial_i \psi_\varepsilon * k_\alpha|\ dx\\
				&= \sum_{i=1}^d \int_{\R^d}\left|\int_{\bigcup_{j=1}^NB_j}f(y)(\Delta^k \partial_i \psi_\varepsilon *k_\alpha)(x-y)\ dy\right|\ dx\\
				&\lesssim_{d} ||f||_{L^\infty(\R^d)}\cdot \sum_{j=1}^N r_j^d\cdot \sum_{i=1}^d \int_{\R^d}|(\Delta^k \partial_i \psi_\varepsilon* k_\alpha)(z)|\ dz.
			\end{aligned}
		\end{equation}
		
		Since for each $i=1,\dots,d$,
		
		\begin{align*}
			\int_{\R^d}|(\Delta^k \partial_i \psi_\varepsilon* k_\alpha)(z)|\ dz &= \int_{\R^d}\left|\int_{\R^d}\varepsilon^{-d}\Delta^k \partial_i \left(\psi\left(\frac{z-x}{\varepsilon}\right)\right)k_\alpha(x)\ dx\right|\ dz\\
			&=\int_{\R^d}\left|\int_{\R^d}\varepsilon^{-d-(2k+1)}\left(\Delta^k \partial_i \psi\right)\left(\frac{z-x}{\varepsilon}\right)k_\alpha(x)\ dx\right|\ dz,
		\end{align*}
		applying first the change of variables $x=\varepsilon u$ and then $z=\varepsilon t$ we obtain,
		\begin{align*}
			\int_{\R^d}|(\Delta^k \partial_i \psi_\varepsilon* k_\alpha)(z)|\ dz &= \int_{\R^d}\left|\int_{\R^d}\varepsilon^{-2d}\left(\Delta^k \partial_i \psi\right)\left(\frac{z}{\varepsilon}-u\right)k_\alpha(u)\varepsilon^{\alpha}\ du\right|\ dz\\
			&= \int_{\R^d}\left|\int_{\R^d}\varepsilon^{-d+\alpha}\left(\Delta^k \partial_i \psi\right)(t-u)k_\alpha(u)\ du\right|\ dt,
		\end{align*}
		and finally applying integration by parts and Tonelli, we get
		\begin{equation}\label{eq_lemma_cantor_2}
			\begin{aligned}
				\int_{\R^d} \big|(\Delta^k \partial_i \psi_\varepsilon * k_\alpha)(z)\big| \, dz
				&\lesssim_{d,\alpha} \varepsilon^{-d+\alpha}
				\Bigg(
				\int_{|u|\le 1} |\psi(u)|
				\int_{|t|\ge 2} \frac{1}{|t-u|^{2d-\alpha}} \, dt \, du \\
				&\hspace{3cm}
				+ \int_{|u|\le 1} |\Delta^k \partial_i \psi(u)|
				\int_{|t|\le 2} \frac{1}{|t-u|^{d-\alpha}} \, dt \, du
				\Bigg) \\
				&\lesssim_{d,\alpha} \varepsilon^{-d+\alpha}
				\left(
				\|\psi\|_{L^\infty(\R^d)}
				+ \|\Delta^k \partial_i \psi\|_{L^\infty(\R^d)}
				\right).
			\end{aligned}
		\end{equation}
		
		Plugging  \ref{eq_lemma_cantor_2} in  \ref{eq_lemma_cantor_1}, and using that $r_j<\varepsilon$,
		\begin{align*}
			\big|\langle T, f * \psi_\varepsilon \rangle\big|
			&\lesssim_{d,\alpha}
			\|f\|_{L^\infty(\R^d)} \,
			\varepsilon^{-d+\alpha}
			\sum_{j=1}^N r_j^d \le
			\|f\|_{L^\infty(\R^d)} \,
			\varepsilon^{-d+\alpha}
			\sum_{j=1}^N r_j^{\alpha + (d-\alpha)} \\[0.3em]
			&\le
			\|f\|_{L^\infty(\R^d)}
			\sum_{j=1}^N r_j^{\alpha} \lesssim_\alpha
			\|f\|_{L^\infty(\R^d)}
			\big(\mathcal{H}^\alpha(E) + \varepsilon\big),
		\end{align*}
		
		which proves \ref{eq3_iesz_cantor} by letting $\varepsilon\to 0$ and using that $f*\psi_\varepsilon \to f$ in $\mathcal{D}(\R^d)$.
		
		We claim that there exists $C>0$, depending only on $d$ and $\alpha$, such that for every open ball $B\subset \R^d$,
		\begin{equation}\label{eq_mu_H_alpha}
			|\nu(B)|\leq C \mathcal{H}^\alpha\lfloor E(\overline{B}).
		\end{equation}
		
		If \ref{eq_mu_H_alpha} holds, then by monotonicity, 
		\begin{equation}\label{eq_mu_H_alpha_bola_tanc_bola_obr}
			|\nu(\overline{B})|\leq C \mathcal{H}^\alpha\lfloor E(\overline{B}).
		\end{equation}
		By the same argument we deduce
		\begin{equation}\label{eq_mu_Hâlpha_boles}
			|\nu(B)|\leq C \mathcal{H}^\alpha\lfloor E(B).
		\end{equation}
		This implies that  \ref{eq_mu_Hâlpha_boles} holds for all Borel set $A\subset \R^d$. Indeed, define the following Radon measures
		\begin{align*}
			\lambda_+(A) &= CH^\alpha\lfloor E(A)+\nu(A),\\
			\lambda_-(A) &= CH^\alpha\lfloor E(A)-\nu(A).
		\end{align*}
		Since $\lambda_+,\lambda_-$ are non-negative on every open ball, they are non-negative on every open set. The conclusion then follows by outer regularity.
		
		Therefore for any Borel set $A\subset \R^d$
		\begin{equation*}
			|\nu(A)|\leq C \mathcal{H}^\alpha\lfloor E(A).
		\end{equation*}
		Hence, by Radon-Nikodym's theorem, \ref{lemma_1_abs_cont} holds.
		
		We now prove  \ref{eq_mu_H_alpha}. By inner regularity, for any $\delta>0$, there exists $K\subset E\setminus \overline{B}$ such that
		\begin{equation*}
			\mathcal{H}^\alpha(K)>\mathcal{H}^\alpha(E\setminus \overline{B})-\delta.
		\end{equation*}
		Let $\varepsilon>0$ small enough satisfying 
		\begin{align*}
			\varepsilon&< \frac{d(K,\overline{B})}{2},\\
			\mathcal{H}^\alpha_\varepsilon(K)&>\mathcal{H}^\alpha(K)-\delta.
		\end{align*}
		For this $\varepsilon$, let $(B_j)_{j=1}^N$ be the balls given in  \ref{lema_3.6_boles_inici} and denote
		\begin{align*}
			J_1 &= \{1\leq j\leq N\ |\ B_j \cap \overline{B}\neq \emptyset\},\\
			J_2 &= \{1\leq j\leq N\ |\ B_j \cap K\neq \emptyset\}.
		\end{align*}
		By construction $K\subset \bigcup_{j\in J_2}B_j$ and $r_j<\varepsilon$. From this we deduce that
		\begin{align*}
			\sum_{j\in J_2}2^\alpha r_j^\alpha &> \mathcal{H}^\alpha(K)-\delta,\\
			\max_{j=1,\dots,N} r_j &<\varepsilon <\frac{d(K,\overline{B})}{2}.
		\end{align*}
		The last condition implies $J_1 \cap J_2 = \emptyset$. Hence, 
		\begin{align*}
			\sum_{j\in J_1}2^\alpha r_j &\leq  \sum_{j=1}^N 2^\alpha r_j - \sum_{j\in J_2}2^\alpha r_j\\
			&\leq \mathcal{H}^\alpha(E)+\varepsilon - \mathcal{H}^\alpha(K)+\delta\\
			&\leq \mathcal{H}^\alpha(E)+\varepsilon - \mathcal{H}^\alpha(E\setminus \overline{B})+\delta\\
			&=\mathcal{H}^\alpha\lfloor E(\overline{B})+\varepsilon+\delta.
		\end{align*}
		
		If $\chi_B$ denotes the characteristic function of $B$, notice that arguing as before we deduce that
		\begin{equation}\label{eq_final_lema_3.6}
			\left|\lr \nu, \chi_{B\cap E} * \psi_\varepsilon \rr\right| \leq C || \chi_{B\cap E}||_{L^\infty(\R^d)} \sum_{j\in J_1}r_j^\alpha \leq C \left(\mathcal{H}^\alpha\lfloor E(\overline{B})+\varepsilon+\delta\right).
		\end{equation}
		
		On the other hand, for any $\varepsilon>0$,
		\begin{equation*}
			\nu(B) = \nu(B\cap E) = \lim_{\varepsilon \to 0} 
			\lr \nu, \chi_{B\cap E}*\psi_\varepsilon\rr.
		\end{equation*}
		Therefore, letting $\varepsilon,\delta \to 0$ in  \ref{eq_final_lema_3.6}, we obtain  \ref{eq_mu_H_alpha}, which finishes the proof.

	\end{proof}
	This lemma is inspired by Lemma 5.4 in \cite{MattilaParamonov1995}.
	
	\begin{lemma}\label{lemma_2_cantor}
		Let $\mu$ be a signed measure on $\R^d$ such that $|\mu|(B(x,r))\leq r^\alpha$. Suppose that for some $1\leq i\leq d$, $\mathcal{R}_i ^\alpha \mu \in L^\infty(\R^d)$. Then,
		\begin{equation*}
			\left|\mathcal{R}_{*,i}^\alpha \mu (x)\right|\leq C+\left|\left|\mathcal{R}_i^\alpha \mu\right|\right|_{L^\infty(\R^d)}\ \forall x \in \R^d,
		\end{equation*}
		for some constant $C>0$ depending only on $d$ and $\alpha$.
	\end{lemma}
	
	\begin{proof}
		Fix $\varepsilon>0$ and let $x\in \R^d$. We compute
		\begin{align*}
			&\frac{1}{ \mathcal{L}^d(B(0,1))\varepsilon^d}
			\int_{B(x,\varepsilon)}
			\left(
			\int_{B(x,\varepsilon)} \frac{1}{|y-z|^\alpha}\, d|\mu|(y)
			\right)
			\, dz\\
			&\leq
			\frac{1}{ \mathcal{L}^d(B(0,1))\varepsilon^d}
			\int_{B(x,\varepsilon)}
			\left(
			\int_{B(y,\varepsilon)} \frac{1}{|y-z|^\alpha}\, dz
			\right)
			\, d|\mu|(y) \\
			&\lesssim_{d,\alpha}
			\varepsilon^{-\alpha}\,|\mu|(B(x,\varepsilon)) \\
			&\leq 1 .
		\end{align*}
		This means that in particular we may find $z\in B(x,\varepsilon/2)$ such that
		\begin{equation}\label{eq1_lema2_cantor}
			\int_{B(x,\varepsilon)}\frac{1}{|y-z|^\alpha}\ d|\mu|(y)\lesssim_{d,\alpha}1.
		\end{equation}
		Now, 
		\begin{align*}
			\left|\mathcal{R}_{\varepsilon,i}^\alpha \mu(x) -\mathcal{R}_i^\alpha\mu(z)\right| &= \left|\int_{\R^d \setminus B(x,\varepsilon)}\frac{x_i-y_i}{|x-y|^{1+\alpha}}\ d |\mu| (y) -\int_{\R^d}\frac{z_i-y_i}{|z-y|^{1+\alpha}}\ d|\mu|(y)\right|\\
			&\leq \int_{B(x,\varepsilon)}\frac{1}{|z_i-y_i|^\alpha}\ d|\mu|(y) +\int_{\R^d\setminus B(x,\varepsilon)}\left|\frac{x_i-y_i}{|x-y|^{1+\alpha}}-\frac{z_i-y_i}{|z-y|^{1+\alpha}}\right|\ d|\mu|(y).
		\end{align*}
		
		For the second integral we use first the mean value theorem (for precise computations see the proof of lemma \ref{bmo_riesz_bound}) and we deduce that for fixed $y\in \R^d \setminus B(x,\varepsilon)$,
		\begin{equation*}
			\left|\frac{x_i-y_i}{|x-y|^{1+\alpha}}-\frac{z_i-y_i}{|z-y|^{1+\alpha}}\right| \lesssim_\alpha\frac{1}{|z_c(y)-y|^{1+\alpha}}|x-z|,
		\end{equation*}
		where $z_c(y) = (1-c)x+cz$, for some $c \in [0,1]$. Now, splitting the domain of integration into annuli,
		\begin{equation}\label{eq_2_lemma2_cantor}
			\begin{aligned}
				\int_{\R^d\setminus B(x,\varepsilon)}\left|\frac{x_i-y_i}{|x-y|^{1+\alpha}}-\frac{z_i-y_i}{|z-y|^{1+\alpha}}\right|\ d|\mu|(y) &\lesssim_\alpha \sum_{j=0}^{\infty}\int_{B(x,2^{j+1}\varepsilon)\setminus B(x,2^j\varepsilon)}\frac{|x-z|}{|z_c(y)-y|^{1+\alpha}}\ d|\mu|(y)\\
				&\lesssim \sum_{j=0}^\infty |\mu|(B(x,2^{j+1}\varepsilon))\frac{\varepsilon}{(2^j\varepsilon)^{1+\alpha}}\lesssim_{\alpha} \sum_{j=0}^\infty 2^{-j},
			\end{aligned}
		\end{equation}
		where we used the growth of $|\mu|$.
		
		Combining  \ref{eq1_lema2_cantor} and  \ref{eq_2_lemma2_cantor} we find that
		\begin{equation*}
			|\mathcal{R}_{\varepsilon,i}^\alpha\mu(x)|\leq |\mathcal{R}_{\varepsilon,i}^\alpha\mu(x)-\mathcal{R}_i^\alpha\mu(z)|+|\mathcal{R}_i^\alpha\mu(z)|\leq C+ \left|\left|\mathcal{R}_i^\alpha \mu\right|\right|_{L^\infty(\R^d)},
		\end{equation*}
		which proves the lemma.
		
	\end{proof}
	
	We may now prove that the Cantor set $E$ defined above has null $\gamma_\alpha$ capacity. The argument is inspired by Mateu and Prat (\cite{MateuPrat2024}, p.857) in the context of the fractional heat equation.
	
	\begin{theorem}
		Fix $0<\alpha<d$, the Cantor set $E$ defined above satisfies 
		$\gamma_\alpha(E) = 0$.
	\end{theorem}
	
	\begin{proof}
		Suppose, by contradiction, that $\gamma_\alpha(E)>0$. Then there exists an admissible distribution $T$ for $\gamma_\alpha(E)$ such that $|\lr T,1\rr|>0$. Since $\mathcal{H}^\alpha(E)<\infty$, Lemma \ref{lemma_1_cantor} implies that $T$ is a signed Radon measure $\nu$ supported on $E$ and absolutely continuous with respect to $\mathcal{H}^\alpha\lfloor E$, so that
		\begin{equation*}
			d\nu = h\mathcal{H}^\alpha\lfloor E,\ \text{with}\ h\in L^\infty(\mathcal{H}^\alpha\lfloor E).
		\end{equation*}
		
		From the properties of the Cantor set constructed above, the measures $\mu$ and $\mathcal{H}^\alpha\lfloor E$ are mutually absolutely continuous, and their Radon-Nikodym derivatives are essentially bounded. In particular $\nu << \mu$, and writing $f = \frac{d\nu}{d\mu}\in L^\infty(\mu)$, we have $d\nu = f d\mu$.
		

		Notice that since $\mu$ has $\alpha$-growth and $f\in L^\infty(\mu)$,
		\begin{equation*}
			|\nu|(B(x,r))\leq ||f||_{L^\infty(\R^d)}\ \mu(B(x,r))\lesssim_{d,\alpha} r^\alpha,\ \forall x\in \R^d,\ r>0.
		\end{equation*}
		
		Since no coordinate is distinguished in the $\alpha$-Riesz transform, we work with the $d$-th component for convenience. Moreover, since $\nu$ is admissible for $\gamma_\alpha(E)$, by Lemma \ref{lemma_2_cantor} we have that    
		\begin{equation*}
			\left|\mathcal{R}^\alpha_{d,*}\nu (x)\right|\leq K,\ \forall x\in \R^d,
		\end{equation*}
		for some constant $K>0$ depending only on $d$ and $\alpha$.
		
		We now introduce an auxiliary operator that plays the role of the maximal operator but is adapted to the dyadic structure of the Cantor set.
		Fix $x_0\in E$ and let $Q_{x_0}^k$ denote the cube of the $k$-th generation that contains $x_0$. Using the separation of the cubes \ref{distcubes}, there exists a constant $c>0$, depending only on $d$ and $\alpha$, such that $B(x_0,c\ell_k)$ does not intersect any cube of the $k$-th generation apart from $Q_{x_0}^k$. Now we have
		\begin{align*}
			\left|\mathcal{R}_d^\alpha \left(\chi_{\R^d \setminus Q_{x_0}^k }\nu\right) (x_0)\right| &= \left|\int_{\R^d \setminus Q_{x_0}^k}\frac{y_d-x_{0,d}}{|y-x_0|^{1+\alpha}}\ d\nu \right|\\
			&= \left|\int_{\R^d\setminus B(x_0,c\ell_k)
			}\frac{y_d-x_{0,d}}{|y-x_0|^{1+\alpha}}\ d\nu \right| + \left|\int_{Q_{x_0}^k\setminus B(x_0,c\ell_k)
			}\frac{y_d-x_{0,d}}{|y-x_0|^{1+\alpha}}\ d\nu \right|\\
			&=: I_1+I_2.
		\end{align*}
		
		We already know that $I_1 \leq K$. For the second integral we use the growth of $|\nu|$,
		\begin{equation*}
			I_2 \leq \int_{Q_{x_0}^k\setminus B(x_0,c\ell_k)}\frac{1}{|y-x_0|^\alpha}\ d|\nu|\leq \frac{1}{(c\ell_k)^{\alpha}}|\nu|(Q_{x_0}^k)\leq \frac{1}{(c\ell_k)^\alpha}|\nu|(B(x_0,2\ell_k))\lesssim_{d,\alpha}1.
		\end{equation*}
		
		Therefore, what we deduce is that
		
		\begin{equation}\label{eq_contra_cantor}
			\widetilde{\mathcal{R}_{d,*}^\alpha}\nu(x):= \sup_{k\geq 0}\left|\mathcal{R}_d^\alpha \left(\chi_{\R^d \setminus Q_{x_0}^k }\nu\right) (x)\right|\leq K',\ \forall x\in \R^d,
		\end{equation}
		for some constant $K'>0$ depending only on $d$ and $\alpha$. We aim to contradict this fact.
		
		Since $\nu\neq 0$, we have $f\neq 0$ in $L^1(\mu)$. Replacing $\nu$ by $-\nu$ if necessary, we may assume that $f>0$ on a set of positive $\mu$ measure. Hence there exists a Lebesgue point $\xi_0\in E$ such that $f(\xi_0)>0$. Since the point $x_0$ was arbitrary in $E$, we may assume that $x_0=\xi_0$.
		
		Let $\varepsilon>0$ small enough, to be chosen later, and $k\geq 1$ large enough such that
		\begin{equation}\label{eq_thm_cantor_lebesgue}
			\frac{1}{\mu(Q_{x_0}^k)}\int_{Q_{x_0}^k}|f(y)-f(x_0)|\ d\mu(y) \leq \varepsilon.
		\end{equation}
		
		Let $m\geq 1$ to be fixed below as well. Now we will see that for $\varepsilon>0$ small enough, depending only on $m$ and $f(x_0)$, for any cube $Q_j^h$ contained in $Q_{x_0}^k$, for $k\leq h\leq k+m$, one has
		\begin{equation}\label{eq_thm_cantor_mesures}
			\frac{1}{2}f(x_0)\mu(Q_j^h)\leq \nu(Q_j^h)\leq 2f(x_0)\mu(Q_j^h).
		\end{equation}
		
		To prove the inequality, first note that
		\begin{equation*}
			\nu(Q_j^h) = f(x_0)\mu(Q_j^h)+\int_{Q_{j}^h}(f(y)-f(x_0))\ d\mu(y),
		\end{equation*}
		which means
		\begin{equation*}
			|\nu(Q_j^h)-f(x_0)\mu(Q_j^h)|\leq \int_{Q_j^h}|f(y)-f(x_0)|\ d\mu(y) \leq \int_{Q_{x_0}^k}|f(y)-f(x_0)|\ d\mu(y) \leq \varepsilon\mu(Q_{x_0}^k).
		\end{equation*}
		On the other hand,
		\begin{equation*}
			\mu(Q_{x_0}^k) = \mu(Q_j^h)\left(\frac{1}{s}\right)^{h-k}\leq \mu(Q_j^h)\left(\frac{1}{s}\right)^m.
		\end{equation*}
		
		Hence,
		\begin{equation*}
			|\nu(Q_j^h)-f(x_0)\mu(Q_j^h)|\leq \varepsilon\ \mu(Q_j^h)\left(\frac{1}{s}\right)^m \leq \frac{1}{2}f(x_0)\mu(Q_j^h),
		\end{equation*}
		taking $\varepsilon>0$ small enough. This gives immediately \ref{eq_thm_cantor_mesures}.
		
		Notice that writing $\nu = \nu^+-\nu^-$ (Jordan's decomposition), and using that $f(x_0)>0$, one has
		\begin{equation}\label{thm_cantor_des_v_menys}
			\nu^-(Q_{x_0}^k) = \int_{Q_{x_0}^k}f^-(y)\ d\mu(y) \leq \int_{Q_{x_0}^k}|f(y)-f(x_0)|\ d\mu(y) \leq \varepsilon\mu(Q_{x_0}^k),
		\end{equation}
		where we have used  \ref{eq_thm_cantor_lebesgue}. 
		
		Let $z$ be one upper corner of $Q_{x_0}^k$, that is, $z_d$, the $d$-th component of $z$, is maximal in $Q_{x_0}^k$. Note that
		\begin{align*}
			\left| \mathcal{R}_d^\alpha\left(\chi_{Q_z^k \setminus Q_z^{k+m}}\ \nu\right)(z)\right| &= \left|\int_{Q_z^k\setminus Q_z^{k+m}}\frac{y_d-z_d}{|y-z|^{1+\alpha}}\ d\nu(y)\right|\\
			&\leq \left|\int_{\R^d\setminus Q_z^k} \frac{y_d-z_d}{|y-z|^{1+\alpha}}\ d\nu(y)\right|+ \left|\int_{\R^d\setminus Q_z^{k+m}} \frac{y_d-z_d}{|y-z|^{1+\alpha}}\ d\nu(y)\right|\\
			&\leq 2\ \widetilde{\mathcal{R}_{d,*}^\alpha}\nu(z).
		\end{align*}
		
		Hence,
		\begin{align*}
			\widetilde{\mathcal{R}_{d,*}^\alpha}\nu(z) &\geq \frac{1}{2}\left| \mathcal{R}_d^\alpha\left(\chi_{Q_z^k \setminus Q_z^{k+m}}\ \nu\right)(z)\right|\\
			&\geq\frac{1}{2}\left| \mathcal{R}_d^\alpha\left(\chi_{Q_z^k \setminus Q_z^{k+m}}\ \nu^+\right)(z)\right|- \frac{1}{2}\left| \mathcal{R}_d^\alpha\left(\chi_{Q_z^k \setminus Q_z^{k+m}}\ \nu^-\right)(z)\right|.
		\end{align*}
		
		Notice as well that $d(z,Q_z^k \setminus Q_z^{k+m})\geq \ell(Q_z^{k+m})$. To illustrate the situation look at the following picture.
		\begin{center}
			\begin{tikzpicture}[scale=6, every node/.style={scale=0.9}]
				
				\def\L{0.75}           
				\def\sTwo{0.25}     
				
				\coordinate (z) at (\L,\L);
				
				\draw[line width=1pt, draw=black]
				(0,0) rectangle (\L,\L);
				\node at (0.38,0.38) {$Q_z^{\,k}$};
				
				\draw[line width=0.9pt, draw=black]
				({\L-\sTwo},{\L-\sTwo}) rectangle (\L,\L);
				\node at ({\L-\sTwo/2},{\L-\sTwo/2}) {$Q_z^{\,k+m}$};

				\node at ({\L-\sTwo/2},{\L-\sTwo/2}) {$Q_z^{\,k+m}$};
				\filldraw (z) circle (0.25pt)
				node[anchor=south east, xshift=-1pt, yshift=-1pt] {$z$};
				
				\coordinate (Pnear) at ({\L-\sTwo},\L);
				
				
				
			\end{tikzpicture}
		\end{center}
		
		Now, we proceed to estimate the part with $\nu^-$,
		\begin{align*}
			\left| \mathcal{R}_d^\alpha\left(\chi_{Q_z^k \setminus Q_z^{k+m}}\ \nu^-\right)(z)\right| &= \left|\int_{Q_z^k\setminus Q_z^{k+m}}\frac{y_d-z_d}{|y-z|^{1+\alpha}}\ d\nu^-(y)\right|\leq \frac{\nu^-(Q_z^k)}{\ell(Q_z^{k+m})^\alpha}\\
			&\leq \frac{\varepsilon \mu(Q_z^k)}{\ell(Q_z^{k+m})^\alpha} = \frac{\varepsilon \mu(Q_z^k)}{s^{m\alpha}\ell(Q_z^k)^\alpha}\leq \varepsilon s^{-m\alpha},
		\end{align*}
		where we have used  \ref{thm_cantor_des_v_menys} and the fact that $\mu(Q_z^{k})=\ell(Q_z^k)^\alpha$.
		
		For the term with $\nu^+$,
		\begin{align*}
			\left|\mathcal{R}_d^\alpha\left(\chi_{Q_z^k \setminus Q_z^{k+m}}\ \nu^+\right)(z)\right|= \sum_{h=k}^{k+m-1} \int_{Q_z^h\setminus Q_{z}^{h+1}}\frac{z_d-y_d}{|z-y|^{1+\alpha}}\ d\nu^+(y).
		\end{align*}
		Notice that for each $h=k\dots,k+m-1$, $Q_z^h\setminus Q_z^{h+1}$ contains a cube $Q_{j_h}^{h+1}$ such that for each $y\in Q_{j_h}^{h+1}$, $|z-y|\geq z_d-y_d\geq \ell (Q_{j_h}^{h+1})$.
		
		Therefore,
		\begin{align*}
			\left|\mathcal{R}_d^\alpha\left(\chi_{Q_z^k \setminus Q_z^{k+m}}\ \nu^+\right)(z)\right|&\geq \sum_{h=k}^{k+m-1}\int_{Q_{j_h}^{h+1}}\frac{1}{|z-y|^{1+\alpha}}\ d\nu^+(y)\\
			&\geq \sum_{h=k}^{k+m-1}\frac{\nu^+(Q_{j_h}^{h+1})}{\ell(Q_{j_h}^{h+1})^\alpha}\geq \frac{1}{2}\sum_{h=k}^{k+m-1}\frac{f(x_0)\mu(Q_{j_h}^{h+1})}{\mu(Q_{j_h}^{h+1})}\\
			&=\frac{1}{2}(m-1)f(x_0)>0,
		\end{align*}
		where we have used  \ref{eq_thm_cantor_mesures}.
		
		Finally,
		\begin{equation*}
			\widetilde{\mathcal{R}_{d,*}^\alpha}\nu(z)\gtrsim (m-1)f(x_0)-\varepsilon s^{-m\alpha}.
		\end{equation*}
		
		From this, we can derive a contradiction to \eqref{eq_contra_cantor} by first choosing $m$ sufficiently large and then taking $\varepsilon>0$ sufficiently small.

	\end{proof}

	\subsection{The $\mathrm{BMO}$ variant of the $\alpha$-Riesz capacity}

	We now introduce a $\mathrm{BMO}$ variant of the $\alpha$-Riesz capacity as follows,
	
	\begin{definition}[The \textbf{$\mathrm{BMO}$ variant of the $\alpha$-Riesz capacity}]
		Let $0<\alpha<d$ and $E\subset \R^d$ be a compact set. We define
		\begin{equation*}
			\gamma_{\alpha,\mathrm{BMO}}(E) 
			:= \sup  
			\bigl| \langle T, 1 \rangle \bigr|,
		\end{equation*}
		where the supremum is taken over all real distributions $T$ supported on $E$ such that for each $1\leq i\leq d$, $ T*\frac{x_i}{|x|^{1+\alpha}} \in \mathrm{BMO}(\R^d)$ and
		\begin{equation*}
			\sup_{1\leq i\leq d}\left|\left| T*\frac{x_i}{|x|^{1+\alpha}}\right|\right|_{\mathrm{BMO}(\R^d)}\leq 1.
		\end{equation*}
		Such distributions are called admissible for $\gamma_{\alpha,\mathrm{BMO}}(E)$.
	\end{definition}
	
	We aim to generalize the result of Theorem \ref{estimacio_cap_analitica_bmo}. To this end, we require the following lemma, which is inspired by Lemma \ref{lemma_1_bmo}.
	
	\begin{lemma}\label{bmo_riesz_bound}
		Let $0<\alpha<d$ and let $\mu$ be a finite measure on $\R^d$ such that $\mu(B(w,r))\leq r^\alpha$ for every ball $B(w,r)\subset \R^d$. Then there exists a constant $C>0$, depending only on $d$ and $\alpha$, such that for each $1\leq i\leq d$,
		\begin{equation*}
			||\mathcal{R}_i^\alpha\mu||_{\mathrm{BMO}(\R^d)}\leq C.
		\end{equation*}
	\end{lemma}
	
	\begin{proof}
		
		We are going to prove that there exists a constant $C>0$, depending only on $d$ and $\alpha$, such that for every ball $B(w,r)\subset \R^d$ there exists $a\in \R^d$ satisfying
		\begin{equation}\label{goal_lema_3.10}
			\frac{1}{|B(w,r)|}\int_{B(w,r)}\left|\mathcal{R}_i^\alpha \mu(y)-a\right|\ dy \leq C.
		\end{equation}
		
		Fix a ball $B=B(w,r)\subset \R^d$ and denote $B^*=B(w,2r)$. Consider the decomposition $\mathcal{R}_i^\alpha \mu (y) = g_1(y)+g_2(y)$, where
		\begin{align*}
			g_1(y)  &= \int_{B^*}\frac{y_i-u_i}{|y-u|^{1+\alpha}}\ d\mu(u),\\
			g_2(y)  &= \int_{\R^d \setminus B^*}\frac{y_i-u_i}{|y-u|^{1+\alpha}}\ d\mu(u). 
		\end{align*}
		
		By Tonelli's theorem,
		\begin{align*}
			\frac{1}{|B|}\int_{B}|g_1(y)|\ dy &\leq  \frac{1}{|B|} \int_{B^*}\left(\int_{B}\frac{|y_i-u_i|}{|y-u|^{1+\alpha}}\ dy\right)\ d\mu(u)\\
			&\leq  \frac{1}{|B|} \int_{B^*}\left(\sup_{u \in B^*}\int_{B}\frac{|y_i-u_i|}{|y-u|^{1+\alpha}}\ dy\right)\ d\mu(u)\\
			&\leq  \frac{1}{|B|}\mu(B^*)\sup_{u \in B^*}\int_{B}\frac{|y_i-u_i|}{|y-u|^{1+\alpha}}\ dy.
		\end{align*}
		
		Using the estimate
		\begin{equation*}
			\int_{B(\xi,r)} \frac{|z_i|}{|z|^{1+\alpha}}\ dz \lesssim_{d,\alpha} r^{d-\alpha},
		\end{equation*}
		
		and the change of variables $z=y-u$, we obtain
		\begin{align*}
			\frac{1}{|B|}\int_{B}|g_1(y)|\ dy &\leq \frac{\mu(B^*)}{|B|}\sup_{u \in B^*}\int_{B}\frac{|y_i-u_i|}{|y-u|^{1+\alpha}}\ dy \leq \frac{r^\alpha}{|B|} \sup_{u \in B^*}\int_{B(w-u,r)}\frac{|z_i|}{|z|^{1+\alpha}}\ dz \\
			&\lesssim_{d,\alpha} 1.
		\end{align*}

		For the second term fix $a = g_2(w)$. Then by Tonelli's theorem,
		\begin{align*}
			\frac{1}{|B|} \int_{B}|g_2(y)-a|\ dy  \leq  \frac{1}{|B|}  \int_{\R^d \setminus B^*}\left(\int_{B}\left|\frac{y_i-u_i}{|y-u|^{1+\alpha}}-\frac{w_i-u_i}{|w-u|^{1+\alpha}} \right|\ dy\right)\ d\mu(u).
		\end{align*}
		
		We claim that for any $y\in B$ and $u \in \R^d \setminus B^*$,
		\begin{equation}\label{cota_2}
			\left|\frac{y_i-u_i}{|y-u|^{1+\alpha}}-\frac{w_i-u_i}{|w-u|^{1+\alpha}} \right|\lesssim_\alpha\frac{r}{|u-w|^{1+\alpha}}.
		\end{equation}
		
		If \ref{cota_2} holds, then
		\begin{align*}
			\frac{1}{|B|}\int_{B}|g_2(y)-a|\ dy  \lesssim_{\alpha}  \frac{1}{|B|}\int_{\R^d \setminus B^*}\left(\int_{B} \frac{r}{|u-w|^{1+\alpha}}\ dy\right)\ d\mu(u) \lesssim \frac{r^{d+1}}{|B|}\int_{\R^d \setminus B^*}\frac{1}{|u-w|^{1+\alpha}}\ d\mu(u).
		\end{align*}
		Now, 
		\begin{align*}
			\int_{\R^d \setminus B^*} \frac{1}{|u-w|^{\alpha+1}}\ d\mu(u) &= \int_{\R^d \setminus B(w,2r)} \frac{1}{|u-w|^{\alpha+1}}\ d\mu(u)\\
			&= \sum_{k=0}^{\infty} \int_{B(w,2^{k+1}r)\setminus B(w,2^k r)} \frac{1}{|u-w|^{\alpha+1}}\ d\mu(u)\\
			& \lesssim_\alpha \frac{1}{r}.
		\end{align*}
		
		Therefore,
		\begin{equation*}
			\frac{1}{|B|}\int_{B}|g_2(y)-a|\ dy\leq C.
		\end{equation*}
		Combining the estimates for $g_1$ and $g_2$ we obtain  \ref{goal_lema_3.10}.
		
		We finally check the claim \ref{cota_2}. To this purpose consider
		\begin{align*}
			f \colon \R^d \setminus \{u\}&\longrightarrow \R\\
			z &\longmapsto \frac{z_i-u_i}{|z-u|^{1+\alpha}}.
		\end{align*}
		Denote $v = \frac{z-u}{|z-u|}$. For each $1\leq i\leq d$, $(z_i-u_i) = |z-u|v_i$ and $z-u = |z-u|v$. With this notation we have
		\begin{equation*}
			\left|\frac{\partial}{\partial z_j}f(z)\right| = \left|\delta_{i,j}|z-u|^{-(1+\alpha)}-(1+\alpha)v_iv_j|z-u|^{-(1+\alpha)}\right| \leq \frac{2+\alpha}{|z-u|^{1+\alpha}}.
		\end{equation*}
		Applying the mean value theorem,
		\begin{equation*}
			\left|\frac{y_i-u_i}{|y-u|^{1+\alpha}}-\frac{w_i-u_i}{|w-u|^{1+\alpha}} \right|\leq \frac{2+\alpha}{|z_c-u|^{1+\alpha}}|y-w|\lesssim_\alpha \frac{r}{|z_c-u|^{1+\alpha}},\
		\end{equation*}
		where $z_c =(1-c)y+cw$ for some $c\in [0,1]$.
		
		Note that,
		\begin{equation*}
			|z_c-u|\geq |u-w|-|z_c-w|\geq |u-w|-r.
		\end{equation*}
		Moreover, since $|u-w|\geq 2r$ then $|u-w|-r\geq |u-w|/2$. Thus,
		\begin{equation*}
			(|u-w|-r)^{1+\alpha}\geq \left(\frac{|u-w|}2{}\right)^{1+\alpha}\geq 2^{-(1+\alpha)}|u-w|^{1+\alpha}.
		\end{equation*}
		Therefore,
		\begin{equation*}
			\left|\frac{y_i-u_i}{|y-u|^{1+\alpha}}-\frac{w_i-u_i}{|w-u|^{1+\alpha}} \right|\lesssim_\alpha \frac{r}{|z_c-u|^{1+\alpha}} \lesssim_\alpha \frac{r}{|u-w|^{1+\alpha}}
		\end{equation*}
		as we wanted.
	\end{proof}
	
	Using this lemma we now proceed to characterize $\gamma_{\alpha,\mathrm{BMO}}$. To this end, we recall a consequence of the John--Nirenberg inequality that will be used in the proof.
	
	\begin{theorem}(\textbf{John--Nirenberg}, \cite{Duoandikoetxea2001}, p.125)\label{john_niren}
		Let $1<p<\infty$ and $f \in \mathrm{BMO}(\R^d)$. Then
		\begin{equation*}
			\sup_{Q}\left(\frac{1}{|Q|}\int_{Q}|f(x)-f_Q|^p\right)^{\frac{1}{p}} \lesssim_p ||f||_{\mathrm{BMO}(\R^d)}.
		\end{equation*}
	\end{theorem}
	
	\begin{theorem}\label{estimacio_cap_riesz_bmo}
		Let $E \subset \R^d$ be a compact subset and $0<\alpha<d$. Then there exists a constant $C>0$, depending only on $d$ and $\alpha$, such that
		\begin{equation*}
			\frac{1}{C}\mathcal{H}^{\alpha}_\infty(E)\leq \gamma_{\alpha,\mathrm{BMO}}(E) \leq C\mathcal{H}^{\alpha}_\infty(E).
		\end{equation*}
	\end{theorem}
	
	\begin{proof}
		
		The lower bound follows immediately from Lemma \ref{bmo_riesz_bound} by arguing as in theorem  \ref{estimacio_cap_analitica_bmo}.
		
		For the upper bound, we assume that $d=2k+1$, since the even dimensional case is analogous. It suffices to show that for any distribution $T$ admissible for $\gamma_{\alpha,\mathrm{BMO}}(E)$,
		\begin{equation}\label{eq4_2}
			|\lr T,\varphi\rr| \lesssim_{d,\alpha}\ell(Q)^\alpha,
		\end{equation}
		
		where $Q\subset \R^d$ is a cube and $\varphi \in C^\infty_c(\R^d)$ satisfies the assumptions of Lemma \ref{harvey_polk_func}, namely $\supp(\varphi)\subset \frac{3}{2}Q$ and $|\partial^\beta \varphi(x)|\leq C_\beta \ell(Q)^{-|\beta|}$ for any multi-index $\beta \in \mathbb{N}^d$ and $x \in \R^d$. It is important that the inequality \ref{eq4_2} is independent of both $Q$ and $\varphi$.
		
		Let $(\varphi_i)_{i=1}^d$ be the functions associated with $\varphi$ in Lemma \ref{formula_reprod_riesz} and set $k_\alpha = |x|^{-d+\alpha}$. Let $T$ be admissible for $\gamma_{\alpha,\mathrm{BMO}}(E)$.
		
		For each $1\leq i\leq d$, denote by $(\mathcal{R}_i^\alpha T)_Q$ the average of $\mathcal{R}_i^\alpha T$ over $Q$. Then
		\begin{align}\label{eq7}
			|\langle T,\varphi\rangle|
			&= \left|\left\langle T,\sum_{i=1}^d \varphi_i*\frac{x_i}{|x|^{1+\alpha}}\right\rangle\right| \nonumber\\
			&= \left|\sum_{i=1}^{d} \int_{\R^d}(\mathcal{R}_i ^\alpha T)(x)\varphi_i(x)\, dx\right| \nonumber\\
			&= \left|\sum_{i=1}^{d} \int_{\R^d}\left((\mathcal{R}_i ^\alpha T)(x)-(\mathcal{R}_i ^\alpha T)_Q\right)\varphi_i(x)\, dx\right|.
		\end{align}

		We need to justify the last two equalities in  \ref{eq7}. For the first one, arguing as in Theorem \ref{riesz_cap_hausdorff}, it suffices to show that
		\begin{equation*}
			\int_{\R^d}\left|(\mathcal{R}_i ^\alpha T)(x)\varphi_i(x)\right|\  dx<+\infty.
		\end{equation*}
		This will follow from the estimates below, since we will prove that 
		\begin{equation*}
			\int_{\R^d}\left|(\mathcal{R}_i ^\alpha T)(x)-(\mathcal{R}_i ^\alpha T)_Q\right||\varphi_i(x)|\ dx<+\infty,
		\end{equation*}
		and $\varphi_i \in L^1(\R^d)$. For the second equality it suffices to show that
		\begin{equation*}
			\int_{\R^d}\varphi_i(x)\ dx  = 0.
		\end{equation*}
		Indeed, 
		\begin{equation*}
			\int_{\R^d}\varphi(x)\ dx = \widehat{\varphi}_i(0)
		\end{equation*}
		and this vanishes by the Fourier representation given by Lemma \ref{formula_reprod_riesz}, since $\alpha<d$.

		
		Fix $1\leq i\leq d$ and write $f = \mathcal{R}_i ^\alpha T$. 
		\begin{align*}
			|\langle T,\varphi\rangle|
			&\le \sum_{i=1}^{d} \int_{\R^d} |f(x)-f_Q|\,|\varphi_i(x)|\, dx \\
			&\lesssim_{d,\alpha}
			\sum_{i=1}^{d}
			\int_{\R^d} |f(x)-f_Q|
			\left|
			\int_{2Q} \Delta^k \partial_i \varphi_Q(y)\, k_\alpha(x-y)\, dy
			\right| dx \\
			&=
			\sum_{i=1}^{d}
			\Bigg[
			\int_{3Q} |f-f_Q|
			\left(
			\int_{2Q}
			\big|\Delta^k \partial_i \varphi_Q(y)\, k_\alpha(x-y)\big|
			\, dy
			\right) dx \\
			&\qquad\quad
			+
			\int_{\R^d\setminus 3Q} |f(x)-f_Q|
			\left(
			\int_{2Q}
			\big|\Delta^k \partial_i \varphi_Q(y)\, k_\alpha(x-y)\big|
			\, dy
			\right) dx
			\Bigg].
		\end{align*}
		
		We estimate the two integral separately. Applying Cauchy-Schwarz to the local part,
		\begin{align*}
			&\int_{3Q} |f(x) - f_Q|
			\left( 
			\int_Q 
			\big| \Delta^k \partial_i \varphi_Q(y)\, k_\alpha(x-y) \big|
			\, dy 
			\right)
			\, dx
			\\
			&\leq
			\left(
			\int_{3Q} |f(x) - f_Q|^2\, dx
			\right)^{1/2}
			\left(
			\int_{3Q}
			\left(
			\int_{2Q} 
			\big| \Delta^k \partial_i \varphi_Q(y)\, k_\alpha(x-y) \big|
			\, dy
			\right)^2
			dx
			\right)^{1/2}=:J_1\cdot J_2,
		\end{align*}
		the last equality begin the definition of $J_1$ and $J_2$.

		By the John--Nirenberg inequality \ref{john_niren} and condition $||f||_{\mathrm{BMO}(\R^d)}\leq 1$,
		\begin{align*}
			J_1= ||f-f_Q||_{L^2(3Q)}
			&\leq ||f-f_{3Q}||_{L^2(3Q)}+||f_{3Q}-f_Q||_{L^2(3Q)}\\ 
			&\lesssim|Q|^{\frac{1}{2}}+ |f_{3Q}-f_Q||Q|^{\frac{1}{2}}\lesssim |Q|^{\frac{1}{2}}= \ell(Q)^{\frac{d}{2}},
		\end{align*}
		where we have used that
		\begin{equation*}
			|f_{3Q}-f_Q|\leq \frac{1}{|3Q|}\int_{3Q}|f(x)-f_Q|\ dx\leq ||f||_{\mathrm{BMO}(\R^d)}\leq 1.
		\end{equation*}

		On the other hand,
		\begin{equation*}
			J_2:= \left(
			\int_{3Q}
			\left(
			\int_{2Q} 
			\big| \Delta^k \partial_i \varphi_Q(y)\, k_\alpha(x-y) \big|
			\, dy
			\right)^2
			dx
			\right)^{1/2} \lesssim l(Q)^{-d} \left(
			\int_{2Q}
			\left(
			\int_Q 
			\big|  k_\alpha(x-y) \big|
			\, dy
			\right)^2
			dx
			\right)^{1/2}.
		\end{equation*}
		Using the change of variables
		\begin{align*}
			x' &= \frac{x-c_Q}{l(Q)},\ y' = \frac{y-c}{l(Q)},
		\end{align*}
		we deduce that
		\begin{equation*}
			\left(
			\int_{3Q}
			\left(
			\int_{2Q} 
			\frac{1}{|x-y|^{d-\alpha}} 
			\, dy
			\right)^2
			dx
			\right)^{1/2} = l(Q)^{\alpha-d+d+\frac{d}{2}}\left(
			\int_{2Q_0}
			\left(
			\int_{Q_0} 
			\frac{1}{|x'-y'|^{d-\alpha}}
			\, dy'
			\right)^2
			dx'
			\right)^{1/2}.
		\end{equation*}
		
		Therefore,
		\begin{equation*}
			J_1\cdot J_2 \lesssim l(Q)^{\alpha} \left(
			\int_{2Q_0}
			\left(
			\int_{Q_0} 
			\frac{1}{|x'-y'|^{d-\alpha}}
			\, dy'
			\right)^2
			dx'
			\right)^{1/2}\lesssim_{d,\alpha}\ell(Q)^\alpha.
		\end{equation*}

		Now we proceed with the second integral, the far part. Applying integration by parts, and using the estimate $| \Delta^k \partial_ik_\alpha(x-y)|\lesssim_{d,\alpha} |x-y|^{\alpha-2d}$ for $(x,y)\in \left(\R^d \setminus 3Q\right) \times 2Q$, we get
		\begin{align*}
			&\int_{\mathbb{R}^d \setminus 3Q} |f(x) - f_Q|
			\left( \int_{2Q} \big| \Delta^k \partial_i \varphi(y)\, k_\alpha(x-y) \big|\, dy \right) dx\\
			&\lesssim_{d,\alpha} \int_{\mathbb{R}^d \setminus 3Q} |f(x) - f_Q|
			\left( \int_{2Q}\frac{1}{|x-y|^{2d-\alpha}}\, dy \right) dx.
		\end{align*}
		
		For each $j\geq 1$, define $A_j = 3^{j+1}Q\setminus 3^jQ$ and $Q_j = 3^jQ$. Then $\R^d \setminus 3Q=\bigcup_{j\geq 1}A_j$. If $x\in A_j$ and $y \in 2Q$, then
		
		\begin{equation*}
			|x-y|\approx_d 3^j \ell(Q),
		\end{equation*}
		and therefore,
		
		\begin{equation*}
			\int_{2Q}\frac{1}{|x-y|^{2d-\alpha}}\, dy \lesssim_d 3^{j(\alpha-2d)}\ell(Q)^{\alpha-d}.
		\end{equation*}
		
		Hence,
		\begin{equation}\label{eq9}
			\int_{\mathbb{R}^d \setminus 3Q} |f(x) - f_Q|
			\left( \int_{2Q}\frac{1}{|x-y|^{2d-\alpha}}\, dy \right) dx\lesssim_{d} l(Q)^{\alpha-d}\sum_{j\geq 1}3^{j(\alpha-2d)}\left(\int_{A_j}|f(x)-f_Q|\right).
		\end{equation}
		
		Fix $j\geq 1$,
		\begin{align*}
			\int_{A_j}|f(x)-f_Q|\ dx &= \int_{3^{j+1}Q\setminus 3^jQ}|f(x)-f_Q|\ dx\\ &\leq \left(\int_{3^{j+1}Q\setminus 3^jQ}|f(x)-f_{3^{j+1}Q}|\ dx\right) + |f_{3^{j+1}Q}-f_Q||3^{j+1}Q\setminus 3^jQ|\\
			&=: I_1+I_2.
		\end{align*}
		
		On the one hand,
		\begin{equation*}
			I_1\leq \int_{3^{j+1}Q}|f(x)-f_{3^{j+1}Q}|\ dx\leq |3^{j+1}Q|||f||_{\mathrm{BMO}(\R^d)}\lesssim_d  \ell(Q)^d3^{jd}.
		\end{equation*}
		On the other hand, since $Q_j = 3^j Q$,
		\begin{align*}
			|f_{Q_j}-f_{Q_{j-1}}| &= \left|\frac{1}{|Q_{j-1}|}\int_{Q_{j-1}}(f(x) - f_{Q_j})\ dx\right|\ \leq\frac{1}{|Q_{j-1}|}\int_{Q_{j-1}}|f(x)-f_{Q_j}|\ dx\\
			&\leq \frac{|Q_j|}{|Q_{j-1}|}\frac{1}{|Q_j|}\int_{Q_{j}}|f(x)-f_{Q_j}|\ dx\leq  3^{d}||f||_{\mathrm{BMO}(\R^d)}\leq 3^d.
		\end{align*}
		Iterating this estimate,
		\begin{equation*}
			|f_{Q_j}-f_{Q_{}}|\leq \sum_{k=0}^{j-1}|f_{Q_{k+1}}-f_{Q_k}|\leq j3^d.
		\end{equation*}
		
		Therefore, 
		\begin{equation*}
			I_2 \leq (j+1)3^d|3^{j+1}Q|\lesssim_{d} j3^{jd}\ell(Q)^d.
		\end{equation*}
		
		Summarizing,
		\begin{equation}\label{eq10}
			\int_{A_j}|f(x)-f_Q|\ dx \lesssim_d l(Q)^d \left( 3^{jd}+j3^{jd}\right)\lesssim_d \ell(Q)^d j3^{jd}.
		\end{equation}
		
		Finally, plugging  \ref{eq10} in  \ref{eq9}, one has
		
		\begin{equation*}
			\int_{\mathbb{R}^d \setminus 3Q} |f - f_Q|
			\left( \int_{2Q}\frac{1}{|x-y|^{2d-\alpha}}\, dy \right) dx\lesssim_d \ell(Q)^\alpha \sum_{j=1}^{\infty} j 3^{j(\alpha-d)}\lesssim_{d,\alpha}\ell(Q)^\alpha,
		\end{equation*}
		where the last inequality comes from the fact that $\alpha<d$ and therefore the series $\sum_{j=1}^{\infty} j 3^{j(\alpha-d)}<+\infty$. Combining the local and far estimates, we conclude that $|\lr T,\varphi\rr|\lesssim_{d,\alpha} \ell(Q)^\alpha$ and arguing as in Theorem \ref{riesz_cap_hausdorff} this implies $\gamma_{\alpha,\mathrm{BMO}}(E)\lesssim_{d,\alpha} \mathcal{H}_\infty^\alpha(E)$ .
	\end{proof}
	
	\subsection{The $\text{Lip}(s)$ variant of the $\alpha$-Riesz capacity}
	
	\begin{definition}[\textbf{The $\text{Lip}(s)$ variant of the $\alpha$-Riesz capacity}]
		Let $E\subset \R^d$ be a compact set. We define
		\begin{equation*}
			\gamma_{\alpha,\mathrm{Lip}(s)}(E) 
			:= \sup  
			\bigl| \langle T, 1 \rangle \bigr|,
		\end{equation*}
		where the supremum is taken over all real distributions $T$ supported on $E$ satisfying that for each $i=1,\dots,d$, $T*\frac{x_i}{|x|^{1+\alpha}} \in L^1_{\text{loc}}(\R^d)$ and
		\begin{equation*}
			\sup_{1\leq i\leq d}\left|\left| T*\frac{x_i}{|x|^{1+\alpha}}\right|\right|_{\text{Lip}(s)} \leq 1. 
		\end{equation*}
		Such distributions are called admissible for $\gamma_{\alpha,\mathrm{Lip}(s)}(E)$.
	\end{definition}
	
	We aim to generalize the result of Theorem \ref{haus_analy_lip}. To this end, we require the following lemma, which is inspired by Lemma \ref{lip_s_analytic_lemma}.
	
	\begin{lemma}\label{lemma_riesz_lip}
		Let $0<s<1$, $0<\alpha<d$, and let $\mu$ be a finite measure on $\R^d$ such that $\mu(B(w,r))\leq r^{\alpha+s}$, for every ball $B(w,r)\subset\R^d$. Then, there exists some constant $C>0$, depending only on $\alpha$ and $s$ such that for each $i=1,\dots,d$,
		
		\begin{equation*}
			||\mathcal{R}_i^\alpha \mu||_{\mathrm{Lip}(s)}\leq C.
		\end{equation*}
	\end{lemma}
	
	\begin{proof}
		First recall that 
		\begin{equation*}
			\mathcal{R}_i^\alpha\mu(y) = \int_{\R^d}\frac{y_i-u_i}{|y-u|^{1+\alpha}}\ d\mu(u) \in L^1_{\text{loc}}(\R^d).
		\end{equation*}
		
		Fix $y\neq y' \in \R^d$ such that the integral above converges at both points and set $r=|y-y'|$. Define
		\begin{align*}
			A_0 &= \{u \in \R^d\ |\ |u -y|< 3r\}=B(y,3r),\ \text{and for}\ k\geq 1\\
			A_k &= \{u \in \R^d\ |\ 2^kr \leq |u -y|< 2^{k+1}r\}.
		\end{align*}
		
		Then $\R^d = \bigcup_{k=0}^{\infty}A_k$. Therefore
		\begin{equation*}
			|\mathcal{R}_i^\alpha\mu(y)-\mathcal{R}_i^\alpha\mu(y')| \leq \sum_{k=0}^{\infty}\int_{A_k}\left|\frac{y_i-u_i}{|y-u|^{1+\alpha}}-\frac{y_i'-u_i}{|y'-u|^{1+\alpha}}\right|\ d\mu(u).
		\end{equation*}
		
		For $k=0$,
		\begin{equation*}
			\int_{B(y,3r)}\left|\frac{y_i-u_i}{|y-u|^{1+\alpha}}-\frac{y_i'-u_i}{|y'-u|^{1+\alpha}}\right|\ d\mu(u) \leq  \int_{B(y,3r)}\left|\frac{y_i-u_i}{|y-u|^{1+\alpha}}\right|\ d\mu(u)+\int_{B(y,3r)}\left|\frac{y_i'-u_i}{|y'-u|^{1+\alpha}}\right|\ d\mu(u).
		\end{equation*}
		
		For the first term,
		\begin{align*}
			\int_{B(y,3r)} \frac{|y_i - u_i|}{|y - u|^{1+\alpha}}\, d\mu(u)
			&\le \int_{B(y,3r)} \frac{1}{|y - u|^{\alpha}}\, d\mu(u) \\
			&= \int_{0}^{\infty} \mu\!\left( B(y,3r) \cap B\!\left(y, t^{-1/\alpha}\right) \right)\, dt \\
			&= \int_{0}^{(3r)^{-\alpha}} \mu\bigl(B(y,3r)\bigr)\, dt
			+ \int_{(3r)^{-\alpha}}^{\infty} \mu\!\left( B\!\left(y, t^{-1/\alpha}\right) \right)\, dt \\
			&\le (3r)^{\alpha+s} (3r)^{-\alpha}
			+ \int_{(3r)^{-\alpha}}^{\infty} t^{-(\alpha+s)/s}\, dt \\
			&\lesssim_\alpha r^{\,s},
		\end{align*}
		using the $\alpha$-growth and finiteness of $\mu$.
		
		For the second term, we argue in a similar way, that is,
		\begin{equation*}
			\int_{B(y,3r)}\frac{|y_i'-u_i|}{|y'-u|^{1+\alpha}}\ d\mu(u) \leq \int_{B(y',4r)}\frac{1}{|y'-u|^\alpha}\ d\mu(u) \lesssim_\alpha r^s.
		\end{equation*}
		
		For $k\geq 1$, first notice that using the computations of Lemma  \ref{bmo_riesz_bound}, we have that
		\begin{equation*}
			\left|\frac{y_i-u_i}{|y-u|^{1+\alpha}}-\frac{y_i'-u_i}{|y'-u|^{1+\alpha}}\right| \leq \frac{2+\alpha}{|z_c-u|^{1+\alpha}},\ z_c = (1-c)y+cy',\ c \in [0,1].
		\end{equation*}
		
		Now,
		\begin{equation*}
			|z_c-u|\geq |u-y|-|z_c-y|\geq |u-y|-r
		\end{equation*}
		and $|u-y|\geq 2^kr$, since $u \in A_k$. Hence, $|u-y|-r\geq |u-y|/2$ which means that $|z_c-u|\geq |u-y|/2$. Therefore,
		
		\begin{equation*}
			\left|\frac{y_i-u_i}{|y-u|^{1+\alpha}}-\frac{y_i'-u_i}{|y'-u|^{1+\alpha}}\right| \leq \frac{2+\alpha}{\left(\frac{|u-y|}{2}\right)^{1+\alpha}}r \lesssim_\alpha \frac{r}{|u-y|^\alpha}\lesssim_\alpha \frac{r}{(2^kr)^{1+\alpha}}.
		\end{equation*}
		
		Finally,
		\begin{align*}
			\sum_{k=1}^{\infty}\int_{A_k}\left|\frac{y_i-u_i}{|y-u|^{1+\alpha}}-\frac{y_i'-u_i}{|y'-u|^{1+\alpha}}\right|\ d\mu(u) &\leq \sum_{k=1}^{\infty}\mu\left(B(y,2^{k+1}r)\right)\frac{r}{(2^kr)^{1+\alpha}}\\
			&\leq \sum_{k=1}^{\infty}(2^{k+1}r)^{\alpha+s}\frac{r}{(2^kr)^{1+\alpha}}\lesssim_{\alpha,s} \sum_{k=1}^{\infty}r^s 2^{k(\alpha+s-1-\alpha)}\\
			&= r^s\sum_{k=1}^{\infty}2^{k(s-1)}<\infty,
		\end{align*}
		since $0<s<1$. This completes the proof.
	\end{proof}
	
	The following theorem characterizes the capacity $\gamma_{\alpha,\mathrm{Lip}(s)}$ in terms of the $(\alpha+s)$-dimensional Hausdorff content, showing that both quantities are comparable.
	
	\begin{theorem}
		Let $E\subset \R^d$ be a compact set, $0<\alpha<d$ and $0<s<1$ be such that $\alpha+s<d$. Then there exist constants $C_1>0$, depending only on $\alpha$ and $s$, and $C_2>0$, depending only on $d$, $\alpha$ and $s$, such that
		\begin{equation*}
			C_1\mathcal{H}^{\alpha+s}_\infty(E) \leq   \gamma_{\alpha,\mathrm{Lip}(s)}(E) \leq  C_2\mathcal{H}^{\alpha+s}_\infty(E).
		\end{equation*}
	\end{theorem}
	
	\begin{proof}
		The lower bounds follows from Frostman's lemma \ref{frostman}, which provides a measure $\mu$ of growth $\alpha$, together with Lemma \ref{lip_s_analytic_lemma}, which ensures that $\mathcal{R}^\alpha_i \mu \in \text{Lip}(s)$. This shows that $\mu$, after normalization, is admissible for $\gamma_{\alpha,\text{Lip}(s)}(E)$ , yielding the desired estimate.
		
		For the upper bound assume that $d=2k+1$ since the even dimensional case is analogous. It is enough to prove that for every distribution $T$ admissible for $\gamma_{\alpha,\mathrm{Lip}(s)}(E)$,
		\begin{equation}\label{eq4_3}
			|\lr T,\varphi\rr| \lesssim_{d,\alpha,s}\ell(Q)^{\alpha+s},
		\end{equation}
		where $Q\subset \R^d$ is a cube and $\varphi \in C^\infty_c(\R^d)$ satisfies the properties of Lemma \ref{harvey_polk_func}, namely, $\supp(\varphi)\subset \frac{3}{2}Q$ and $|\partial^\beta \varphi(x)|\leq C_\beta \ell(Q)^{-|\beta|}$ for any multi-index $\beta \in \mathbb{N}^d$ and $x \in \R^d$. It is important that the estimate \ref{eq4_3} is independent of both $Q$ and $\varphi$.
		
		Let $(\varphi_i)_{i=1}^d$ be the functions associated with $\varphi$ by the reproducing formula \ref{formula_reprod_riesz}. Then,
		\begin{align*}
			|\lr T,\varphi\rr| = \left|\lr T,\sum_{i=1}^d \varphi_i*\frac{x_i}{|x|^{1+\alpha}}\rr\right|\leq \sum_{i=1}^{d} \left|\int_{\R^d}(\mathcal{R}_i^\alpha T)(x)\varphi_i(x)\ dx\right|.
		\end{align*}
		
		Fix $1\leq i\leq d$ and write $f = \mathcal{R}_i^\alpha T$ and $k_\alpha(x) = |x|^{\alpha-d}$. Choose $z \in Q$. Arguing as in the proof of theorem \ref{bmo_riesz_bound}, we obtain
		\begin{align*}
			\left|\int_{\R^d}f(x)\varphi_i(x)\ dx\right|&\leq \int_{\R^d}|f(x)-f(z)||\varphi_i(x)|\ dx\\
			&=\int_{3Q}
			|f(x)-f(z)|
			\left|
			\int_{2Q} \Delta^k \partial_i \varphi(y)\, k_\alpha(x-y)\, dy
			\right|
			dx \nonumber \\[0.3em]
			& +
			\int_{\mathbb{R}^d \setminus 3Q}
			|f(x)-f(z)|
			\left|
			\int_{2Q} \Delta^k \partial_i \varphi(y)\, k_\alpha(x-y)\, dy
			\right|
			dx\\
			&:=I_1+I_2.
		\end{align*}

		For the first integral, since $f\in \text{Lip}(s)$ and $T$ is admissible, we have 
		\begin{align*}
			I_1 \leq \int_{3Q}|x-z|^s\int_{2Q}|\Delta^k \partial_i \varphi(y)k_\alpha(x-y)|\ dy\ dx.
		\end{align*}
		Since $x\in 3Q$ and $z\in Q$, we have
		\begin{equation*}
			|x-z|  \lesssim_d \ell(Q),
		\end{equation*}
		and therefore arguing as in \ref{eq6}, we can conclude that
		\begin{align*}
			I_1 \lesssim_{d,\alpha,s} \ell(Q)^{s+\alpha}.
		\end{align*}
		
		For the second integral, using the same integration-by-parts computations as in Theorem \ref{riesz_cap_hausdorff}, we obtain
		\begin{align}\label{eq11_int_2}
			I_2 
			\lesssim_{d,\alpha} {} &
			\int_{\mathbb{R}^d \setminus 3Q}
			|f(x)-f(z)|
			\left(\int_{2Q}
			\frac{1}{|x-y|^{2d-\alpha}}
			\, dy\right)\, dx.
		\end{align}
		
		Now, for each $j\geq 1$, define $A_j = 3^{j+1}Q\setminus 3^j Q$. Then $\R^d\setminus 3Q = \bigcup_{j\geq 1}A_j$. If $x \in A_j$ and $y \in 2Q$, then
		\begin{equation*}
			|x-y|\geq \frac{\ell(3^jQ)}{2}-\frac{\ell(2Q)}{2}\gtrsim_d3^j\ell(Q).
		\end{equation*}
		
		Hence, plugging this in  \ref{eq11_int_2}
		\begin{equation}\label{eq11_int_2_fin}
			I_2 \lesssim_d \sum_{j=1}^\infty \ell(Q)^{\alpha-d}3^{(\alpha-2d)j}\left(\int_{A_j}|x-z|^s\ dx\right).
		\end{equation}
		
		On the other hand, if $x\in A_j$ and $z\in Q$,
		\begin{equation*}
			|x-z|\lesssim_d3^j \ell(Q).
		\end{equation*}
		Thus,
		\begin{equation}\label{eq12}
			\int_{A_j}|x-z|^s\ dx \lesssim 3^{js}\ell(Q)^s|A_j|\lesssim_d 3^{j(s+d)}\ell(Q)^{s+d}.
		\end{equation}
		
		Finally plugging  \ref{eq12} in  \ref{eq11_int_2_fin} we obtain
		\begin{equation*}
			I_2\lesssim_{d}\ell(Q)^{\alpha+s}\sum_{j=1}^\infty 3^{j(\alpha-2d+s+d)}\lesssim_{d,\alpha,s}\ell(Q)^{\alpha+s},
		\end{equation*}
		since the condition of $\alpha+s<d$ ensures the convergence of the above series. This completes the proof.
		
	\end{proof}
	
	\section{The case $0<\alpha<1$}
	The preceding sections have developed the general theory of the $\alpha$-Riesz transform 
	and its associated capacity $\gamma_\alpha$ for the full range $0 < \alpha < d$. In this 
	final section we focus on the specific case $0 < \alpha < 1$, which admits a particularly 
	complete treatment using the curvature developed in Section~3 as a key technical tool. The main result is the following removability theorem: every compact 
	set $E \subset \mathbb{R}^d$ satisfying $\mathcal{H}^\alpha(E) < \infty$ has vanishing 
	capacity $\gamma_\alpha(E) = 0$.
	\subsection{Technical Lemmas and Regularization of the $\alpha$-Riesz Transform}
	
	The main theorem of this section reads as follows
	
	\begin{theorem}(Prat \cite{Prat_2004_imrn}, p.960)\label{null_capacity_0_1}
		Let $0<\alpha<1$ and let $E\subset \R^d$ be a compact set with $\mathcal{H}^\alpha(E)<\infty$. Then $\gamma_\alpha(E)=0$.
	\end{theorem}
	
	To prove this result, we require some preliminary technical results, which we will use in combination with the $Tb$ theorem for the $\alpha$-Riesz transform \ref{tb_riesz}.

	\begin{lemma}(Prat \cite{Prat_2004_imrn}, p.956)\label{lema_tecnic_generador_boles}
		Let $0<\alpha<d$ and let $\mu$ be a measure on $\R^d$ such that $\mu(B(x,r))\leq C_0 r^\alpha$ for every ball $B(x,r)\subset \R^d$, and for some absolute constant $C_0\geq 0$. Suppose that there exists a ball $B_0=B(x,r)\subset \R^d$ satisfying $\mu(B_0)\geq \varepsilon r^\alpha$ for some $\varepsilon>0$. Then there exist constants $a,b\geq 1$, depending only on $C_0$ and $\varepsilon$, and two balls $B_1=B(x_1,r/a)$ and $B_2=B(x_2,r/a)$, with $x_1,x_2 \in \supp(\mu) \cap B_0$, such that:
		\begin{enumerate}
			\item [(1)] $|x_1-x_2|\geq 6r/a$.
			\item [(2)] $\mu\left(B_0\cap B_i\right)\geq r^\alpha/b$ for $i=1,2$.
		\end{enumerate}
	\end{lemma}
	
	\begin{proof}
		We may assume without loss of generality that $B_0=B(0,1)$. Let $a,b\geq 1$ be constants to be chosen later. We proceed by contradiction. Suppose that, given any two balls of radius $a^{-1}$ centred at points $x_1,x_2 \in \supp(\mu)\cap B_0$, at least one of the following occurs: 
		\begin{enumerate}
			\item [(1')] $|x_1-x_2|<6/a$
			\item [(2')] For some $i=1,2$, $\mu\left(B_0\cap B_i\right)\leq 1/b$.
		\end{enumerate}
		Since
		\begin{equation*}
			\supp(\mu)\cap B_0 \subset \bigcup_{x\in \supp(\mu)\cap B_0} B\left(x,a^{-1}\right),
		\end{equation*}
		applying Besicovitch's theorem, we may find $N=N(d)$ families $\mathcal{B}_i$ of disjoint balls such that
		\begin{equation*}
			\supp(\mu)\cap B_0 \subset \bigcup_{i=1}^N \bigcup_{B\in \mathcal{B}_i} B.
		\end{equation*}
		Note that, for fixed $i=1,\dots,N$ and any $B\in \mathcal{B}_i$, the centre of $B$ lies in $B_0$ and $r(B_0)\geq r(B)$ since $a\geq 1$. Hence $B\subset 2B_0$. Therefore,
		\begin{equation*}
			\alpha 2^d= |2B_0|\geq \left|\bigcup_{B\in \mathcal{B}_i}B\right| = \sum_{B\in \mathcal{B}_i}|B|= |\mathcal{B}_i|\alpha_d (a^{-1})^d,
		\end{equation*}
		hence, it is clear that each family contains at most $(2a)^d$ balls. Moreover,
		\begin{equation*}
			\varepsilon\leq \mu(B_0) \leq \mu\left(\bigcup_{i=1}^N \bigcup_{B\in \mathcal{B}_i}B\right)\leq \sum_{i=1}^N \sum_{B \in \mathcal{B}_i}\mu\left(B\cap B_0\right).
		\end{equation*}
		This means that there exists $i\in \{1,\dots,N\}$ such that
		\begin{equation}\label{lema_4_2_eq_1}
			\sum_{B\in \mathcal{B}_i}\mu\left(B\cap B_0\right)\geq \frac{\varepsilon}{N}.
		\end{equation}
		
		Consider the set,
		\begin{equation*}
			\mathcal{M} = \bigg\{B\in \mathcal{B}_i\ |\ \mu\left(B\cap B_0\right)>\frac{1}{b}\bigg\}.
		\end{equation*}
		Since the balls of $\mathcal{M}$ do not satisfy $(2')$, they must satisfy satisfy $(1')$. Hence, for any $B_i,B_j \in \mathcal{M}$, with centres $x_i,x_j$, we have that $|x_i-x_j|\leq 6/a$. It follows that all the balls in $\mathcal{M}$ are contained in a ball of radius $8/a$. In particular, using the growth condition of $\mu$,
		\begin{equation}\label{lema_4_2_eq_2}
			\sum_{B\in \mathcal{M}} \mu\left(B\cap B_0\right) \leq \sum_{B\in \mathcal{M}} \mu(B) = \mu\left(\bigcup_{B\in \mathcal{M}}B\right)\leq C_0\left(\frac{8}{a}\right)^\alpha.
		\end{equation}
		On the other hand, by the bound on the size of each family,
		\begin{equation}\label{lema_4_2_eq_3}
			\sum_{B\in\mathcal{B}_i \setminus \mathcal{M}} \mu\left(B\cap B_0\right) \leq \frac{(2a)^\alpha}{b}.
		\end{equation}
		Hence, by  \ref{lema_4_2_eq_1}, \ref{lema_4_2_eq_2} and  \ref{lema_4_2_eq_3}, 
		\begin{equation}\label{lema_4_2_eq_4}
			\varepsilon \leq N \sum_{B\in \mathcal{B}_i}\mu\left(B\cap B_0\right) \leq N\left(\frac{(2a)^d}{b}+C_0\left(\frac{8}{a}\right)^\alpha\right).
		\end{equation}
		It is clear that, by taking $a,b\geq 1$ sufficiently large, depending only on $C_0$ and $\varepsilon$, inequality \ref{lema_4_2_eq_4} is contradicted, completing the proof.
	\end{proof}
	
	\begin{theorem}(Prat \cite{Prat_2004_imrn}, p.957)\label{curvatura_explota}
		Let $0<\alpha<1$ and $\mu$ be a non-trivial Radon measure on $\R^d$ with $0<\Theta^{*,\alpha}(\mu,x)<\infty$ for $\mu$-a.e. $x\in \R^d$. Then,
		\begin{equation*}
			\iiint_{(\R^d)^3} p_\alpha(x_1,x_2,x_3)\ d\mu(x_1)\ d\mu(x_2)\ d\mu(x_3) = +\infty.
		\end{equation*}
	\end{theorem}
	
	\begin{proof}
		Since $\Theta^{*,\alpha}(\mu,x)<\infty$ for $\mu$-a.e. $x\in \R^d$, there exists a compact set $K_1\subset \R^d$ with $\mu(K_1)>0$ and $c_1>0$ such that $\mu\left(B(x,r)\cap K_1\right)\leq c_1r^\alpha$, for every ball $B(x,r)\subset \R^d$. Indeed, for each $N\geq 1$, consider
		\begin{equation*}
			E_N:= \bigg\{x\in \R^d\ \bigg|\ \sup_{0<r<1}\frac{\mu(B(x,r))}{(2r)^\alpha}\leq N\bigg\}.
		\end{equation*}
		For $\mu$-a.e. $x\in \R^d$, by the definition of $\Theta^{*,\alpha}(\mu,x)$, there exists $s_0=s_0(x)>0$ such that
		\begin{equation*}
			\sup_{0<r<s_0}\frac{\mu(B(x,r))}{(2r)^\alpha}<\infty.
		\end{equation*}
		Hence,
		\begin{equation*}
			\sup_{0<r<1}\frac{\mu(B(x,r))}{(2r)^\alpha}<\infty.
		\end{equation*}
		This means that
		\begin{equation*}
			\mu\left(\bigcup_{N\geq 1}E_N\right) = \mu(\R^d)>0.
		\end{equation*}
		Thus, there exists $N\geq 1$ with $\mu(E_N)>0$. For $x\in E_N$ and $0<r<1$, $\mu(B(x,r))\leq (2^\alpha N)r^\alpha$.
		By inner regularity, there exists a compact set $K_1\subset E_N$ with $\mu(K_1)>0$. Let $x\in \R^d$ and $r>0$. 
		
		Suppose first that $r<1/2$ and $K_1\cap B(x,r)\neq \emptyset$. Let $y \in K_1\cap B(x,r)$. Then $K_1\cap B(x,r)\subset B(y,2r)$, and therefore
		\begin{equation*}
			\mu\left(K_1\cap B(x,r)\right)\leq \mu(B(y,2r))\leq (N2^{2\alpha})r^\alpha.
		\end{equation*}
		If $r\geq 1/2$, then
		\begin{equation*}
			\mu(K_1\cap B(x,r))\leq \mu(K_1)\leq (\mu(K_1)2^\alpha)r^\alpha.
		\end{equation*}
		Taking the maximum of the preceding constants, the claim follows.
		
		Note that $\Theta^{*,\alpha}(\mu,x)= \Theta^{*,\alpha}(\mu\lfloor K_1,x)$ for $\mu$-a.e. $x\in K_1$. Indeed,
		\begin{align*}
			\Theta^{*,\alpha}(\mu\lfloor K_1,x) &= \limsup_{r\to 0} \frac{\mu\lfloor K_1(B(x,r))}{(2r)^\alpha}\\
			&= \left(\limsup_{r\to 0} \frac{\mu\lfloor K_1(B(x,r))}{(2r)^\alpha}\right) \left(\limsup_{r\to 0} \frac{\mu\lfloor K_1 (B(x,r))}{\mu(B(x,r)}\right)\\
			&= \Theta^{*,\alpha}(\mu,x)  \limsup_{r\to 0} \frac{\mu\lfloor K_1 (B(x,r))}{\mu(B(x,r)}
		\end{align*}
		and by the Lebesgue differentiation theorem,
		\begin{equation*}
			\limsup_{r\to 0} \frac{\mu\lfloor K_1 (B(x,r))}{\mu(B(x,r))} = 1,
		\end{equation*}
		for $\mu$-a.e. $x \in K_1$. 
		
		Using these two claims, we may replace $\mu$ by $\mu\lfloor K_1$ and therefore assume that $\mu(B(x,r))\leq c_1 r^\alpha$ for every ball $B(x,r)\subset \R^d$. Now, since $\Theta^{*,\alpha}(\mu,x)>0$ for $\mu$-a.e. $x\in \R^d$, arguing as before, there exists a compact set $K_2\subset \R^d$ with $\mu(K_2)>0$ and a constant $c_2>0$ such that, for each $x\in K_2$, there exists a sequence $(r_i(x))_{i\geq 1}$ of radii with $r_i(x)\to 0$ and $\mu(B(x,r_i(x)))\geq c_2 r_i(x)^\alpha$. We may also ensure that $\sup_{x\in K_2}r_i(x) \to 0$ as $i \to +\infty$. 
		
		For each $i\geq 1$, by compactness,
		\begin{equation*}
			K_2 \subset \bigcup_{l=1}^{n_i}B(x_l,r_i(x_l)).
		\end{equation*}
		By the $5$-covering lemma, we can find a subfamily such that
		\begin{equation*}
			K_2 \subset \bigcup_{j=1}^{m_i}5B_j^i,
		\end{equation*}
		where $B_j^i=B(a_j,r_i(a_j))$ are pairwise disjoint. We have
		\begin{equation*}
			\mu(K_2)\leq \sum_{j=1}^{m_i}\mu(5B_j^i)\leq c_15^\alpha \sum_{j=1}^{m_i} r_i(a_j)^\alpha. 
		\end{equation*} 
		In particular,
		\begin{equation}\label{thm_4.3_eq_1}
			\sum_{j=1}^{m_i}r_i^\alpha(a_j)\geq \frac{\mu(K_2)}{5^\alpha c_1}>0.
		\end{equation}
		
		Fix $i=1$, and consider the pairwise disjoint balls $B_j^1$ for $1\leq j\leq m_1$. For each $j\geq 1$, we construct three balls $B_1,B_2,B_3$ as follow. These balls have the following properties: they are centred at $\supp(\mu)\cap B_j^1$, their mutual distances and radii are comparable to $r_1(a_j)$ and the mass of $\mu(B_j^1\cap B_l)$, for $l\in \{1,2,3\}$, is comparable to $r_1(a_j)^\alpha$. The comparability constants depend only on $c_1,c_2,\alpha$ and are the same for each $1\leq j\leq m_1$.
		
		We now describe the construction of these balls, using Lemma \ref{lema_tecnic_generador_boles} twice.
		
		Since $\mu(B_j^1)\geq c_2 r_1(a_j)^\alpha$, by Lemma \ref{lema_tecnic_generador_boles} there exist $a,b\geq 1$ depending only on $c_1$ and $c_2$, and two balls $\widetilde{B}_1=B(x_1,r_1(a_j)/a)$, $\widetilde{B}_2=B(x_2,r_1(a_j)/a)$, with $x_1,x_2 \in \supp(\mu)\cap B_j^1$, satisfying 
		\begin{equation*}
			|x_1-x_2|\geq \frac{6r_1(a_j)}{a}\quad \text{and}\quad \mu\left(B_j^1\cap \widetilde{B}_l\right)\geq \frac{r_1(a_j)^\alpha}{b},\ l=1,2.
		\end{equation*}
		Note that the radii of $\widetilde{B}_1$ and $\widetilde{B}_2$ are comparable to $r_1(a_j)$; moreover,
		\begin{align*}
			\frac{6r_1(a_j)}{a}&\geq d(\widetilde{B}_1,\widetilde{B}_2)\geq  \frac{4r_1(a_j)}{a},\ \text{and}\\
			c_1r(a_j)^\alpha &\geq \mu\left(B_j^1\cap \widetilde{B}_l\right)\geq \frac{r_1(a_j)^\alpha}{b}.
		\end{align*}
		
		We apply Lemma \ref{lema_tecnic_generador_boles} again to $\widetilde{B}_1$ with the measure $\mu\lfloor B_j^1$, noting that
		\begin{equation*}
			c_1 \left(\frac{r_1(a_j)}{a}\right)^\alpha\geq \mu\lfloor B_{j}^1(\widetilde{B}_1)\geq \left(\frac{r_1(a_j)}{a}\right)^\alpha\frac{a^\alpha}{b}.
		\end{equation*}
		
		Therefore, there exist $a',b'\geq 1$, depending only on $c_1$ and $c_2$, and two balls $B_1=B(x_1',r_1(a_j)/(aa')),B_2=B(x_2',r_1(a_j)/(aa'))$, where $x_1',x_2'\in \supp(\mu)\cap \widetilde{B}_1\cap B_j^1$, such that
		\begin{equation*}
			|x_1'-x_2'|\geq \frac{6r_1(a_j)}{aa'}\quad \text{and}\quad \mu\lfloor B_{j}^1\left(B_l\cap \widetilde{B}_1 \right)\geq \left(\frac{r_1(a_j)}{a}\right)^\alpha\frac{1}{b},\quad l=1,2.
		\end{equation*}
		We set the balls $B_1,B_2,B_3:=\widetilde{B}_2$. By construction, these balls satisfy the desired properties.
		
		For $j\in \{1,\dots,m_1\}$, define
		\begin{equation*}
			S_{j,1}=\left(B_j^1\cap B_1\right)\times \left(B_j^1\cap B_2\right)\times \left(B_j^1\cap B_3\right).
		\end{equation*}
		
		Applying Lemma \ref{lema_triangle_curv_riesz} and using the estimates on the balls, we obtain
		\begin{equation}\label{thm_4.3_eq_2}
			\begin{aligned}
				\iiint_{(B_j^1)^3}p_\alpha(x_1,x_2,x_3)\ d\mu(x_1)\ d\mu(x_2)\ d\mu(x_3) &\geq   \iiint_{S_j^1}p_\alpha(x_1,x_2,x_3)\ d\mu(x_1)\ d\mu(x_2)\ d\mu(x_3)\\
				&\gtrsim_{c_1,c_2,\alpha} \iiint_{S_j^1} \frac{1}{|x_1-x_3|^{2\alpha}}\ d\mu(x_1)\ d\mu(x_2)\ d\mu(x_3)\\
				&\gtrsim_{c_1,c_2,\alpha} r_1(a_j)^\alpha.
			\end{aligned}
		\end{equation}
		Set,
		\begin{equation*}
			A_1 = \bigcup_{j=1}^{m_1}S_{j,1} \subset \bigcup_{j=1}^{m_1} \left(B_j^1 \times B_j^1 \times B_j^1 \right),
		\end{equation*}
		and let
		\begin{equation*}
			d_j = \min \bigg\{d\left(B_j^1\cap B^k, B_j^1\cap B^l\right)\ \bigg|\ k,l\in \{1,2,3\},\ k\neq l\bigg\},\quad
			t_1= \min_{1\leq j\leq m_1}d_j.
		\end{equation*}
		
		For $(x_1,x_2,x_3)\in A_1$, we have $|x_i-x_j|\geq t_1$ for $i,j \in \{1,2,3\}$, $i\neq j$. Moreover, using  \ref{thm_4.3_eq_1} and  \ref{thm_4.3_eq_2},
		\begin{equation}\label{thm_4.3_eq_4}
			\begin{aligned}
				\iiint_{A_1}&p_\alpha(x_1,x_2,x_3)\ d\mu(x_1)\ d\mu(x_2)\ d\mu(x_3)\\
				&= \sum_{j=1}^{m_1}\iiint_{S_{j,1}} p_\alpha(x_1,x_2,x_3)\ d\mu(x_1)\ d\mu(x_2)\ d\mu(x_3)\\
				&\gtrsim_{c_1,c_2,\alpha} \sum_{j=1}^{m_1}r_1(a_j)^\alpha \geq C.
			\end{aligned}
		\end{equation}
		Let $q\geq 1$ be such that
		\begin{equation}\label{thm_4.3_eq_3}
			\sup_{x \in K_2}r_q(x)\leq \frac{t_1}{4}.
		\end{equation}
		
		Consider the balls of the $q$-th generation, namely $B_j^q$, for $1\leq j\leq m_q$. We repeat the same argument as before, replacing $B_j^1$ by $B_j^q$. This yields three balls $B_1,B_2,B_3$ centred at $\supp(\mu)\cap B_j^q$, whose mutual distances and radii are comparable to $r_q(a_j)$, and for which $\mu(B_j^q\cap B_l)$, for $l\in \{1,2,3\}$, is comparable to $r_q(a_j)^\alpha$. The comparability constants are the same as before.
		
		Set,
		\begin{align*}
			S_{j,2}&=\left(B_j^q\cap B_1\right)\times \left(B_j^q\cap B_2\right)\times \left(B_j^q\cap B_3\right),\\
			A_2 &= \bigcup_{j=1}^{m_q}S_{j,2} \subset \bigcup_{j=1}^{m_q} \left(B_j^q \times B_j^q \times B_j^q \right).  
		\end{align*}
		As in \ref{thm_4.3_eq_4}, we obtain
		\begin{equation*}
			\iiint_{A_2}p_\alpha(x_1,x_2,x_3)\ d\mu(x_1)\ d\mu(x_2)\ d\mu(x_3)\geq C.
		\end{equation*}
		
		Note that $A_1\cap A_2= \emptyset$. Indeed, if $(x_1,x_2,x_3)\in A_1\cap A_2$, then, on the one hand $|x_1-x_2|\geq t_1$ (since the triple belongs to $A_1$), while on the other hand $|x_1-x_2|\leq 2r_q(a_j)\leq t_1/2$ by \ref{thm_4.3_eq_3}, a contradiction.
		
		This process can clearly be iterated. Namely, we obtain a collection of pairwise disjoint sets $(A_n)_{n\geq 1}$ such that
		\begin{equation*}
			\iiint_{A_n}p_\alpha(x_1,x_2,x_3)\ d\mu(x_1)\ d\mu(x_2)\ d\mu(x_3)\geq C.
		\end{equation*}
		Hence,
		\begin{align*}
			\iiint_{(\R^d)^3}p_\alpha(x_1,x_2,x_3)\ d\mu(x_1)\ d\mu(x_2)\ d\mu(x_3)&\geq  \sum_{n=1}^\infty \iiint_{A_n}p_\alpha(x_1,x_2,x_3)\ d\mu(x_1)\ d\mu(x_2)\ d\mu(x_3)\\
			&\geq \sum_{n=1}^\infty C = +\infty,
		\end{align*}
		as desired.
	\end{proof}
	
	\begin{lemma}\label{regularitzacio_riesz}
		Let $\nu$ be a finite signed Radon measure on $\R^d$ with compact support and let $0<\alpha<d$. Suppose that $||\mathcal{R}^\alpha \nu||_{L^\infty(\R^d)}\leq 1$ and 
		\begin{equation*}
			\limsup_{r\to 0} \frac{|\nu|(B(x,r))}{r^\alpha}<\infty,\quad  \nu\text{-a.e.}\ x\in \R^d.
		\end{equation*}
		Then $\mathcal{R}^\alpha_* \nu(x) <+\infty$ for $\nu$-a.e. $x\in \R^d$.
		
	\end{lemma}
	
	\begin{proof}
		Fix $i=1,\dots,d$ and $\varepsilon>0$. We wish to regularize the $i$-th $\alpha$-Riesz kernel. To this end, consider
		\begin{equation*}
			\widetilde{K}_\varepsilon(x) := \left(\frac{x_i}{|x|^{1+\alpha}} * \frac{\chi_{B(0,\varepsilon)}}{|B(0,\varepsilon)|}\right)(x).
		\end{equation*}
		Note that $\widetilde{K}_\varepsilon\in L^\infty(\R^d)$. We define the operator associated to this kernel,
		\begin{equation*}
			\widetilde{\mathcal{R}}_{i,\varepsilon}^\alpha \nu(x):= \int_{\R^d } \widetilde{K}_\varepsilon(y-x)\ d\nu(y).
		\end{equation*}
		Viewing $\nu$ as a compactly supported distribution, we have
		\begin{equation*}
			\widetilde{\mathcal{R}}_{i,\varepsilon}^\alpha \nu =  
			\left(\frac{x_i}{|x|^{1+\alpha}} * \frac{\chi_{B(0,\varepsilon)}}{|B(0,\varepsilon)|}\right) * \nu
		\end{equation*}
		in $L^1_{\text{loc}}(\R^d)$. Moreover, as a distributions,
		\begin{align*}
			\left|\left| \left(\frac{x_i}{|x|^{1+\alpha}} * \frac{\chi_{B(0,\varepsilon)}}{|B(0,\varepsilon)|}\right) * \nu\right|\right|_{L^\infty(\R^d)}& =  \left|\left| \left(\frac{x_i}{|x|^{1+\alpha}} * \nu\right) * \frac{\chi_{B(0,\varepsilon)}}{|B(0,\varepsilon)|}\right|\right|_{L^\infty(\R^d)}\\
			&= \left|\left| \mathcal{R}_i^\alpha \nu * \frac{\chi_{B(0,\varepsilon)}}{|B(0,\varepsilon)|}\right|\right|_{L^\infty(\R^d)}\leq 1,
		\end{align*}
		where in the last inequality we used $||\mathcal{R}^\alpha \nu||_{L^\infty(\R^d)}\leq 1$. From this we deduce that $ || \widetilde{\mathcal{R}}_{i,\varepsilon}^\alpha \nu||_{L^\infty(\R^d)}\leq 1$. 
		
		On the other hand, we will prove that for each $x\in \R^d$,
		\begin{equation}\label{lemma_4.4_eq_1}
			|\mathcal{R}^\alpha_{i,2\varepsilon}\nu (x)- \widetilde{\mathcal{R}}_{i,\varepsilon}^\alpha \nu(x)|\lesssim_{d,\alpha} M_{R,\alpha}|\nu|(x).
		\end{equation}
		Assuming \ref{lemma_4.4_eq_1} for the moment, it follows form the hypothesis that $M_{R,\alpha}|\nu|(x)<\infty$ for $\mu$-a.e. $x\in \R^d$. Therefore, 
		\begin{equation*}
			\mathcal{R}^\alpha_{i,*}\nu(x)=\sup_{\varepsilon>0}|\mathcal{R}^\alpha_{i,2\varepsilon}\nu(x)|\leq |\widetilde{\mathcal{R}}_{i,\varepsilon}^\alpha \nu (x)|+ |\mathcal{R}^\alpha_{i,2\varepsilon}\nu (x)- \widetilde{\mathcal{R}}_{i,\varepsilon}^\alpha \nu(x)|\lesssim_{d,\alpha} 1+M_{R,\alpha}|\nu|(x) <\infty,
		\end{equation*}
		for $\mu$-a.e. $x\in \R^d$, and the conclusion follows immediately.
		
		We now prove  \ref{lemma_4.4_eq_1}. Define $K(x) = \frac{x_i}{|x|^{1+\alpha}}$. We have
		\begin{align*}
			|\mathcal{R}^\alpha_{i,2\varepsilon}\nu (x)- \widetilde{\mathcal{R}}_{i,\varepsilon}^\alpha \nu(x)| &= \left|\int_{|x-y|>2\varepsilon}K(y-x)\ d\nu(y)\  - \int_{\R^d}\widetilde{K}_\varepsilon(y-x)\ d\nu(y)\right|\\
			&\leq  \int_{|x-y|>2\varepsilon}|\widetilde{K}_\varepsilon(y-x)-K(y-x)|\ d|\nu|(y)\  - \int_{|x-y|\leq 2\varepsilon}|\widetilde{K}_\varepsilon(y-x)|\ d|\nu|(y)\\
			&=:I_1+I_2.
		\end{align*}
		
		We begin with $I_2$. For $z\in \R^d$,
		\begin{equation*}
			|\widetilde{K}_\varepsilon(z)|\leq \int_{\R^d}\frac{|u_i|}{|u|^{1+\alpha}}\cdot \frac{\chi_{B(0,\varepsilon)}(z-u)}{|B(z,\varepsilon)|}\ du 
			\leq \frac{1}{|B(0,\varepsilon)|} \int_{B(z,\varepsilon)} \frac{1}{|u|^\alpha}\ du\lesssim_{d,\alpha} \frac{1}{\varepsilon^\alpha}.
		\end{equation*}
		Hence,
		\begin{equation*}
			I_2 \lesssim_{d,\alpha}\frac{|\nu|(B(x,2\varepsilon))}{\varepsilon^\alpha}\lesssim_{\alpha}M_{R,\alpha}|\nu|(x).
		\end{equation*}
		
		We now turn to $I_1$. For $|z|>2\varepsilon$,
		\begin{align*}
			|\widetilde{K}_\varepsilon(z)-K(z)|&\leq \frac{1}{|B(0,\varepsilon)|}\int_{B(0,\varepsilon)}\left|\frac{z_i-u_i}{|z-u|^{1+\alpha}}-\frac{z_i}{|z|^{1+\alpha}}\right|\ du\\
			&\leq \sup_{u\in B(0,\varepsilon)}\left|\frac{z_i-u_i}{|z-u|^{1+\alpha}}-\frac{z_i}{|z|^{1+\alpha}}\right| \lesssim_\alpha \frac{\varepsilon}{|z|^{1+\alpha}},
		\end{align*}   
		where in the last inequality we applied the mean value theorem as in Lemma \ref{bmo_riesz_bound}.
		
		Hence, splitting the domain of integration into dyadic annuli, 
		\begin{align*}
			I_2 &\lesssim_\alpha \int_{|x-y|>\varepsilon}\frac{\varepsilon}{|x-y|^{1+\alpha}}\ d|\nu|(y) = \sum_{k=0}^\infty \int_{B(x,2^{k+1}\varepsilon)\setminus B(x,2^{k}\varepsilon)} \frac{\varepsilon}{|x-y|^{1+\alpha}}\ d|\nu|(y)\\
			&\leq \sum_{k=0}^\infty \frac{\varepsilon\  |\nu|(B(x,2^{k+1}\varepsilon))}{(2^k\varepsilon)^{1+\alpha}} \lesssim_\alpha M_{R,\alpha}|\nu|(x).
		\end{align*}
		
		Combining the estimates for $I_1$ and $I_2$,  \ref{lemma_4.4_eq_1} holds, completing the proof.
		
	\end{proof}
	
	\subsection{Proof of the main theorem and further results}

	\begin{proof}[Proof of Theorem \ref{null_capacity_0_1}]
		We argue by contradiction. Suppose that $\gamma_\alpha(E)>0$. Then there exists a distribution $T$ admissible for $\gamma_\alpha(E)$ such that $|\lr T,1\rr|>0$.
		
		By Lemma \ref{lemma_1_cantor}, $T$, denoted by $\nu$, is a finite signed Radon measure of the form $d\nu = b\ d\mathcal{H}^\alpha\lfloor E$, where $b\in L^\infty(\mathcal{H}^\alpha\lfloor E)$. We denote $\mu = \mathcal{H}^\alpha \lfloor E$. We verify that $\mu$ and $b$ satisfy the hypothesis of Theorem \ref{tb_riesz}. 
		
		Since $\mathcal{H}^\alpha(E)<\infty$, by Mattila (\cite{Mattila1995}, p.89), 
		\begin{equation*}
			\limsup_{r\to 0}\frac{\mu(B(x,r))}{(2r)^\alpha}<\infty, \quad  \text{for}\ \mu\text{-a.e.}\  x\in \R^d.
		\end{equation*}
		By construction, $b\in L^\infty(\mu)$ and $\left|\int_{\R^d} b\ d\mu\right| = \gamma_\alpha(E)>0$. Finally, $b\mu$ satisfies the hypothesis of Lemma \ref{regularitzacio_riesz}, since $||\mathcal{R}^\alpha \nu||_{L^\infty(\R^d)}\leq 1$. Thus $\mathcal{R}_*^\alpha(b\mu)<\infty$ for $\mu$-a.e. $x\in \R^d$.
		
		Applying now Theorem \ref{tb_riesz}, we find a set $F\subset \R^d$ with $\mu(F)\geq \gamma_\alpha(E)/4$ such that $\mathcal{R}^\alpha$ is bounded in $L^2(\mu\lfloor F)$. 
		
		On the other hand, arguing as in the proof of Theorem \ref{curvatura_explota}, we may find a compact subset $K\subset E\cap F$ such that $\mathcal{H}^\alpha(K)>0$ and $\mathcal{H}^\alpha\lfloor K$ has $\alpha$-growth. In particular, since $\mathcal{H}^\alpha(K)<\infty$,  by Mattila (\cite{Mattila1995},p.89), $2^{-\alpha}\leq \Theta^{*,\alpha}(\mu \lfloor K,x)\leq 1$, for $\mu\lfloor K$-a.e. $x\in \R^d$. 
		
		By Theorem  \ref{curvatura_explota}, 
		\begin{equation*}
			\iiint_{(\R^d)^3} p_\alpha(x_1,x_2,x_3)\ d\mu\lfloor K(x_1)\ d\mu\lfloor K(x_2)\ d\mu\lfloor K(x_3) = +\infty.
		\end{equation*}
		Now, by Proposition  \ref{prop_curvatura_riesz} applied to $\mu\lfloor K$, we deduce that
		\begin{equation*}
			||\mathcal{R}^\alpha_\varepsilon (\mu\lfloor K)||_{L^2(\mu \lfloor K)}^2 \longrightarrow +\infty,\quad \text{as}\  \varepsilon \longrightarrow 0.
		\end{equation*}
		However, since $\chi_K \in L^2(\mu \lfloor F)$ and $\mathcal{R}^\alpha$ is bounded in $L^2(\mu \lfloor F)$, we deduce that for any $\varepsilon>0$,
		\begin{equation*}
			||\mathcal{R}^\alpha_\varepsilon (\mu\lfloor K)||_{L^2(\mu \lfloor K)}^2\leq  ||\mathcal{R}^\alpha_\varepsilon (\chi_K\ \mu \lfloor F )||^2_{L^2(\mu\lfloor F)}\leq C\mu(K)^2,
		\end{equation*}
		which yields the desired contradiction.
	\end{proof}
	We conclude this section with a brief discussion of the current state of the problem for exponents $1<\alpha<d$. For the full range of non-integer exponents $1 < \alpha < d$, the problem remains 
	largely open. However, in the Ahlfors--David regular setting, a complete result was 
	obtained by Prat \cite{Prat_2004_imrn}. Recall that a compact set $E \subset \mathbb{R}^d$ 
	is Ahlfors--David regular of dimension $\alpha$ if there exists a constant 
	$C > 0$ such that
	\[
	C^{-1} r^\alpha \leq \mathcal{H}^\alpha(E \cap B(x,r)) \leq C r^\alpha
	\]
	for every ball $B(x,r) \subset \mathbb{R}^d$. In this setting, the following holds.
	
	\begin{theorem}[\cite{Prat_2004_imrn}, p.~939]
		Let $E \subset \mathbb{R}^d$ be a compact Ahlfors--David regular set of non-integer 
		dimension $0 < \alpha < d$. Then $\gamma_\alpha(E) = 0$.
	\end{theorem}
	
	Later, in Prat \cite{Prat_2004}, the condition of Ahlfors--David regularity was weaken to a condition on the upper and lower densities for $\mathcal{H}^\alpha \lfloor E$, namely,
	\begin{equation*}
		0<\Theta_{*}^\alpha(x,\mathcal{H}^\alpha \lfloor E)\leq \Theta_{*\alpha}(x,\mathcal{H}^\alpha \lfloor E)<\infty,\quad \mathcal{H}^\alpha\text{-a.e.}\ x\in E.
	\end{equation*}

	More recently, Jaye, Nazarov, Reguera, and Tolsa \cite{Jaye_Nazarov_Reguera_Tolsa_2020} 
	settled the case $d-1 < \alpha < d$. We briefly outline the strategy. The key tool is 
	a classical capacity from non-linear potential theory: for a compact set $K \subset \mathbb{R}^d$, 
	$1 < p < \infty$, and $1 < sp < d$, the Riesz capacity $C_{s,p}(K)$ is defined 
	as
	\[
	C_{s,p}(K) = \inf \|\varphi\|_{p}^p,
	\]
	where the infimum is taken over all $\varphi \in C^\infty_c(\mathbb{R}^d)$ satisfying 
	$\varphi \ast |x|^{-(d-s)} \geq 1$ on $K$. This capacity plays a fundamental role in 
	the theory of Sobolev spaces.
	
	The connection between $C_{s,p}$ and $\gamma_\alpha$, in the case $0<\alpha<1$, was established by Mateu, Prat, 
	and Verdera \cite{Mateu_Prat_Verdera_2005}, who proved the following surprising 
	comparability.
	
	\begin{theorem}[Mateu, Prat, Verdera \cite{Mateu_Prat_Verdera_2005}]
		\label{mat_prat_verd}
		Let $K \subset \mathbb{R}^d$ be compact and $0 < \alpha < 1$. There exists a constant 
		$C > 0$, depending only on $d$ and $\alpha$, such that
		\[
		\frac{1}{C}\, C_{\frac{2}{3}(d-\alpha),\frac{3}{2}}(K) 
		\leq \gamma_\alpha(K) 
		\leq C\, C_{\frac{2}{3}(d-\alpha),\frac{3}{2}}(K).
		\]
	\end{theorem}
	
	This result has several important consequences. First, since 
	$C_{\frac{2}{3}(d-\alpha),\frac{3}{2}}$ vanishes on sets of finite 
	$\mathcal{H}^\alpha$-measure (see Adams and Hedberg \cite{Adams_Hedberg_1996}, p.134), one immediately 
	recovers Theorem~\ref{null_capacity_0_1}. Second, the subadditivity of 
	$C_{\frac{2}{3}(d-\alpha),\frac{3}{2}}$ (see Adams and Hedberg \cite{Adams_Hedberg_1996}, p.26) implies that 
	$\gamma_\alpha$ is semiadditive for $0 < \alpha < 1$. That is, there exists a constant 
	$C > 0$, depending only on $d$ and $\alpha$, such that
	\[
	\gamma_\alpha(K_1 \cup K_2) \leq C\bigl(\gamma_\alpha(K_1) + \gamma_\alpha(K_2)\bigr)
	\]
	for all compact sets $K_1, K_2 \subset \mathbb{R}^d$. It is worth noting that 
	semiadditivity of $\gamma_\alpha$ for the full range $0 < \alpha < d$ was later 
	established by Prat \cite{Prat_2012}. 
	
	The main result of \cite{Jaye_Nazarov_Reguera_Tolsa_2020} is more technically involved: 
	the authors prove that, for $d-1 < \alpha < d$, the boundedness of the $\alpha$-Riesz 
	transform in $L^2(\mu)$ is equivalent to the boundedness of a certain non-linear 
	positive operator associated to $\mu$. It is important to remark that this comparability was also established in \cite{Mateu_Prat_Verdera_2005}, but it heavily depended on symmetrizations arguments that do not apply for $\alpha>1$.
	
	This is a remarkable result, as it equates the 
	boundedness of a Calder\'on--Zygmund operator, which relies on cancellation in the 
	kernel, with the finiteness of a purely non-linear positive energy functional. This 
	powerful characterisation is precisely the key tool that allows to extend the comparability of 
	Theorem~\ref{mat_prat_verd} to the range $d-1 < \alpha < d$, yielding in particular 
	that $\gamma_\alpha$ vanishes on sets of finite $\mathcal{H}^\alpha$-measure in this 
	range. For the moment, the case $\alpha \in (1, d-1) \setminus \mathbb{Z}$ remains largely open.

	\section*{Acknowledgements}
	\addcontentsline{toc}{section}{Acknowledgements}
	
	This manuscript was written during the author's Master's thesis, under the supervision of Laura Prat Baiget. The author is especially indebted to his advisor, Laura Prat Baiget, whose guidance, dedication, and constant support have been invaluable throughout this project. The care and effort she devoted to this work, even when personal circumstances were not always easy, are deeply appreciated.
	
	The author is also very grateful to Joan Mateu and Xavier Tolsa for several interesting conversations, and to Xavier Tolsa for suggesting a proof of Lemma~\ref{regularitzacio_riesz}. Finally, the author would like to thank his parents, Anna Ag\"uera Urbaneja and Richard Mart\'in Vidal, for their support and unconditional love.
	
	The author was supported by a Collaboration Grant from the Spanish Ministry of Science (2025).
	
	\nocite{*}
	\addcontentsline{toc}{section}{References}
	\bibliographystyle{alpha}
	\bibliography{References}
	
\end{document}